\documentclass[10pt,a4paper,reqno]{amsart}
\usepackage[T1]{fontenc}
\usepackage[utf8]{inputenc}
\usepackage[english]{babel}
\usepackage{lmodern}
\usepackage{amssymb}
\usepackage{graphicx}
\usepackage{tikz}
\usepackage{placeins}
\usepackage{needspace}
\usepackage[hidelinks,pdfusetitle]{hyperref}

\newtheorem{proposition}{Proposition}[section]
\newtheorem{theorem}[proposition]{Theorem}
\newtheorem{lemma}[proposition]{Lemma}
\newtheorem{corollary}[proposition]{Corollary}
\theoremstyle{definition}

\theoremstyle{remark}
\newtheorem{remark}[proposition]{Remark}
\numberwithin{equation}{section}
\renewcommand{\P}{\mathrm{P}}
\newcommand{\N}{\mathbb{N}}
\newcommand{\R}{\mathbb{R}}
\newcommand{\C}{\mathbb{C}}
\newcommand{\CB}{\mathcal{B}}

\newcommand{\CC}{\mathcal{C}}
\newcommand{\Z}{\mathbb{Z}}
\newcommand{\CD}{\mathcal{D}}
\newcommand{\CN}{\mathcal{N}}
\newcommand{\PT}{\mathrm{PT}}
\newcommand{\PP}{\mathbb{P}^1}
\DeclareMathOperator{\B}{B}
\newcommand{\spec}{\operatorname{spec}}
\newcommand{\cmod}[1]{\pmod{#1}}
\makeatletter
\newcommand{\sanscoupure}{\@beginparpenalty=10000\relax}
\newcommand{\enbloc}{\@beginparpenalty=10000\relax\@itempenalty=10000\relax\@endparpenalty=10000\relax\interlinepenalty=10000\relax\postdisplaypenalty=10000\relax}
\makeatother
\let\Re\relax
\DeclareMathOperator{\Re}{Re}
\let\Im\relax
\DeclareMathOperator{\Im}{Im}
\title[Odd PT-symmetric oscillators]{Odd \texorpdfstring{$\PT$}{PT}-symmetric oscillators: counting and reality of the spectrum through cross-ratios}
\author{Thierry Ramond}
\address{Université Paris-Saclay, CNRS, Laboratoire de mathématiques d'Orsay, 91405 Orsay, France}
\email{thierry.ramond@universite-paris-saclay.fr}
\subjclass[2020]{Primary 34L40; Secondary 34M40, 34M60, 34L20, 47A75, 47B28, 81Q12, 30J10, 30D15}
\keywords{$\PT$-symmetry, non-self-adjoint operator, reality of the spectrum, simplicity of the eigenvalues, counting function, Krein signature, Sibuya's solutions, projective configuration, cross-ratio, Blaschke product}
\date{\today}

\begin{document}

\begin{abstract}

We study the non-self-adjoint operator $\P_n = -\partial_x^2 + i\,x^{2n+1}$ on $L^2(\R)$. K.~C. Shin showed that its eigenvalues are real. We prove that they are algebraically simple, and that the argument of a cross-ratio of Sibuya's solutions counts them exactly. As a consequence, the $j$-th eigenvalue, numbered from $j = 0$, satisfies, at leading order, the Bohr--Sommerfeld rule of index $j$, and the counting function differs from its Weyl term by at most $\frac12$ plus a term that tends to $0$. These results rely on a geometric formulation in terms of the projective configuration of Sibuya's solutions.
A symmetrized cross-ratio of this configuration is, up to a constant, the inverse of a product of Blaschke factors, and equals $1$ at every eigenvalue. We show that it cannot equal $1$ outside the real axis. Shin's proof of reality proceeds by induction on intermediate eigenvalue problems, posed in pairs of symmetric Stokes sectors. It thus amounts to placing the poles of this cross-ratio in a half-plane. For $\P_n$ and for all these intermediate problems, the monotonicity of its argument on the real axis yields the simplicity of the zeros of the spectral determinants, and a formula for each counting function. It follows that the Krein signature of the eigenvalues of $\P_n$ alternates, and so does its analogue for the intermediate problems. With the same method, we consider the potential $i\,(x^3 + \alpha\,x)$, and we extend the reality and the simplicity of its spectrum to $\alpha > -2.4364$, beyond the case $\alpha \ge 0$ treated by Shin.
\end{abstract}

\maketitle

\section{Introduction}\label{sec:intro}
In this paper, we consider, for $n\in\N^*$ and $m=2n+1$, the differential operator 
\begin{equation*}
  \P_{n} = -\partial_x^2 + i\,x^{m}.
\end{equation*}
Equipped with the domain $\CD_n=\{u \in H^2(\R),\, x^{m}u\in L^2(\R)\}$, it is a closed, unbounded operator on $L^2(\R)$ (see Corollary~\ref{c:ferme}), which we still denote by $\P_n$. It is not self-adjoint since its potential $V: x\mapsto ix^{m}$ is not real-valued. Its spectrum $\spec(\P_n)$ consists of infinitely many eigenvalues, a priori complex (Proposition~\ref{p:spectre} and Lemma~\ref{l:loin}).
Since $m$ is odd, $V(-x) = \overline{V(x)}$ for all real $x$, so that 
$\P_n$ is $\PT$-symmetric: it commutes with the antilinear involution $\sigma u(x) = \overline{u(-x)}$. In particular, its spectrum is symmetric with respect to the real axis:
\begin{equation*}
  \lambda\in \spec(\P_n)\Leftrightarrow \overline{\lambda}\in \spec(\P_n).
\end{equation*}
We prove that the eigenvalues of $\P_n$, which Shin showed to be real \cite{Shin:2005}, are algebraically simple. We also show that the argument of a cross-ratio of Sibuya's solutions counts these eigenvalues exactly, and that the index shift left open by the asymptotics of Shin \cite{Shin:2011} is zero. The method also applies to non-homogeneous potentials: for $V(x)=i\,(x^3 + \alpha\,x)$, it gives the reality and the simplicity of the spectrum for $\alpha > -2.4364$, beyond the case $\alpha \ge 0$ treated by Shin \cite{Shin:2002}.

This operator has been extensively studied since the late 1990s, as a paradigm of $\PT$-symmetric quantum mechanics. For $m=3$, Bender and Boettcher \cite{Bender:1998} observed numerically that its spectrum is real and positive, reporting an unpublished conjecture by Bessis and Zinn-Justin for $V(x)=x^2 + i\,x^3$.
Then in \cite{Bender:1999}, Bender, Boettcher and Meisinger studied the family of operators $-\partial_x^2 + x^{2K}(ix)^\nu$ for $K\in\N^*$ and real $\nu$, which corresponds to our operator for $\nu=1$. They also observed numerically that the spectrum is real for $K = 2$ and $K = 3$, that is, $m = 5$ and $m = 7$, and they asserted that it holds for all $K$.
Delabaere and Pham \cite{Delabaere:1998}, then Delabaere and Trinh \cite{Delabaere:2000}, studied the families of potentials
$i\,x^3 + \mu\,x^2$ and $i\,x^3 + i\alpha\,x$, for large values of the parameter, by means of exact semiclassical analysis.
In the literature, the potential is sometimes written $icx^m$, $c \in \R^*$: the change of variable $x = c^{1/(m+2)}y$, where $c^{1/(m+2)}$ is the real $(m+2)$-th root of $c$, gives $-\partial_y^2 + icy^m = |c|^{2/(m+2)}(-\partial_x^2 + ix^m)$, and our results apply.

\subsection{Stokes sectors and problem levels}\label{sec:secteurs-intro}

\begin{figure}[!htb]
\centering
\begin{tikzpicture}[scale=0.78]
  \definecolor{gristokes}{HTML}{696969}
  \definecolor{grisfond}{HTML}{ECECEC}
  \definecolor{griscercle}{HTML}{C6C6C6}
  \definecolor{axePT}{HTML}{1C5CAB}
  \begin{scope}
    \fill[grisfond] (0,0) -- (-25.7143:2.4) arc[start angle=-25.7143, end angle=25.7143, radius=2.4] -- cycle;
    \fill[grisfond] (0,0) -- (128.5714:2.4) arc[start angle=128.5714, end angle=180, radius=2.4] -- cycle;
    \draw[griscercle, line width=0.5pt] (0,0) circle (2.4);
    \foreach \k in {0,...,6} \draw[gristokes, line width=0.6pt] (0,0) -- ({(2*\k+1)*180/7}:2.4);
    \draw[black!75, line width=0.6pt] (-12.8571:2.75) -- (167.1429:2.75);
    \draw[axePT, dashed, line width=0.8pt] (77.1429:2.75) -- (257.1429:2.75);
    \foreach \p in {0,1,2,3,4,6} \node[black] at ({2*\p*180/7}:1.65) {$S_{\p}$};
    \node[black] at (272:1.65) {$S_5$};
    \node[black] at (0,-3.15) {variable $t$};
  \end{scope}
  \draw[->, >=stealth, gristokes, line width=0.7pt] (3.2,0) -- (5.5,0) node[midway, above, black] {\small $x = e^{i\theta_0} t$};
  \begin{scope}[xshift=9.4cm]
    \fill[grisfond] (0,0) -- (167.1429:2.4) arc[start angle=167.1429, end angle=218.5714, radius=2.4] -- cycle;
    \fill[grisfond] (0,0) -- (-38.5714:2.4) arc[start angle=-38.5714, end angle=12.8571, radius=2.4] -- cycle;
    \draw[griscercle, line width=0.5pt] (0,0) circle (2.4);
    \foreach \k in {0,...,6} \draw[gristokes, line width=0.6pt] (0,0) -- ({(2*\k+1)*180/7 - 167.1429}:2.4);
    \draw[black!75, line width=0.6pt] (-2.75,0) -- (2.75,0);
    \draw[axePT, dashed, line width=0.8pt] (0,-2.75) -- (0,2.75);
    \node[black, left] at (-2.75,0) {$\R_-$};
    \node[black, right] at (2.75,0) {$\R_+$};
    \foreach \p in {0,1,2,3,4,6} \node[black] at ({2*\p*180/7 - 167.1429}:1.65) {\small $e^{i\theta_0} S_{\p}$};
    \node[black, fill=white, inner sep=1pt] at (90:1.65) {\small $e^{i\theta_0} S_5$};
    \node[black] at (0,-3.15) {variable $x$};
  \end{scope}
\end{tikzpicture}
\caption{Stokes sectors ($m = 5$).}
\label{fig:secteurs}
\end{figure}
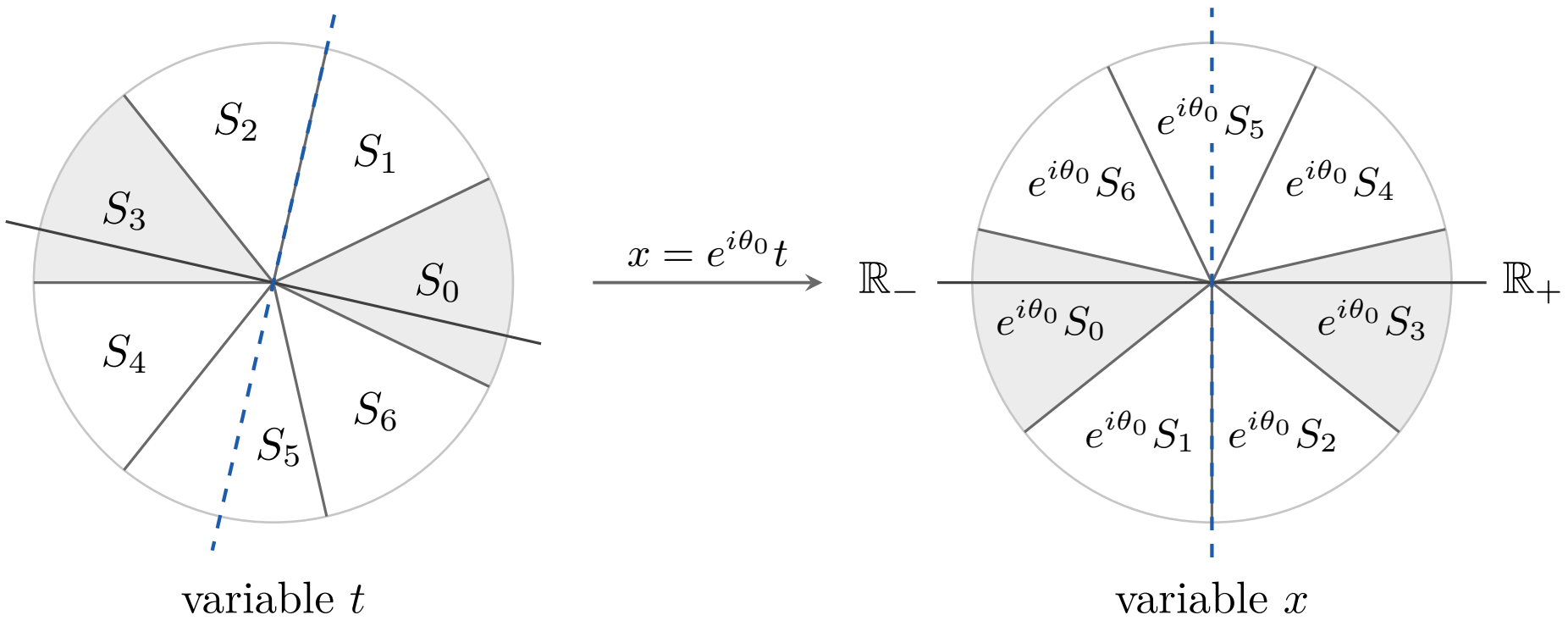

The eigenvalue equation for $\P_n$ reads
\begin{equation}\label{eq:eqdiff}
  u''(x)=\bigl(i\,x^{m}-\lambda\bigr)u(x) .
\end{equation}
Throughout the paper, we set
\begin{equation}\label{eq:theta0}
  \theta_* = \frac{\pi}{m+2} , \qquad \theta_0 = -\pi + \frac{\theta_*}2 .
\end{equation}
For $j \in \Z/(m+2)\Z$, let $S_j = \{t \in \C^*,\ |\arg t - 2j\theta_*| < \theta_*\}$. In each of the sectors $e^{i\theta_0}S_j$, equation~\eqref{eq:eqdiff} has, up to a multiplicative constant, a unique solution
$u_j(\cdot, \lambda)$ that tends to $0$ as $|x| \to \infty$ in that sector. It is called Sibuya's subdominant solution \cite{Sibuya:1975} (Section~\ref{sec:solution-sibuya}).
We say that a solution decays in a sector when it tends to $0$ along every half-line that starts at $0$ and stays inside the sector.
It is then proportional to $u_j$ (Proposition~\ref{p:sibuya-globale}~(iii)).
The half-axes $\R_-$ and $\R_+$ are inside $e^{i\theta_0}S_0$ and $e^{i\theta_0}S_{n+1}$ respectively (see Figure~\ref{fig:secteurs}).
Let $p_j(\lambda) = u_j'(0, \lambda)/u_j(0, \lambda) \in \C \cup \{\infty\}$. Then $\lambda$ is an eigenvalue of $\P_n$ if and only if $p_0(\lambda) = p_{n+1}(\lambda)$. We call the family of these $m+2$ points in $\C \cup \{\infty\}$ the projective configuration of the equation (Section~\ref{sec:fibre}).

More generally, for $1 \le \ell \le n$, we denote by $\P_n^\ell$ the eigenvalue problem obtained by requiring a solution of~\eqref{eq:eqdiff} to decay in two sectors $e^{i\theta_0}S_a$ and $e^{i\theta_0}S_b$ that are symmetric with respect to the imaginary axis and separated by $\ell$ other sectors. These $\ell$ sectors form the short arc between $e^{i\theta_0}S_a$ and $e^{i\theta_0}S_b$, since the other arc contains $m - \ell > \ell$ sectors.
We follow Eremenko and Gabrielov in \cite{Eremenko:2018} and say that $\ell$ is the level of the problem $\P_n^\ell$. Bender and Boettcher's problem is $\P_n^1$, and $\P_n^n$, posed in $e^{i\theta_0}S_0$ and $e^{i\theta_0}S_{n+1}$, is that of the $L^2$-spectrum of $\P_n$ that we are particularly interested in.
We denote by $e^{i\theta_0}S_a$ the one of the two sectors of $\P_n^\ell$ that lies to the right of the imaginary axis. For a normalization of the $u_j$ fixed in Section~\ref{sec:fibre}, the Wronskian $\Delta_\ell = u_a u_b' - u_a' u_b$ is an entire function of $\lambda$, and its zeros are the eigenvalues of $\P_n^\ell$. We call it the spectral determinant of that problem.

\subsection{Reality and simplicity of the eigenvalues}\label{sec:resultats}

Shin proved that the spectrum of each problem $\P_n^\ell$, $1 \le \ell \le n$, is contained in $(0, +\infty)$ \cite[Theorem~2]{Shin:2005}. His theorem covers all symmetric boundary conditions for the potential $(iz)^m$, for every integer $m \ge 3$, even or odd. He proceeded by induction on the level $\ell$. 

For $n = 1$ ($V(x)=ix^3$), reality had already been obtained by Dorey, Dunning and Tateo \cite[Appendix~B]{Dorey:2001}, thanks to a functional relation between spectral determinants. Their proof applies to the Bender--Boettcher problem for every real exponent $m > 2$, that is, at level $1$ for all $n$, and it provides the base case of Shin's induction. Later, Grecchi and Martinez \cite{Grecchi:2013} recovered this result by following the eigenvalues of $-\partial_x^2 + x^2 + i\sqrt\beta\,x^3$ analytically in $\beta$, from the harmonic oscillator at $\beta = 0$, and letting $\beta \to +\infty$.

For $n = 2$, reality also follows from a theorem of Eremenko \cite[Theorem~2]{Eremenko:2020}, which establishes the positivity of the spectrum of the level-$2$ problem for all real exponents $m \ge 4$.

Every eigenvalue of $\P_n$ has geometric multiplicity 1: the Wronskian of two eigenfunctions is constant, and it tends to 0 at infinity since they belong to
$H^2(\R)$.
For $n=1$, algebraic simplicity is due to Trinh \cite{Trinh:2005, Trinh:2006}, as well as to Grecchi and Martinez
\cite[Proposition~7.1]{Grecchi:2013}. Giordanelli and Graf recovered it in \cite{Giordanelli:2015}.

For $n\geq 2$, until now, it was only known that large enough eigenvalues are simple zeros of the spectral determinant, hence algebraically simple (Lemmas~\ref{l:jordan} and~\ref{l:derivee-wronskien}). This follows from Theorem~1.1 and Corollary~2.2
of Shin \cite{Shin:2011}. These results list the eigenvalues repeated according to their order as zeros of the spectral determinant, and separate their moduli for large indices.

We first obtain the following theorem.

\begin{theoreme}\label{th:simple}
Let $m = 2n+1$ and $n \ge 1$.
\begin{enumerate}
\item[(i)] For $1 \le \ell \le n$, the eigenvalues of $\P_n^\ell$ are simple zeros of $\Delta_\ell$.
\item[(ii)] The eigenvalues of $\P_n$ are algebraically simple.
\end{enumerate}
\end{theoreme}

The proof also recovers the reality of the spectrum, at all levels. It rests on a projective formulation of the eigenvalue problem, and starts from the observation that the eigenvalues of $\P_n$ are the $\lambda$ for which $p_0(\lambda) = p_{n+1}(\lambda)$. We compare $p_0$ and $p_{n+1}$ by means of two other points of the configuration: the point $p_1$ of the sector $e^{i\theta_0}S_1$, which is the neighbour of $e^{i\theta_0}S_0$ on the short arc, and the point $\infty$, which corresponds to the Dirichlet condition $u(0) = 0$. We denote by
\begin{equation*}
  \mathfrak b(\lambda) = \bigl[p_{n+1}(\lambda),\, p_0(\lambda),\, p_1(\lambda),\, \infty\bigr] = \frac{p_1(\lambda) - p_{n+1}(\lambda)}{p_1(\lambda) - p_0(\lambda)}
\end{equation*}
the cross-ratio of these four points (Section~\ref{sec:birapports-wronskiens}). It equals $1$ exactly at the eigenvalues of $\P_n$. The symmetrized cross-ratio $\CB$ of $\P_n$ is the product of $\mathfrak b$ and of the cross-ratio obtained by replacing $p_1$ with $p_n$ (Section~\ref{sec:birapport}). On $[0, +\infty)$, we have $\CB = e^{2i\arg\mathfrak b}$. Its inverse is, up to a constant, a product of Blaschke factors, whose zeros are Dirichlet eigenvalues and eigenvalues of level $n - 1$ rotated off the real axis. The same construction applies at every level $\ell$. By induction on $\ell$, these symmetrized cross-ratios can take the value $1$ only on the real axis: the inductive step of Shin's proof amounts to placing these zeros in a half-plane (Corollary~\ref{c:birapport}). On the real axis, their argument is strictly monotone. This gives the simplicity of the zeros of $\Delta_\ell$ (Proposition~\ref{th:zeros-simples}), hence the algebraic simplicity of the eigenvalues of $\P_n$, and it extends to all levels the argument of Trinh at level~$1$.

\subsection{The counting function}\label{sec:comptage-intro}

We denote by $\lambda_j^{(\ell)}$, $j \in \N$, $1 \le \ell \le n$, the eigenvalues of $\P_n^\ell$ arranged in increasing order, and by
\begin{equation*}
  \CN_\ell(\lambda) = \# \{j\in \N,\ \lambda^{(\ell)}_j\leq \lambda\}
\end{equation*}
the usual counting function. When $\ell=n$ we may omit the index $\ell$. At level $1$, an equivalent of the large eigenvalues, up to a factor $1 + o(1)$, follows from Theorem~29.1 of Sibuya \cite{Sibuya:1975}, as recalled by Shin, who refined it \cite{Shin:2005a}. In both results, an integer labels the solutions of a quantization equation for large values of this integer, and says nothing about the position of the eigenvalue in increasing order. Fedoryuk already made this reservation about his own expansion \cite[Remark following Theorem~6.3]{Fedoryuk:1965}. Shin then obtained, at all levels, the leading term of the asymptotic behaviour of the $\lambda_j^{(\ell)}$, up to an unknown shift in the index \cite[Theorem~1.1 and Corollary~2.1]{Shin:2011}. He numbered the eigenvalues by increasing modulus, repeated according to their multiplicity, starting from an integer index $N_0 = N_0(m, \ell)$ whose existence he proved, and he wrote his asymptotic expansion in terms of that index. The eigenvalue $\lambda_j^{(\ell)}$ thus has index $j + N_0$ in his work. For $V(x)=i\,x^m$, and with our notation, his result is that, as $j\to +\infty$,
\begin{equation}\label{eq:principal}
  \B_m\sin\frac{\ell\pi}{m}\,\bigl(\lambda_j^{(\ell)}\bigr)^\rho = \Bigl(j + N_0 + \frac12\Bigr)\pi + O\bigl(j^{-1}\bigr) ,
\end{equation}
where $\rho = \frac12 + \frac1m$ and $\B_m = \B\bigl(\frac12, 1 + \frac1m\bigr)$, $\B$ being the usual Euler beta function.

We prove the following theorem.

\begin{theoreme}\label{th:comptage}
Let $m = 2n+1$ and $n \ge 1$. The function $\mathfrak b$ has no zero and no pole on $[0, +\infty)$. The continuous branch of $\arg \mathfrak b$ on $[0, +\infty)$ which equals $\pi - (n+1)\theta_*$ at $0$ is strictly decreasing.
\begin{enumerate}
\item[(i)] For all $\lambda \ge 0$,
\begin{equation*}
  \CN(\lambda) = 1 + \Bigl\lfloor -\frac{\arg \mathfrak b(\lambda)}{2\pi} \Bigr\rfloor .
\end{equation*}
In other words, for all $j \ge 0$, $\arg \mathfrak b(\lambda_j) = -2\pi j$.

\item[(ii)] As $\lambda \to +\infty$, $\arg \mathfrak b(\lambda) = \pi - 2\B_m\cos\frac{\pi}{2m}\,\lambda^\rho + O(\lambda^{-\rho})$.

\item[(iii)] (Weyl's law) There exists $C > 0$ such that, for all $\lambda > 0$,
\begin{equation*}
  \CN(\lambda) = \frac1\pi\,\B_m\cos\frac{\pi}{2m}\,\lambda^\rho + R(\lambda) , \qquad |R(\lambda)| \le \frac12 + C\lambda^{-\rho} .
\end{equation*}
\end{enumerate}
\end{theoreme}

\begin{figure}[!htb]
\centering
\includegraphics[width=\textwidth]{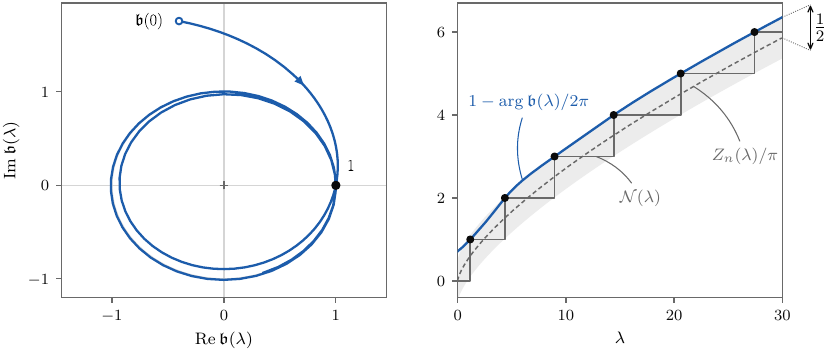}
\caption{The cross-ratio $\mathfrak b$, the counting function and the Weyl asymptotics ($m = 5$).}
\label{fig:spirale}
\end{figure}

The constant $\frac12$ in (iii) cannot be improved, since $\CN$ jumps by $1$ at each eigenvalue (see Figure~\ref{fig:spirale}, right).

As $\lambda$ runs over $[0, +\infty)$, the point $\mathfrak b(\lambda)$ thus turns clockwise around $0$, and meets the half-line $(0, +\infty)$ only at the point $1$, at the eigenvalues (see Figure~\ref{fig:spirale}). Its modulus tends to $1$: as $\lambda \to +\infty$, $\mathfrak b(\lambda) = -e^{-2iZ_n(\lambda)}\bigl(1 + O(\lambda^{-\rho})\bigr)$, where $Z_n(\lambda) = \B_m\cos\frac{\pi}{2m}\,\lambda^\rho$ is the integral of $\sqrt{\lambda - i\,x^m}\,dx$ between two turning points, that is an action (see~\eqref{eq:b-action}).

Since $V$ is not real, the leading term of the Weyl law is not a phase-space volume in the usual sense, but it is one in a weak sense: for every function $h$ holomorphic in a neighbourhood of the half-plane $\Re z \ge 0$ such that $|h(z)| \le C\,(1 + |z|)^{-a}$ for $\Re z \ge 0$, with $a > \rho$, we have (Proposition~\ref{p:volume})
\begin{equation*}
  \frac{1}{2\pi}\iint_{\R^2}h(\xi^2 + i\,x^m)\,dx\,d\xi = \frac1\pi\,\B_m\cos\frac{\pi}{2m}\int_0^\infty h(\lambda)\,d(\lambda^\rho) .
\end{equation*}

The theorem extends to the problems $\P_n^\ell$, $1 \le \ell \le n$ (Propositions~\ref{p:phase-niveaux} and~\ref{p:comptage-niveaux}). Let $e^{i\theta_0}S_c$ be the sector of the short arc which is the neighbour of $e^{i\theta_0}S_b$, $\mathfrak b_\ell = [p_a, p_b, p_c, \infty]$ and $s = (-1)^{n-\ell}$. In the statement, replace $\CN$ and $\lambda_j$ by $\CN_\ell$ and $\lambda_j^{(\ell)}$, $\mathfrak b$ by $\mathfrak b_\ell$, $\arg\mathfrak b$ by $s\arg\mathfrak b_\ell$, $n + 1$ by $\ell + 1$, and $\B_m\cos\frac{\pi}{2m}$ by $\B_m\sin\frac{\ell\pi}{m}$. For $\ell = n$, we recover $\mathfrak b$, and $s = 1$.

\begin{corollaire}\label{c:rang}
Let $1 \le \ell \le n$. There is a constant $C>0$, depending only on $m$ and $\ell$, such that, for all $j \ge 0$,
$\bigl|\B_m\sin\frac{\ell\pi}{m}\,(\lambda_j^{(\ell)})^\rho - (j + \frac12)\pi\bigr| \le C(\lambda_j^{(\ell)})^{-\rho}$.
In particular, the number $N_0(m, \ell)$ from~\eqref{eq:principal} equals $0$.
\end{corollaire}

The vanishing of $N_0(m, \ell)$ only requires the $o(1)$ in Sibuya's asymptotics. Shin's remainders are used for the bound $C(\lambda_j^{(\ell)})^{-\rho}$ (Remark~\ref{r:sibuya-seul}).

For $m = 3$, Bender and Boettcher compared their WKB formula, obtained for large indices, with the computed eigenvalues, numbered from $0$ \cite[(5) and Table~I]{Bender:1998}. Their numbering thus assumes that $N_0(3, 1) = 0$.

Shin proved his result for perturbations of $i\,x^m$ by complex polynomials of degree at most $m-1$. He showed in particular that $N_0(m, \ell)$ does not depend on the perturbation. Thus Corollary~\ref{c:rang} also says that $N_0(m, \ell) = 0$ for all such perturbations (Lemma~\ref{l:perturbe}).

The argument of $\mathfrak b$ plays the role of the rotation number of the self-adjoint case, that is, the Prüfer angle (see e.g. Hille \cite[§8.3]{Hille:1969}). It is strictly decreasing with respect to $\lambda$, and each eigenvalue corresponds to a complete turn. For the self-adjoint oscillators $-\partial_x^2 + |x|^N$, Voros wrote exact quantization conditions of the same form \cite{Voros:1999}: the index of an eigenvalue is given by the argument of a Hadamard product. But this product runs over the unknown spectrum itself, and the condition is implicit. Here, $\mathfrak b$ is a quotient of Hadamard products that run over other spectra: a Dirichlet spectrum and the spectrum of level $n - 1$. For instance, for $-\partial_x^2 + i\,x^3$, where the level $n - 1 = 0$ does not contribute, the eigenvalue $\lambda_j$ is the unique $\lambda > 0$ such that
\begin{equation*}
  \sum_{k \ge 1}\arg\Bigl(1 + \frac{e^{4i\pi/5}\,\lambda}{e_k}\Bigr) = \Bigl(j + \frac12\Bigr)\pi - \frac\pi5 ,
\end{equation*}
where the $e_k$ are the eigenvalues of the Dirichlet problem for $-\partial_t^2 + t^3$ on $[0, +\infty)$ (Remark~\ref{r:niveau-un}).

Several functional relations of this paper also appear in the ODE/IM correspondence, reviewed by Dorey, Dunning and Tateo \cite{Dorey:2007}. There the relations between neighbouring levels are called fusion relations. For $n \ge 2$, we have $|\mathfrak b|^2 = 1 + Y_{n-1}$ on $\R$, where $Y_{n-1}$ is a cross-ratio of four points of the configuration (Lemma~\ref{l:module} and Remark~\ref{r:Y}). These cross-ratios, defined at every level, satisfy a Y-system, like the $Y$-functions of Dorey and Tateo \cite{Dorey:1999a}. For $-\partial_x^2 + i\,x^3$, the relation by which Dorey, Dunning and Tateo obtained reality in \cite{Dorey:2001} fixes the above sum of arguments modulo $\pi$ (see Remark~\ref{r:niveau-un}), which is enough for reality. Our projective formulation gives a continuous and strictly monotone phase on $\R$, at all levels, which was not known for $\ell \ge 2$. This phase gives the simplicity and the exact counting.

Theorems~\ref{th:simple} and~\ref{th:comptage} are stated for symmetric pairs of sectors, but they extend to all pairs. For $j \ne k$, we denote by $W_{jk} = u_j u_k' - u_j' u_k$ the Wronskian of $u_j$ and $u_k$, and the level of the pair $\{j, k\}$ is the number of sectors in the short arc between $e^{i\theta_0}S_j$ and $e^{i\theta_0}S_k$. We thus obtain the following result.

\begin{corollaire}\label{c:wronskiens}
Let $j \neq k$ in $\Z/(m+2)\Z$ be such that the level $\ell$ of the pair $\{j, k\}$ satisfies $\ell \ge 1$. The zeros of $W_{jk}$ are the points $e^{2i(n+1-j-k)\theta_*}\lambda$, where $\lambda$ runs over the spectrum of $\P_n^\ell$. They are simple, and they belong to the half-line $e^{2i(n+1-j-k)\theta_*}\,(0, +\infty)$.
\end{corollaire}

For pairs of level $1$, whose Wronskians $W_{jk}$ give the Stokes multipliers of equation~\eqref{eq:eqdiff}, the simplicity of the zeros is a theorem of Trinh \cite{Trinh:2006}.

For $\ell = n$, the operator $\P_n$ is self-adjoint for the indefinite Hermitian form $[u, v] = \int_\R u(x)\,\overline{v(-x)}\,dx$, and the sign of $[u, u]$, for an eigenfunction $u$, is the Krein signature of its eigenvalue. Under a $\PT$-symmetric perturbation whose resolvent depends continuously on a parameter in operator norm, a simple real eigenvalue can leave the real axis only by meeting an eigenvalue of opposite signature (see e.g. Langer and Tretter \cite[Theorem~3.1 and Corollary~3.2]{Langer:2004}, with their corrigendum \cite{Langer:2006}). Using the simplicity of the spectrum and the same strategy as Trinh at level $1$ \cite{Trinh:2005}, we can also compute the sign of $[u, u]$ for the eigenfunctions, and that of its analogue at all levels. Let $\mathcal L_\ell$ be the path obtained by concatenation of the bisectors of the sectors $e^{i\theta_0}S_b$ and $e^{i\theta_0}S_a$, oriented from $e^{i\theta_0}S_b$ to $e^{i\theta_0}S_a$.

\begin{corollaire}\label{c:signe-PT}
  Let $1 \le \ell \le n$, $j \ge 0$, and $u$ be an eigenfunction  of $\P_n^\ell$ for the eigenvalue $\lambda_j^{(\ell)}$. We have
\begin{equation*}
  (-1)^j\int_{\mathcal L_\ell} u(x)\,\overline{u(-\bar x)}\,dx > 0 .
\end{equation*}
For $\ell = n$, $\mathcal L_n$ can be replaced by $\R$, and the integral is $[u, u]$.
\end{corollaire}

Two consecutive eigenvalues of $\P_n$ thus have opposite Krein signatures. Under perturbation, if there is a first meeting of real eigenvalues, they must be by continuity two neighbouring ones. Since their signatures are opposite, nothing then prevents these two eigenvalues from leaving the real axis. This is what Delabaere and Trinh observed for $i\,x^3 + i\alpha\,x$: as $\alpha$ decreases, $\lambda_{2k}(\alpha)$ and $\lambda_{2k+1}(\alpha)$ meet before becoming complex conjugate \cite[Claim~3]{Delabaere:2000}. Bender, Brody and Jones based the construction of a positive definite inner product on this alternation, which they stated without proof at level $1$ \cite{Bender:2002}. For $i\,x^3$, Siegl and Krej{\v c}i{\v r}{\'\i}k showed that the eigenfunctions do not form a Riesz basis, so that this inner product is not equivalent to that of $L^2(\R)$ \cite{Siegl:2012cu}. Henry obtained in  \cite{Henry:2014b} the exponential growth rate of the spectral projections.

\subsection{The potential \texorpdfstring{$i\,(x^3 + \alpha x)$}{i(x\^{}3 + alpha x)}}\label{sec:nonhom-intro}

At level $1$, the proof of reality does not rely on the homogeneity of the potential. It uses the projective configuration and the point $x = 0$ where the Cauchy data are taken, which represents the centre of the polygon of sectors (Section~\ref{sec:sous-dominantes}). For $\P_n$, the symmetries force this choice, since the rotation $x \mapsto e^{2i\theta_*}x$ fixes only $0$. For $m = 3$ and real $\alpha$, the potential $V_\alpha(x) = i\,(x^3 + \alpha\,x)$ is still $\PT$-symmetric, but the rotation is no longer a symmetry. The Cauchy data can then be taken at any point of the imaginary axis. Shin showed that the spectrum of $-\partial_x^2 + V_\alpha$ is real for $\alpha \ge 0$ \cite[Corollary~3]{Shin:2002}. Trinh showed that its eigenvalues are then simple zeros of the Stokes multiplier \cite[Theorem~11]{Trinh:2006}, and Grecchi and Martinez that they are algebraically simple for $\alpha > 0$ \cite[Theorem~2.1]{Grecchi:2013}. Eremenko and Gabrielov proved that the two branches $\lambda_{2k}(\alpha)$ and $\lambda_{2k+1}(\alpha)$, $\alpha \ge 0$, lie on the same analytic curve of the real spectral locus. Continued to the left, each of them thus reaches an algebraic branch point \cite[Theorem~4.1 and the corollary after it]{Eremenko:2011}. That $\lambda_{2k}$ and $\lambda_{2k+1}$ meet, then leave the real axis, was observed numerically by Delabaere and Trinh \cite{Delabaere:2000}. Giachetti and Grecchi studied $-\hbar^2\partial_x^2 + i\,(x^3 - x)$, which is $V_\alpha$ up to the scaling $\alpha = -\hbar^{-4/5}$. They proved that each pair meets \cite[Theorem~1]{Giachetti:2016}, \cite[Theorem~3.6]{Giachetti:2016a}. The uniqueness of the meeting is assumed in the first article \cite[Hypothesis~H1]{Giachetti:2016}, and left open in the second \cite[proof of Theorem~3.6]{Giachetti:2016a}. In a numerical study, Handy, Khan, Wang and Tymczak placed the first meeting at $\alpha_c \simeq -2.6118$ \cite[(18)]{Handy:2001a}.

\begin{theoreme}\label{th:nonhom}
For $\alpha > -5\times 3^{1/5}\times 7^{4/5}\times 2^{-18/5}$, the spectrum of $-\partial_x^2 + i\,(x^3 + \alpha\,x)$ is contained in $(0, +\infty)$, and its eigenvalues are algebraically simple.
\end{theoreme}

This bound lies between $-2.4365$ and $-2.4364$. We obtain this result as Shin does, by an energy identity on a half-line \cite{Shin:2002}. We also bound the kinetic term from below by completing a square, and we take the Cauchy data at a point $iy$ of the imaginary axis (Section~\ref{sec:nonhom}). With $y = 0$, the same method stops near $-1.956$. Section~\ref{sec:nonhom} compares this bound with $\alpha_c$. For each $k$, Giachetti and Grecchi had proved that $\lambda_k(\alpha)$ is real for $\alpha < 0$ close enough to $0$, with a threshold depending on $k$ \cite[Lemma~2]{Giachetti:2016}. Finally, by an imaginary translation, reality extends to the potential $i\,x^3 + \beta\,x^2 + i\alpha\,x$ as soon as $\alpha + \beta^2/3 > -2.4364$ (Section~\ref{sec:nonhom}).

\subsection{Outline of the paper}

In Section~\ref{sec:solution-sibuya} we briefly recall a theorem of Sibuya about subdominant solutions in Stokes sectors, and a result of Shin which gives the asymptotics of the Cauchy data at $0$ of Sibuya's solutions. Section~\ref{sec:config} studies the projective configuration as a function of $\lambda$: the points $p_j(\lambda)$ are holomorphic sections of the projectivized bundle of solutions. The dihedral group which permutes the sectors, generated by a rotation and by the $\PT$ reflection, acts on the configuration. By rotation, all its points are obtained from a single one, $p_{n+1} = \mathfrak m$, the Weyl--Titchmarsh function. Cross-ratios of four points of the configuration are meromorphic functions of $\lambda$, which can be expressed through Wronskians. Section~\ref{sec:selle} proves the reality of the spectrum at all levels, Theorem~\ref{th:simple} and Corollaries~\ref{c:wronskiens} and~\ref{c:signe-PT}.
In Section~\ref{sec:comptage} we prove Theorem~\ref{th:comptage}, using the asymptotics of the argument of the cross-ratio for large $\lambda$. Section~\ref{sec:nonhom} deals with the potential $i\,(x^3 + \alpha\,x)$ and proves Theorem~\ref{th:nonhom}.
Appendix~\ref{sec:annexe-spectre} gathers the general facts on the spectrum of $\P_n$ that we use throughout the paper.

A second paper \cite{Ramond:2026b} continues this one. It deals with the Bohr--Sommerfeld rule up to an exponentially small term, the expansion of the eigenvalues to all orders, the norm of the spectral projectors, the heat trace and the spectral zeta function.

In the present paper, non-integer powers and logarithms are always taken with their principal branch, holomorphic on $\C \setminus (-\infty, 0]$, unless explicitly stated otherwise.
Numerical values and computed figures serve as illustrations. They are obtained in Python, with the free libraries NumPy, mpmath and Matplotlib. No statement depends on them.

\section{Sibuya's solution}\label{sec:solution-sibuya}

The change of variable $x = e^{i\theta_0}t$ with $\mu = -e^{2i\theta_0}\lambda$ transforms \eqref{eq:eqdiff} into
\begin{equation}\label{eq:sibuya}
  -g''(t) + \bigl(t^{m} + \mu\bigr) g(t) = 0 ,
\end{equation}
and the sector $e^{i\theta_0}S_j$ into $S_j$ (see Figure~\ref{fig:secteurs}).
Sibuya studied this kind of equation in \cite{Sibuya:1975}, and established the behaviour of its solutions at infinity in the sectors $S_j$.
We gather here the results of Sibuya and of Shin that we use in the sequel.
We set
\begin{equation}\label{eq:Phi}
  \Phi(t) = \frac{2}{m+2}\,t^{\frac{m+2}{2}} , \qquad t \in \C \setminus (-\infty, 0] ,
\end{equation}
and
\begin{equation}\label{eq:omega}
  \omega = e^{2i\theta_*}.
\end{equation}

\begin{proposition}[Sibuya's theorem]\label{p:sibuya-globale}\sanscoupure\leavevmode
\begin{enumerate}
\item[(i)]
 For all $\mu \in \C$, \eqref{eq:sibuya} has a unique solution $f(\cdot, \mu)$ such that $f(t, \mu) = (1 + o(1))\,t^{-m/4}e^{-\Phi(t)}$ as $t\to+\infty$ on the real axis. This function $f$ is entire with respect to $(t, \mu)$.

\item[(ii)] Uniformly for $\mu$ in each compact set, as $|t| \to \infty$ with $|\arg t| \le \theta_*$,
\begin{equation*}
  \begin{gathered}
  f(t, \mu) = \bigl(1 + o(1)\bigr)\,t^{-m/4}e^{-\Phi(t)} , \\
  \partial_t f(t, \mu) = -\bigl(1 + o(1)\bigr)\,t^{m/4}e^{-\Phi(t)} .
  \end{gathered}
\end{equation*}
\item[(iii)]
Let $|\theta| < \theta_*$.
The solution $f(\cdot, \mu)$ decays exponentially along the half-line $\arg t = \theta$, and every linearly independent solution grows exponentially along that half-line.
\item[(iv)]
The functions $F(\mu) = f(0, \mu)$ and $G(\mu) = \partial_t f(0, \mu)$ are entire of order at most $\rho$.
\item[(v)]
Let $f_1(t, \mu) = f(\omega^{-1}t, \omega^2\mu)$.
For all $\mu \in \C$, the Wronskian in $t$ of $f$ and $f_1$ equals $2\,\omega^{m/4}$.
\end{enumerate}
\end{proposition}

Point (i) is Sibuya's Theorem~6.1 in \cite{Sibuya:1975}, with uniqueness given by his Theorem~7.2, and (ii) is his Theorem~6.1~(ii), which holds in every closed sector contained in $|\arg t| < 3\theta_*$.
Point (iii) follows from his Theorem~7.1. Point (iv) follows from his Theorems~7.3, 19.1 and~20.1, and (v) is his formula~(21.21).

Sibuya establishes these statements for the equation $g'' = P(t)\,g$, where $P(t) = t^m + a_1 t^{m-1} + \dots + a_m$ and $a_1, \dots, a_m$ are arbitrary complex numbers (his equation~(6.1)).
For $m=3$ and the equation $g'' = (t^3 + b\,t + \mu)\,g$ with $b \in \C$, point (i) gives a unique solution $f(\cdot, b, \mu)$ such that $f(t, b, \mu) = (1 + o(1))\,t^{-3/4}e^{-\Phi(t) - b\,t^{1/2}}$ as $t \to +\infty$ on the real axis.
This function is entire with respect to $(t, b, \mu)$, and $f(\cdot, 0, \mu) = f(\cdot, \mu)$.
Points (ii) to (v) hold for it, with the asymptotics of (ii) replaced by
\begin{equation*}
  \begin{gathered}
  f(t, b, \mu) = \bigl(1 + o(1)\bigr)\,t^{-3/4}e^{-\Phi(t) - b\,t^{1/2}} , \\
  \partial_t f(t, b, \mu) = -\bigl(1 + o(1)\bigr)\,t^{3/4}e^{-\Phi(t) - b\,t^{1/2}} ,
  \end{gathered}
\end{equation*}
the functions $F=f(0, b, \cdot)$ and $G=\partial_t f(0, b, \cdot)$ in (iv), and $f_1(t, b, \mu) = f(\omega^{-1}t, \omega^3 b, \omega^2\mu)$ in (v).

We now return to \eqref{eq:sibuya}.
For $\delta \in (0, \pi)$, we denote $\Sigma_\delta = \{\mu \in \C^*,\ |\arg\mu| \le \pi - \delta\}$, and we set
\begin{equation}\label{eq:Km}
  K_m = \frac{\B_m}{2\cos\frac\pi m} .
\end{equation}
For $\mu \in \C \setminus (-\infty, 0]$, we set $L(\mu) = \int_0^\infty\bigl[(t^m + \mu)^{1/2} - t^{m/2}\bigr]\,dt$.
Sibuya shows \cite[Theorem~19.1]{Sibuya:1975} that, uniformly for $\mu \in \Sigma_\delta$, as $|\mu| \to \infty$,
\begin{equation*}
  F(\mu) = \bigl(1 + o(1)\bigr)\,\mu^{-1/4}e^{L(\mu)} , \qquad G(\mu) = -\bigl(1 + o(1)\bigr)\,\mu^{1/4}e^{L(\mu)} .
\end{equation*}
These are the leading-order WKB approximations of $f$ and $\partial_t f$ at $t = 0$.
Shin, who works with the same solution $f$, improves these $o(1)$ to $O(|\mu|^{-\rho})$ \cite[Theorem~4.1]{Shin:2010}.
The function $L$ is holomorphic in $\C \setminus (-\infty, 0]$, and the change of variable $t = \mu^{1/m}u$ shows that $L(\mu) = K_m\mu^\rho$ for $\mu > 0$, with $K_m = \int_0^\infty\bigl[\sqrt{u^m + 1} - u^{m/2}\bigr]\,du$.
This equality thus holds in $\C \setminus (-\infty, 0]$.
An integration by parts, the change of variable $v = u^m$ and Euler's reflection formula give the above value of $K_m$.
Shin's theorem thus reads as follows.

\begin{proposition}\label{th:A}
Let $\delta \in (0, \pi)$.
Uniformly for $\mu \in \Sigma_\delta$, as $|\mu| \to \infty$, the functions $F(\mu) = f(0, \mu)$ and $G(\mu) = \partial_t f(0, \mu)$ of Proposition~\ref{p:sibuya-globale} satisfy
\begin{equation*}
  F(\mu) = \mu^{-1/4} e^{K_m \mu^\rho} \Bigl[1 + O\bigl(|\mu|^{-\rho}\bigr)\Bigr] ,
  \qquad
  G(\mu) = -\mu^{1/4} e^{K_m \mu^\rho} \Bigl[1 + O\bigl(|\mu|^{-\rho}\bigr)\Bigr] .
\end{equation*}
\end{proposition}

\section{The projective configuration}\label{sec:config}

\subsection{The polygon of sectors}\label{sec:sous-dominantes}

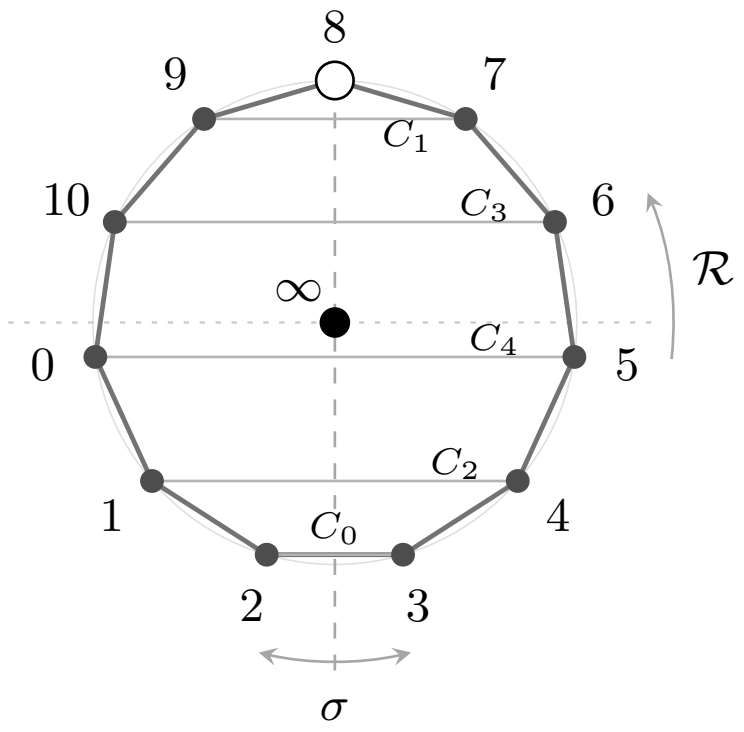
\begin{figure}[!htb]
\centering
\begin{tikzpicture}[scale=1.6]
  \foreach \j in {0,...,10} {
    \pgfmathsetmacro\a{-180+(4*\j+1)*180/22}
    \coordinate (P\j) at (\a:1);
    \coordinate (L\j) at (\a:1.22);
  }
  \draw[gray!25, line width=0.3pt] (0,0) circle (1);
  \draw[gray!45, line width=0.4pt, dash pattern=on 1pt off 2pt] (-1.35,0) -- (1.35,0);
  \draw[gray!70, dashed, line width=0.5pt] (0,1) -- (0,-1.45);
  \draw[<->, >=stealth, gray!70, line width=0.5pt] (-103:1.4) arc[start angle=-103, end angle=-77, radius=1.4];
  \node[black] at (-90:1.6) {\small $\sigma$};
  \draw[black!55, line width=0.9pt] (P0)--(P1)--(P2)--(P3)--(P4)--(P5)--(P6)--(P7)--(P8)--(P9)--(P10)--cycle;
  \foreach \a/\b in {2/3, 9/7, 1/4, 10/6, 0/5} { \draw[gray!60, line width=0.5pt] (P\a) -- (P\b); }
  \node[black, fill=white, inner sep=0.6pt] at (0,-0.85) {\scriptsize $C_0$};
  \node[black] at (0.30,0.77) {\scriptsize $C_1$};
  \node[black] at (0.50,-0.585) {\scriptsize $C_2$};
  \node[black] at (0.62,0.485) {\scriptsize $C_3$};
  \node[black] at (0.66,-0.072) {\scriptsize $C_4$};
  \foreach \j in {0,...,7,9,10} { \fill[black!70] (P\j) circle (1.4pt); }
  \draw[black, line width=0.5pt, fill=white] (P8) circle (2.2pt);
  \fill[black] (0,0) circle (1.8pt);
  \node[black] at (-0.15,0.13) {\small $\infty$};
  \foreach \j in {0,...,10} { \node[black] at (L\j) {\small $\j$}; }
  \draw[->, >=stealth, gray!70, line width=0.5pt] (-6.2:1.4) arc[start angle=-6.2, end angle=22.5, radius=1.4];
  \node[black] at (8.2:1.58) {\small $\mathcal R$};
\end{tikzpicture}
\caption{The polygon of sectors ($m = 9$).}
\label{fig:polygone}
\end{figure}

We define here a combinatorial object that helps organize the data and set up the proofs.
For $j \in \Z/(m+2)\Z$, we set $\theta_j = \theta_0 + 2j\theta_* = -\pi + \frac{(4j+1)\theta_*}{2}$, where $\theta_0$ and $\theta_*$ are given by~\eqref{eq:theta0}.
In particular, $\theta_{n+1} = -\frac{\theta_*}2$.
The polygon inscribed in the unit circle, with vertices $j \in \Z/(m+2)\Z$ placed at the angles $\theta_j$, is called the polygon of sectors: the vertex $j$ represents the sector $e^{i\theta_0}S_j$, whose bisector is $\arg x = \theta_j$ (see Figure~\ref{fig:polygone}).
The rotation $x \mapsto \omega x$, where $\omega$ is given by~\eqref{eq:omega}, maps $e^{i\theta_0}S_j$ onto $e^{i\theta_0}S_{j+1}$, and the reflection $x \mapsto -\bar x$ across the imaginary axis maps $e^{i\theta_0}S_j$ onto $e^{i\theta_0}S_{n+1-j}$.
They induce on the vertices the permutations $\mathcal R : j \mapsto j+1$ and $\sigma : j \mapsto n+1-j$.
The centre of the polygon, denoted by $\infty$, represents the point $x = 0$, which is fixed by the rotation and by the reflection.

A chord is a set $\{a, b\}$ made of two distinct vertices.
The short arc and the level of a chord $\{a, b\}$ are those of the pair of sectors $e^{i\theta_0}S_a$ and $e^{i\theta_0}S_b$ (Sections~\ref{sec:secteurs-intro} and~\ref{sec:comptage-intro}): the level is the number $\ell$ of vertices on the short arc, with $0 \le \ell \le n$.
The chords of level $0$ are the sides of the polygon.
As for $\P_n^\ell$ in the introduction, we associate with a chord $\{a, b\}$ of level $\ell \ge 1$ an eigenvalue problem, that is, find the solutions of~\eqref{eq:eqdiff} that decay in $e^{i\theta_0} S_a$ and in $e^{i\theta_0} S_b$.
We also consider the problem
\begin{equation}\label{eq:Pl}
  \begin{cases}
    -g''(t) + \bigl(t^{m} + e^{-2i(\ell+1)\theta_*}\lambda\bigr) g(t) = 0 , \\
    g(t) \to 0 \ \text{as } |t| \to +\infty \text{ in } S_0 \text{ and in } S_{\ell+1}.
  \end{cases}
\end{equation}
For $\ell = n$, $e^{-2i(n+1)\theta_*}\lambda = -e^{2i\theta_0}\lambda$ is the parameter $\mu$ of~\eqref{eq:sibuya}. Problem~\eqref{eq:Pl} is then the $L^2$ problem for $\P_n$, written in the variable $t$, since $\R_-$ and $\R_+$ are inside $e^{i\theta_0}S_0$ and $e^{i\theta_0}S_{n+1}$ respectively.

A ray is a set $\{j, \infty\}$ made of a vertex and the centre.
We associate with it the Dirichlet problem, that is, find the solutions of~\eqref{eq:eqdiff} that decay in $e^{i\theta_0}S_j$ and vanish at $x = 0$.

A symmetric chord is a chord of the form $\{a, \sigma(a)\}$.
The involution $\sigma$ has a unique fixed point $j_*$, with $\theta_{j_*} = (-1)^n\frac\pi2$ (see Figure~\ref{fig:polygone}).
The directions $\theta_a$ and $\theta_{\sigma(a)}$ are symmetric with respect to the imaginary axis: $\theta_{\sigma(a)} \equiv \pi - \theta_a \cmod{2\pi}$.
For a symmetric chord, we denote by $a$ the right endpoint, with $|\theta_a| < \frac\pi2$, and by $b = \sigma(a)$ the other one.
The sign of the chord is $+1$ if the short arc lies below the real axis, and $-1$ otherwise.

\begin{lemme}\label{l:cordes}\enbloc\leavevmode
\begin{enumerate}
\item[(i)]
For $\ell \in \{0, \dots, n\}$, the only symmetric chord of level $\ell$ is $C_\ell = \{q, n+1-q\}$, where $2q \equiv n - \ell \cmod{m+2}$.
We denote by $a_\ell$ its right endpoint, and we set $b_\ell = \sigma(a_\ell)$.
Its sign $s_\ell$ is $(-1)^{n-\ell}$, and $a_\ell = n+1-q$ if $s_\ell = 1$, $a_\ell = q$ otherwise.
Finally, $\theta_{a_\ell} = -s_\ell\bigl(\frac\pi2 - (\ell+1)\theta_*\bigr)$.
\item[(ii)]
Every chord $\{j, k\}$ of level $\ell$ is the image of $C_\ell$ under the rotation that adds $r$ to each vertex, where $2r \equiv j + k - (n+1) \cmod{m+2}$.
For $1 \le \ell \le n$, if $c = b_\ell + s_\ell$ denotes the neighbour of $b_\ell$ on the short arc of $C_\ell$, the chord $\{a_\ell, c\}$ is the image of $C_{\ell-1}$ under the rotation that adds $r$ to each vertex, where $2r \equiv s_\ell \cmod{m+2}$.
\item[(iii)]
For $\ell \ge 1$, the problem $\P_n^\ell$ of the introduction is that of the chord $C_\ell$.
It has the same eigenvalues as~\eqref{eq:Pl}.
\end{enumerate}
\end{lemme}

\begin{proof}
(i) A chord $\{j, k\}$ is symmetric if and only if $j + k \equiv n+1$, and its level is $\ell$ if and only if $k - j \equiv \pm(\ell+1) \cmod{m+2}$.
Exchanging $j$ and $k$ if necessary, we take the sign $+$.
Then $2j \equiv n - \ell$, which has a unique solution $q$ since $m+2$ is odd.
The only symmetric chord of level $\ell$ is thus $C_\ell = \{q, n+1-q\}$, and its short arc runs counterclockwise from $q$ to $n+1-q$.
This arc is invariant under $\sigma$ and contains $\ell$ vertices.
If $\ell$ is odd, its middle vertex is the fixed point $j_*$, at angle $(-1)^n\frac\pi2$.
If $\ell$ is even, it does not contain $j_*$, and it is centred at the opposite point, at angle $-(-1)^n\frac\pi2$.
In both cases, it is centred at $-(-1)^{n-\ell}\frac\pi2$.
It thus lies below the real axis if and only if $n - \ell$ is even, which gives $s_\ell = (-1)^{n-\ell}$, and its endpoints are at $-s_\ell\frac\pi2 \pm (\ell+1)\theta_*$.
Counterclockwise, an arc below the real axis runs from left to right, which gives $a_\ell$ and $\theta_{a_\ell}$.

(ii) The rotation $j \mapsto j + r$ preserves the level, and it adds $2r$ to the sum of the indices.
A chord of level $\ell$ is determined by this sum: if $k - j \equiv \ell + 1$, then $2j \equiv (j + k) - (\ell + 1)$.
The sum for $C_\ell$ is $n+1$, which proves the first assertion.
The chord $\{a_\ell, c\}$ has level $\ell - 1$, and its sum is $n + 1 + s_\ell$.
The second assertion thus follows from the first one at level $\ell - 1$.

(iii) The sectors of $\P_n^\ell$ are symmetric with respect to the imaginary axis and separated by $\ell$ other sectors.
They thus form $C_\ell$, by (i).
Since $\omega^{m+2} = 1$, we have $\omega^{qm} = \omega^{-2q}$.
Since $2q \equiv n - \ell$, we also have $-\omega^{2q}e^{2i\theta_0} = e^{-2i(\ell+1)\theta_*}$.
A function $g$ thus solves~\eqref{eq:sibuya}, with $\mu = -e^{2i\theta_0}\lambda$, if and only if $h(t) = g(\omega^q t)$ solves the equation in~\eqref{eq:Pl}.
The rotation $t \mapsto \omega^q t$ maps $S_0$ onto $S_q$ and $S_{\ell+1}$ onto $S_{n+1-q}$, which gives the same eigenvalues.
\end{proof}

\begin{remarque}\label{r:shin-H}
For $\ell \ge 1$, the problem $\P_n^\ell$ has the same eigenvalues as Shin's problem $H_\ell$ \cite{Shin:2005}.
If $\ell \equiv n \cmod{2}$, then $(-1)^\ell (it)^m = i\,t^m$, and Shin's half-lines $\arg t = -\frac\pi2 \pm (\ell+1)\theta_*$ are the bisectors of $e^{i\theta_0} S_{a_\ell}$ and $e^{i\theta_0} S_{b_\ell}$, with $s_\ell = 1$.
Otherwise, $(-1)^\ell(it)^m = -i\,t^m$, and the change $t \mapsto -t$ leads back to $i\,t^m$, the half-lines becoming those of $C_\ell$, with $s_\ell = -1$.
\end{remarque}

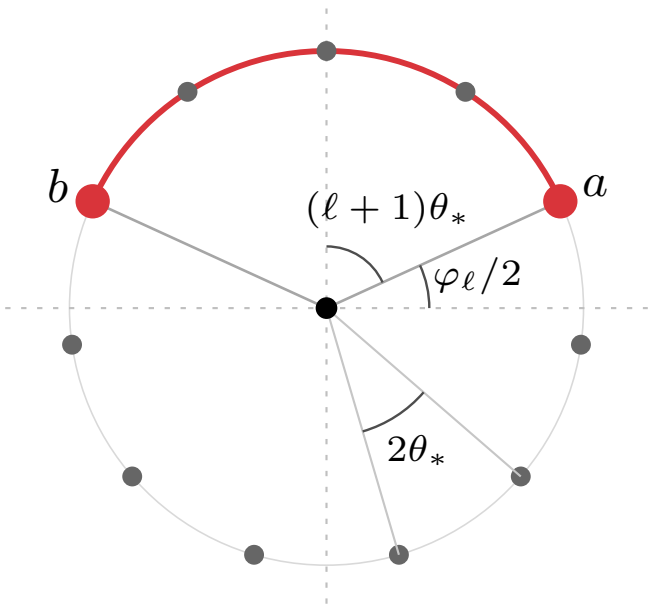
\begin{figure}[!htb]
\centering
\begin{tikzpicture}
  \definecolor{niveautrois}{HTML}{D9343A}
  \begin{scope}[scale=1.7]
    \pgfmathsetmacro\ta{-180+25*180/22}
    \pgfmathsetmacro\tb{-180+41*180/22}
    \pgfmathsetmacro\tc{-180+13*180/22}
    \pgfmathsetmacro\td{-180+17*180/22}
    \foreach \j in {0,...,10} {
      \pgfmathsetmacro\a{-180+(4*\j+1)*180/22}
      \coordinate (P\j) at (\a:1);
    }
    \draw[gray!30, line width=0.3pt] (0,0) circle (1);
    \draw[gray!50, line width=0.4pt, dash pattern=on 1pt off 2pt] (-1.25,0) -- (1.25,0);
    \draw[gray!50, line width=0.4pt, dash pattern=on 1pt off 2pt] (0,-1.15) -- (0,1.2);
    \draw[niveautrois, line width=1.1pt] (\ta:1) arc[start angle=\ta, end angle=\tb, radius=1];
    \draw[gray!70, line width=0.5pt] (0,0) -- (\ta:1);
    \draw[gray!70, line width=0.5pt] (0,0) -- (\tb:1);
    \foreach \j in {0,...,5,7,8,9} { \fill[black!60] (P\j) circle (1.1pt); }
    \fill[niveautrois] (P6) circle (1.9pt);
    \fill[niveautrois] (P10) circle (1.9pt);
    \node[black] at (\ta:1.15) {\small $a$};
    \node[black] at (\tb:1.15) {\small $b$};
    \draw[black!70, line width=0.45pt] (0:0.4) arc[start angle=0, end angle=\ta, radius=0.4];
    \node[black] at (\ta/2:0.6) {\scriptsize $\varphi_\ell/2$};
    \draw[black!70, line width=0.45pt] (\ta:0.24) arc[start angle=\ta, end angle=90, radius=0.24];
    \node[black] at (58:0.45) {\scriptsize $(\ell+1)\theta_*$};
    \draw[gray!45, line width=0.4pt] (0,0) -- (P3);
    \draw[gray!45, line width=0.4pt] (0,0) -- (P4);
    \draw[black!70, line width=0.45pt] (\tc:0.5) arc[start angle=\tc, end angle=\td, radius=0.5];
    \node[black, fill=white, inner sep=1pt] at ({(\tc+\td)/2}:0.66) {\scriptsize $2\theta_*$};
    \fill[black] (0,0) circle (1.2pt);
  \end{scope}
\end{tikzpicture}
\caption{The angles of the chord $C_3$ ($m = 9$).}
\label{fig:angles}
\end{figure}

For $0 \le \ell \le n$, we set
\begin{equation}\label{eq:vartheta}
  \varphi_\ell = \pi - 2(\ell+1)\theta_* ,
\end{equation}
so that $\theta_{a_\ell} = -s_\ell\,\varphi_\ell/2$ by Lemma~\ref{l:cordes}~(i) (see Figure~\ref{fig:angles}).

\begin{lemme}\label{l:localisation}
Every eigenvalue $\lambda$ of $\P_n^\ell$ satisfies $\lambda \ne 0$ and $|\arg\lambda| < \varphi_\ell$.
\end{lemme}

\begin{proof}
Let $u$ be an eigenfunction of $\P_n^\ell$, the problem of the chord $C_\ell = \{a, b\}$ (Lemma~\ref{l:cordes}~(iii)).
Let $\theta \in \{\theta_a, \theta_b\}$ and $v(t) = u(t e^{i\theta})$ for $t \ge 0$.
Since $i\,e^{i(m+2)\theta} = 1$, $v'' = (t^m - e^{2i\theta}\lambda)\,v$, and $v$ decays exponentially.
Multiplying by $\bar v$ and integrating over $[0, +\infty)$, we get, with $P_\theta = \int_0^\infty (|v'|^2 + t^m|v|^2)\,dt$, $N_\theta = \int_0^\infty |v|^2\,dt$ and $\zeta = u'(0)\,\overline{u(0)}$,
\begin{equation*}
  \zeta + e^{-i\theta}P_\theta = \lambda\, e^{i\theta}N_\theta .
\end{equation*}
Let $s = s_\ell$.
By Lemma~\ref{l:cordes}~(i), and since $\theta_b = \pi - \theta_a$, $e^{-i\theta_a} = e^{is\varphi_\ell/2}$ and $e^{-i\theta_b} = -e^{-is\varphi_\ell/2}$.
The difference of the identities for $\theta_a$ and $\theta_b$ gives
\begin{equation*}
  e^{is\varphi_\ell/2}P_a + e^{-is\varphi_\ell/2}P_b = \lambda\,\bigl(e^{-is\varphi_\ell/2}N_a + e^{is\varphi_\ell/2}N_b\bigr) .
\end{equation*}
The four integrals are positive, and $0 < \frac{\varphi_\ell}2 < \frac\pi2$.
The real parts of the two combinations are $(P_a + P_b)\cos\frac{\varphi_\ell}2 > 0$ and $(N_a + N_b)\cos\frac{\varphi_\ell}2 > 0$, and the ratio of the imaginary part to the real part has modulus $< \tan\frac{\varphi_\ell}2$, so both are nonzero, with argument in $(-\frac{\varphi_\ell}2, \frac{\varphi_\ell}2)$.
Hence $\lambda \ne 0$ and $|\arg\lambda| < \varphi_\ell$.
\end{proof}

In particular, the real eigenvalues of $\P_n^\ell$ are positive.
For $\ell = n$, $\varphi_n = \theta_*$, and the spectrum of $\P_n$, which consists only of eigenvalues (Lemma~\ref{l:compacte}), is contained in the open sector $|\arg\lambda| < \theta_*$: this is Theorem~2 of Shin \cite{Shin:2001}.

\subsection{The bundle of solutions and its projectivization}\label{sec:fibre}

For each $\lambda$, the solutions of~\eqref{eq:eqdiff} form a two-dimensional complex vector space $E_\lambda$.
As $\lambda$ runs over $\C$, these spaces form a holomorphic vector bundle $E$ over $\C$.
The Cauchy data $u \mapsto (u(0), u'(0))$ give a holomorphic trivialization of $E$, in which the Wronskian is the determinant.

Recall that $f(\cdot, \mu)$ is Sibuya's solution of~\eqref{eq:sibuya}.
For $j \in \Z/(m+2)\Z$, we have $i\,e^{i(m+2)\theta_j} = 1$, and the function
\begin{equation}\label{eq:uj}
  u_j(x, \lambda) = f\bigl(e^{-i\theta_j}x,\ \Lambda_j(\lambda)\bigr) , \qquad \Lambda_j(\lambda) = -e^{2i\theta_j}\lambda ,
\end{equation}
is a solution of~\eqref{eq:eqdiff}.
When $x$ runs over the sector $e^{i\theta_0}S_j$, whose bisector is $\arg x = \theta_j$, the point $e^{-i\theta_j}x$ runs over $S_0$.
By Proposition~\ref{p:sibuya-globale}~(iii), $u_j$ decays in this sector, and every solution linearly independent of $u_j$ grows exponentially along every half-line from $0$ inside the sector.
Writing $\mathbf F_j(\lambda)$ for the Cauchy data of $u_j$ at $0$, we get by~\eqref{eq:uj}
\begin{equation}\label{eq:Fj}
  \mathbf F_j(\lambda) = \bigl(u_j(0,\lambda), u_j'(0,\lambda)\bigr) = \bigl(F(\Lambda_j(\lambda)),\ e^{-i\theta_j}G(\Lambda_j(\lambda))\bigr) ,
\end{equation}
with $F(\mu) = f(0, \mu)$ and $G(\mu) = \partial_t f(0, \mu)$.
For $j, k \in \Z/(m+2)\Z$, we set $W_{jk} = \det(\mathbf F_j, \mathbf F_k)$, so that $W_{jk} = W[u_j, u_k]$, where $W[f, g] = f g' - f' g$ denotes the Wronskian of two functions.
It is an entire function of order at most $\rho$.
The eigenvalues of the problem of the chord $\{a, b\}$ are the zeros of $W_{ab}$.

The $u_j$ are nowhere vanishing holomorphic sections of $E$, and $\mathbf F_j$ is their expression in the above trivialization by the Cauchy data.
Recalling from~\eqref{eq:omega} that $\omega = e^{2i\theta_*}$, we still denote by $\mathcal R$ the rotation $u \mapsto u(\omega^{-1}\,\cdot\,)$, which is a linear isomorphism from $E_{\omega^2\lambda}$ onto $E_\lambda$.
The involution $\sigma$ of the introduction extends to holomorphic functions by $\sigma u(x) = \overline{u(-\bar x)}$, and it is an antilinear isomorphism from $E_\lambda$ onto $E_{\bar\lambda}$.
We have $\mathcal R^{m+2} = \mathrm{id}$, $\sigma^2 = \mathrm{id}$ and $\sigma\mathcal R\sigma = \mathcal R^{-1}$, since $\overline{\omega^{-1}} = \omega$.
Together, $\mathcal R$ and $\sigma$ generate a dihedral group of order $2(m+2)$.
It lifts to $E$ the action on $\C$ of the dihedral group generated by $\lambda \mapsto \omega^2\lambda$ and $\lambda \mapsto \bar\lambda$.
For a function $g$ of $\lambda$, we set $g^*(\lambda) = \overline{g(\bar\lambda)}$, componentwise if $g$ is vector-valued.

\begin{lemme}\label{l:regles}
The group generated by $\mathcal R$ and $\sigma$ permutes the sections $u_j$ as it permutes the vertices of the polygon of sectors (see Figure~\ref{fig:polygone}):
\begin{equation*}
  \mathcal R\,u_j(\cdot, \omega^2\lambda) = u_{j+1}(\cdot, \lambda) , \qquad \sigma u_j(\cdot, \lambda) = u_{\sigma(j)}(\cdot, \bar\lambda) .
\end{equation*}
The Cauchy data of $\mathcal R u$ and $\sigma u$ are $\bigl(u(0), \omega^{-1}u'(0)\bigr)$ and $\bigl(\overline{u(0)}, -\overline{u'(0)}\bigr)$ respectively.
Moreover:
\begin{enumerate}
\item[(i)]
Rotation: for every integer $r$,
$
  W_{j+r, k+r}(\lambda) = \omega^{-r}\, W_{jk}(\omega^{2r}\lambda)
$.
\item[(ii)]
Sides: $W_{j, j+1} = 2\,e^{-i\theta_j}\omega^{m/4}$ is a constant of modulus $2$.
\item[(iii)]
$\PT$ symmetry: $\mathbf F_{\sigma(j)} = \operatorname{diag}(1, -1)\,\mathbf F_j^*$, and $W_{\sigma(j)\sigma(k)} = -W_{jk}^*$.
In particular, $W_{j\sigma(j)}$ is real on $\R$.
\end{enumerate}
\end{lemme}

\begin{proof}
Since $\theta_{j+1} = \theta_j + 2\theta_*$, $e^{-i\theta_{j+1}} = \omega^{-1}e^{-i\theta_j}$ and $\Lambda_{j+1}(\lambda) = \Lambda_j(\omega^2\lambda)$, which gives the first relation.
Next, $\theta_{\sigma(j)} = -\pi - \theta_j$ (Section~\ref{sec:sous-dominantes}), so that $e^{-i\theta_{\sigma(j)}} = -\overline{e^{-i\theta_j}}$ and $\Lambda_{\sigma(j)} = \Lambda_j^*$.
Since $\overline{\bar t^{\,m}} = t^m$, for every $\mu \in \C$, the function $t \mapsto \overline{f(\bar t, \bar\mu)}$ is a solution of~\eqref{eq:sibuya} with the same asymptotics as $f(\cdot, \mu)$ on $\R_+$, where $\Phi$ is real.
By the uniqueness in Proposition~\ref{p:sibuya-globale}~(i), $\overline{f(\bar t, \bar\mu)} = f(t, \mu)$.
For $x \in \C$, let $t = e^{-i\theta_{\sigma(j)}}x$, so that $\bar t = -e^{-i\theta_j}\bar x$.
Then
\begin{equation*}
  \begin{aligned}
  \sigma u_j(x, \lambda) &= \overline{u_j(-\bar x, \lambda)} = \overline{f\bigl(\bar t, \Lambda_j(\lambda)\bigr)} = f\bigl(t, \overline{\Lambda_j(\lambda)}\bigr) \\
  &= f\bigl(t, \Lambda_{\sigma(j)}(\bar\lambda)\bigr) = u_{\sigma(j)}(x, \bar\lambda) ,
  \end{aligned}
\end{equation*}
which is the second relation.
Taking $x = 0$ in $\partial_x\bigl(u(\omega^{-1}x)\bigr) = \omega^{-1}u'(\omega^{-1}x)$ and $\partial_x\bigl(\overline{u(-\bar x)}\bigr) = -\overline{u'(-\bar x)}$ gives the Cauchy data of $\mathcal R u$ and $\sigma u$.
Moreover, $\mathbf F_{j+1}(\lambda) = \operatorname{diag}(1, \omega^{-1})\,\mathbf F_j(\omega^2\lambda)$, and this matrix multiplies determinants by $\omega^{-1}$, which gives (i).
With $t = e^{-i\theta_0}x$ and $\mu = \Lambda_0(\lambda)$, we have $u_0(x) = f(t, \mu)$ and, since $e^{-i\theta_1} = \omega^{-1}e^{-i\theta_0}$ and $\Lambda_1(\lambda) = \omega^2\mu$, $u_1(x) = f_1(t, \mu)$, where $f_1$ is the function of Proposition~\ref{p:sibuya-globale}~(v).
Since $\partial_x = e^{-i\theta_0}\partial_t$, this gives $W_{01} = 2\,e^{-i\theta_0}\omega^{m/4}$.
Rule (i) then gives $W_{j,j+1} = \omega^{-j}\,W_{01} = 2\,e^{-i\theta_j}\omega^{m/4}$, since $e^{-i\theta_j} = \omega^{-j}e^{-i\theta_0}$.
This is (ii).
Finally, the first formula of (iii) is the action of $\sigma$ on the Cauchy data.
The second one follows from the fact that $\operatorname{diag}(1, -1)$ has determinant $-1$.
\end{proof}

For $0 \le \ell \le n$, the symmetric Wronskian of level $\ell$ is the function
\begin{equation}\label{eq:Delta}
  \Delta_\ell = W_{a_\ell b_\ell} .
\end{equation}
It is an entire function of $\lambda$ of order at most $\rho$, and it is real on $\R$ by rule~(iii) of Lemma~\ref{l:regles}, since $b_\ell = \sigma(a_\ell)$.
For $\ell \ge 1$, it is the spectral determinant of $\P_n^\ell$ defined in Section~\ref{sec:secteurs-intro}, since $\P_n^\ell$ is the problem of $C_\ell$ (Lemma~\ref{l:cordes}~(iii)).
It is also called the Fredholm determinant (Voros \cite{Voros:1983vr}).
For $\ell = 0$, the chord $C_0$ is a side, and $\Delta_0$ is a constant by rule~(ii) of Lemma~\ref{l:regles}.

\begin{lemme}\label{l:valeurs-zero}
For $0 \le \ell \le n$, we have
$
\displaystyle\Delta_\ell(0) = \frac{2\sin\bigl((\ell+1)\theta_*\bigr)}{\sin\theta_*} .
$
In particular, $\Delta_0 = 2$ and $\Delta_n(0) = 1\big/\sin\frac{\theta_*}2$.
\end{lemme}

\begin{proof}
At $\lambda = 0$, all the parameters $\Lambda_j$ vanish, so that $\mathbf F_j(0) = \bigl(F(0), e^{-i\theta_j}G(0)\bigr)$ and $W_{jk}(0) = F(0)G(0)\bigl(e^{-i\theta_k} - e^{-i\theta_j}\bigr)$.
For $j = 0, k = 1$, $|e^{-i\theta_1} - e^{-i\theta_0}| = 2\sin\theta_*$ and $|W_{01}| = 2$ by rule~(ii) of Lemma~\ref{l:regles}, so that $|F(0)G(0)| = 1/\sin\theta_*$.
For the chord $C_\ell$, $\theta_{b_\ell} = \pi - \theta_{a_\ell}$ and $\theta_{a_\ell} = -s_\ell\,\varphi_\ell/2$, hence $e^{-i\theta_{b_\ell}} - e^{-i\theta_{a_\ell}} = -2\cos\theta_{a_\ell} = -2\cos\frac{\varphi_\ell}2 = -2\sin\bigl((\ell+1)\theta_*\bigr)$, and $\Delta_\ell(0) = -2F(0)G(0)\sin\bigl((\ell+1)\theta_*\bigr)$.
Finally, $F(0) > 0 > G(0)$.
Indeed, the solution $v = f(\cdot, 0)$ of $v'' = t^m v$ is real on $\R$ by the uniqueness in Sibuya's theorem (Proposition~\ref{p:sibuya-globale}~(i)), since $\bar v$ solves the same equation, with the same asymptotics as $t \to +\infty$.
It is positive for large $t$ by these asymptotics, and it does not vanish on $[0, +\infty)$.
Otherwise, let $t_0 \ge 0$ be such that $v(t_0) = 0$.
By uniqueness for the Cauchy problem, $v'(t_0) \ne 0$, and replacing $v$ by $-v$ if necessary, we may assume that $v'(t_0) > 0$.
As long as $v > 0$, $v'' \ge 0$ and $v' \ge v'(t_0)$, so that $v(t) \ge v'(t_0)(t - t_0)$ for $t \ge t_0$, and $v$ does not tend to $0$.
Hence $v$ is positive and convex on $[0, +\infty)$. It decreases to $0$.
The last formula follows from $\sin\bigl((n+1)\theta_*\bigr) = \cos\frac{\theta_*}2$.
\end{proof}

We denote by $\spec(C_\ell)$ the set of zeros, counted with multiplicity, of the symmetric Wronskian $\Delta_\ell$ defined by~\eqref{eq:Delta}.
It is empty for $\ell = 0$ ($\Delta_0 = 2$), and invariant under complex conjugation for every $\ell$, since $\Delta_\ell$ is real on $\R$.
If $\{j, k\}$ is a chord of level $\ell$, the zeros of $W_{jk}$ form the set $\omega^{n+1-j-k}\spec(C_\ell)$, by the following lemma.

\begin{lemme}\label{l:lieux}
Let $\{j, k\}$ be a chord of level $\ell$, and $r$ such that $2r \equiv j + k - (n+1) \cmod{m+2}$.
Then $W_{jk}(\lambda) = \varepsilon\,\omega^{-r}\Delta_\ell(\omega^{2r}\lambda)$, with $\varepsilon = 1$ if $k - j \equiv -s_\ell(\ell+1)$, that is, if $(j, k) = (a_\ell + r, b_\ell + r)$, and $\varepsilon = -1$ otherwise.
\end{lemme}

\begin{proof}
We write $C_\ell = \{a, b\}$, with $a = a_\ell$ and $b = b_\ell$, so that $W_{ab} = \Delta_\ell$.
By Lemma~\ref{l:cordes}~(ii), $\{j, k\} = \{a + r, b + r\}$.
By Lemma~\ref{l:cordes}~(i), $b - a \equiv -s_\ell(\ell+1)$, so that $(j, k) = (a + r, b + r)$ if and only if $k - j \equiv -s_\ell(\ell+1)$.
Rule~(i) of Lemma~\ref{l:regles} gives $W_{a+r, b+r}(\lambda) = \omega^{-r}W_{ab}(\omega^{2r}\lambda) = \omega^{-r}\Delta_\ell(\omega^{2r}\lambda)$.
Exchanging $j$ and $k$ changes the sign.
\end{proof}

For each $\lambda$, the set $E_\lambda \setminus \{0\}$ of nonzero solutions of~\eqref{eq:eqdiff} is invariant under the dilations $u \mapsto c\,u$, $c \in \C^*$.
Its quotient by these dilations is a complex projective line, which we denote by $\mathbb P(E_\lambda)$.
As $\lambda$ runs over $\C$, these lines form a holomorphic bundle $\mathbb P(E)$ over $\C$, the projectivization of $E$.
We denote by $[u]$ the point of the fibre over $\lambda$ defined by a nonzero solution $u$.
The subdominant solution $u_j$ defines the point $p_j(\lambda) = [u_j(\cdot, \lambda)]$. The map $p_j$ is a holomorphic section of the bundle, since $u_j$ is entire in $\lambda$ and is never the zero solution.
For fixed $\lambda$, the quotient of two independent solutions has a limit in each sector $e^{i\theta_0}S_j$, its asymptotic value in the sense of Nevanlinna \cite[§9]{Nevanlinna:1932}, and up to a homography, these values are the points $p_j(\lambda)$.

The trivialization of $E$ by the Cauchy data induces on its projectivization the coordinate $\chi([u]) = u'(0)/u(0) \in \C \cup \{\infty\}$.
On each fibre, $\chi$ is a coordinate, which identifies $\mathbb P(E_\lambda)$ with $\PP = \C \cup \{\infty\}$, and the map $[u] \mapsto \bigl(\lambda, \chi([u])\bigr)$ identifies $\mathbb P(E)$ with $\C \times \PP$.
The point $\chi = \infty$ is the line of solutions vanishing at $0$, that of the Dirichlet problem.
We still denote by $p_j(\lambda)$ the coordinate $\chi\bigl(p_j(\lambda)\bigr)$ of the point $p_j(\lambda)$.

The dihedral group also acts on $\mathbb P(E)$: in the coordinate $\chi$, $\mathcal R$ reads $\chi \mapsto \omega^{-1}\chi$ and $\sigma$ reads $\chi \mapsto -\bar\chi$, since the Cauchy data of $\mathcal R u$ and $\sigma u$ are $\bigl(u(0), \omega^{-1}u'(0)\bigr)$ and $\bigl(\overline{u(0)}, -\overline{u'(0)}\bigr)$ (Lemma~\ref{l:regles}).
It therefore acts on the holomorphic sections of $\mathbb P(E)$.
For such a section $p$, we denote by $\mathcal R p$ and $\sigma p$ the sections defined by
\begin{equation*}
  (\mathcal R p)(\lambda) = \mathcal R\bigl(p(\omega^2\lambda)\bigr) , \qquad (\sigma p)(\lambda) = \sigma\bigl(p(\bar\lambda)\bigr) .
\end{equation*}
Their coordinates are $\omega^{-1}\chi\bigl(p(\omega^2\lambda)\bigr)$ and $-\overline{\chi\bigl(p(\bar\lambda)\bigr)}$, which are holomorphic functions of $\lambda$ with values in $\C \cup \{\infty\}$.

The projective configuration, or simply the configuration, is the map $j \mapsto p_j$ which associates with each vertex $j$ of the polygon of sectors the section $p_j$ of the projective bundle.
For fixed $\lambda$, it maps the vertices of the polygon into the fibre $\mathbb P(E_\lambda)$, the vertex $j$ to the point $p_j(\lambda)$.
By Lemma~\ref{l:regles}, it commutes with the actions of the dihedral group on the vertices (Section~\ref{sec:sous-dominantes}) and on the sections of $\mathbb P(E)$:
\begin{equation*}
  \mathcal R\,p_j = p_{j+1} , \qquad \sigma\,p_j = p_{\sigma(j)} .
\end{equation*}
With the centre of the polygon we associate the constant section $\chi = \infty$, denoted by $p_\infty$, whose value $p_\infty(\lambda)$ is the line of solutions vanishing at $x = 0$, that of the Dirichlet problem.
The dihedral group fixes the centre, and the section $p_\infty$ is invariant, $\mathcal R\,p_\infty = \sigma\,p_\infty = p_\infty$, since $\mathcal R$ and $\sigma$ read $\chi \mapsto \omega^{-1}\chi$ and $\chi \mapsto -\bar\chi$ in the coordinate $\chi$.

The solution $u_{n+1}$ decays on $\R_+$, and we denote it by $u_+$.
The line of solutions decaying at $+\infty$ has coordinate
\begin{equation*}
  \mathfrak m(\lambda) = p_{n+1}(\lambda) = \frac{u_+'(0, \lambda)}{u_+(0, \lambda)} = e^{-i\theta_{n+1}}\,\frac{G(\Lambda_{n+1}(\lambda))}{F(\Lambda_{n+1}(\lambda))} , \qquad \Lambda_{n+1}(\lambda) = -e^{2i\theta_{n+1}}\lambda ,
\end{equation*}
with $F$ and $G$ as above.
The number $\mathfrak m(\lambda)$ is the Dirichlet-to-Neumann operator of the half-line $\R_+$, which here reduces to multiplication by a number.
Up to sign, it is also the Weyl--Titchmarsh function of $\R_+$: Titchmarsh's function $m$ \cite[§2.1, with $\alpha = 0$]{Titchmarsh:1962} is $-\mathfrak m$.

\begin{lemme}\label{l:zeros-FG}
The zeros of $F$ are the $-e_j$, where $0 < e_1 < e_2 < \cdots$ are the eigenvalues of the Dirichlet problem for $-\partial_t^2 + t^m$ on $[0, +\infty)$, and they are simple.
The zeros of $G$ are the negatives of the eigenvalues of the Neumann problem for the same operator, which are positive.
\end{lemme}

\begin{proof}
The number $F(\mu) = f(0, \mu)$ vanishes if and only if $f(\cdot, \mu)$, which decays at infinity, vanishes at $0$, that is, if $-\mu$ is an eigenvalue of the Dirichlet problem.
This problem is self-adjoint and positive, with compact resolvent, so its eigenvalues are real numbers $0 < e_1 < e_2 < \cdots$.
Similarly, $G(\mu) = \partial_t f(0, \mu)$ vanishes if and only if $-\mu$ is an eigenvalue of the Neumann problem, which is also self-adjoint and positive.
The zeros of $F$ are simple.
Indeed, at a zero $\mu$, which is real, the function $f = f(\cdot, \mu)$ is real on $\R$ by the uniqueness in Sibuya's theorem. The function $h = \partial_\mu f$ and its derivative $h' = \partial_\mu f'$ decay at infinity, by the Cauchy inequalities in $\mu$ applied to the asymptotics of $f$ and $f'$ in Proposition~\ref{p:sibuya-globale}~(ii).
From $(f h' - f' h)' = f^2$ we get $G(\mu)\,\partial_\mu F(\mu) = \int_0^\infty f(t, \mu)^2\,dt > 0$.
\end{proof}

The function $\mathfrak m$ is thus meromorphic on $\C$. Its poles and zeros lie on the half-line $\arg\lambda = \theta_*$, since $\mu = -e^{2i\theta_{n+1}}\lambda$.

\begin{proposition}\label{p:config}
Let $\lambda \in \C$.
Then:
\begin{enumerate}
\item[(i)]
For every $j$, $p_j(\lambda) = \omega^{n+1-j}\,\mathfrak m(\omega^{2j+1}\lambda)$.
\item[(ii)]
For every $j$, $p_{\sigma(j)}(\lambda) = -p_j^*(\lambda)$.
\item[(iii)]
Sides: for every $j$, $p_{j+1}(\lambda) \ne p_j(\lambda)$.
\item[(iv)]
Collisions: if $p_j(\lambda)$ and $p_k(\lambda)$ are finite, $W_{jk}(\lambda) = F(\Lambda_j)\,F(\Lambda_k)\,\bigl(p_k(\lambda) - p_j(\lambda)\bigr)$.
In all cases, for $j \ne k$, $\lambda$ is an eigenvalue of the problem of the chord $\{j, k\}$ if and only if $p_j(\lambda) = p_k(\lambda)$.
\item[(v)]
Rays: $\lambda$ is an eigenvalue of the problem of the ray $\{j, \infty\}$ if and only if $p_j(\lambda) = p_\infty(\lambda)$, that is, if $u_j(0, \lambda) = 0$.
This holds if and only if $e^{2i\theta_j}\lambda$ is an eigenvalue of the Dirichlet problem for $-\partial_t^2 + t^m$ on $[0, +\infty)$, and these numbers $\lambda$ lie on the half-line $e^{-2i\theta_j}\,(0, +\infty)$.
\end{enumerate}
\end{proposition}

\begin{proof}
In the coordinate $\chi$, the identities $\mathcal R\,p_j = p_{j+1}$ and $\sigma\,p_j = p_{\sigma(j)}$ read $p_{j+1}(\lambda) = \omega^{-1}p_j(\omega^2\lambda)$ and $p_{\sigma(j)} = -p_j^*$.
The first one gives (i) from $p_{n+1} = \mathfrak m$, since $\omega^{-2(n+1)} = \omega$, and the second one is (ii).
For (iii), $W_{j,j+1}$ does not vanish.
For (iv), if $p_j$ and $p_k$ are finite, $F(\Lambda_j)$ and $F(\Lambda_k)$ do not vanish.
Since $p_j = u_j'(0)/u_j(0)$, \eqref{eq:Fj} gives $\mathbf F_j = F(\Lambda_j)\,(1, p_j)$, and similarly for $k$, which gives the formula.
In all cases, $W_{jk} = \det(\mathbf F_j, \mathbf F_k)$ vanishes if and only if $\mathbf F_j$ and $\mathbf F_k$ are collinear, that is, if $p_j = p_k$.
For (v), the solutions that decay in $e^{i\theta_0}S_j$ are the multiples of $u_j$, so $\lambda$ is an eigenvalue of the problem of the ray $\{j, \infty\}$ if and only if $u_j(0, \lambda) = 0$, that is, if $p_j(\lambda) = \infty$.
By~\eqref{eq:Fj}, $u_j(0, \lambda) = F(\Lambda_j(\lambda))$, with $\Lambda_j(\lambda) = -e^{2i\theta_j}\lambda$, and Lemma~\ref{l:zeros-FG} gives the result.
\end{proof}

The solution $u_0$ decays on $\R_-$, and we denote it by $u_-$.
We denote by $\mathcal W = W[u_-, u_+] = W_{0,n+1}$ the Wronskian of $u_-$ and $u_+$.
By Proposition~\ref{p:config}~(iv), its zeros are the eigenvalues of $\P_n$.
Recall that $\Delta_n = W_{a_n b_n}$, where $a_n$ is the right endpoint of $C_n$ and $b_n = \sigma(a_n)$.
The chord $\{0, n+1\}$ is symmetric of level $n$, so it is $C_n$, with right endpoint $a_n = n+1$, since $\theta_{n+1} = -\frac{\theta_*}2$, and $b_n = 0$.
Hence $\Delta_n = W_{n+1,0} = -W_{0,n+1} = -\mathcal W$.

\begin{corollaire}\label{c:weyl}\sanscoupure\leavevmode
\begin{enumerate}
\item[(i)]
The number $\lambda$ is an eigenvalue of $\P_n$ if and only if
\begin{equation}\label{eq:spectre-weyl}
  \mathfrak m(\lambda) = -e^{-i\theta_*}\,\mathfrak m(\omega\lambda) ,
\end{equation}
as an equality of two points of $\C \cup \{\infty\}$.
\item[(ii)]
For real $\lambda$, $\mathfrak m(\omega\lambda) = e^{i\theta_*}\,\overline{\mathfrak m(\lambda)}$.
\item[(iii)]
For real $\lambda$ and $0 \le \ell \le n$, $\Delta_\ell(\lambda) = -2\,|F(\Lambda_{a_\ell})|^2\,\Re p_{a_\ell}(\lambda)$.
In particular, $\mathcal W(\lambda) = 2\,|F(\Lambda_{n+1})|^2\,\Re\mathfrak m(\lambda)$.
\end{enumerate}
\end{corollaire}

\begin{proof}
(i) By Proposition~\ref{p:config}~(iv), $\lambda$ is an eigenvalue of $\P_n$ if and only if $p_0(\lambda) = p_{n+1}(\lambda)$.
By Proposition~\ref{p:config}~(i), $p_{n+1} = \mathfrak m$ and $p_0(\lambda) = \omega^{n+1}\mathfrak m(\omega\lambda)$, with $\omega^{n+1} = -e^{-i\theta_*}$, hence~\eqref{eq:spectre-weyl}.

(ii) For real $\lambda$, Proposition~\ref{p:config}~(ii) with $j = n+1$ gives $p_0(\lambda) = -\overline{\mathfrak m(\lambda)}$, that is, $e^{-i\theta_*}\,\mathfrak m(\omega\lambda) = \overline{\mathfrak m(\lambda)}$.

(iii) Let $\lambda$ be real, and $a = a_\ell$, $b = b_\ell$.
Since $2\theta_a = -s_\ell\,\varphi_\ell$, with $0 < \varphi_\ell < \pi$, is not in $\pi\Z$, $\Lambda_a(\lambda)$ and $\Lambda_b(\lambda)$ are not in $(-\infty, 0)$, where the zeros of $F$ lie (Lemma~\ref{l:zeros-FG}), and the points $p_a(\lambda)$ and $p_b(\lambda)$ are finite.
Rule~(iii) of Lemma~\ref{l:regles} gives $F(\Lambda_b) = \overline{F(\Lambda_a)}$, and Proposition~\ref{p:config}~(ii) gives $p_b = -\overline{p_a}$.
By Proposition~\ref{p:config}~(iv),
\begin{equation*}
  \begin{aligned}
  \Delta_\ell &= W_{ab} = F(\Lambda_a)\,F(\Lambda_b)\,(p_b - p_a) \\
  &= -|F(\Lambda_a)|^2\,(p_a + \overline{p_a}) = -2\,|F(\Lambda_a)|^2\,\Re p_a .
  \end{aligned}
\end{equation*}
For $\ell = n$, $\mathcal W = -\Delta_n$, $a_n = n+1$ and $p_{n+1} = \mathfrak m$, which gives the last formula.
\end{proof}

For real $\lambda$, the $\PT$ symmetry reduces condition~\eqref{eq:spectre-weyl}, which involves the two points $\mathfrak m(\lambda)$ and $\mathfrak m(\omega\lambda)$, to a condition on a single one: (i) and (ii) give the equivalence
\begin{equation}\label{eq:spec-reel}
  \lambda \in \spec(\P_n) \cap \R \iff \lambda \in \R \ \text{and}\ \Re\mathfrak m(\lambda) = 0 .
\end{equation}
In the coordinate $\chi$, $\lambda \mapsto \mathfrak m(\lambda)$ is a curve in $\C \cup \{\infty\}$.
By~\eqref{eq:spec-reel}, the real eigenvalues are the real $\lambda$ for which $\mathfrak m(\lambda)$ lies on the circle
\begin{equation*}
  \mathcal C = i\R \cup \{\infty\} .
\end{equation*}

\begin{figure}[!htb]
\centering
\includegraphics[width=\textwidth]{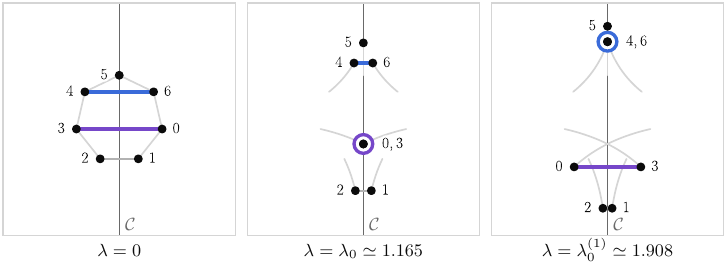}
\caption{The projective configuration ($m = 5$).}
\label{fig:config}
\end{figure}

At $\lambda = 0$, \eqref{eq:Fj} gives $p_j(0) = -g_0\,e^{-i\theta_j}$, with $g_0 = -G(0)/F(0) > 0$ (proof of Lemma~\ref{l:valeurs-zero}).
The points $p_j(0)$ are thus the vertices of a regular polygon inscribed in the circle $|\chi| = g_0$, in the order of the indices: the configuration realizes the polygon of sectors.
For real $\lambda$, the two points of a symmetric chord are symmetric to each other with respect to $\mathcal C$, and the point $p_{j_*}$ fixed by $\sigma$ lies on $\mathcal C$.
As $\lambda$ increases on $\R_+$, the two points of the symmetric chord of level $\ell$ meet on $\mathcal C$ at each positive eigenvalue of $\P_n^\ell$, and the two points of the side $C_0$ never meet (see Figure~\ref{fig:config}).

For $m = 5$, $p_0$ and $p_3$ meet at the first eigenvalue $\lambda_0 \simeq 1.165$ of $\P_2$, and $p_4$ and $p_6$ at the first eigenvalue $\lambda_0^{(1)} \simeq 1.908$ of level $1$ (see Figure~\ref{fig:config}).
The grey lines are the paths of the points $p_j$ from $\lambda = 0$, and that of $p_3$ is the curve $\mathfrak m$.
These values and the figure are obtained numerically, from the functions $F$ and $G$ evaluated in arbitrary precision.

\subsection{Cross-ratios and Wronskians}\label{sec:birapports-wronskiens}

To study possible non-real eigenvalues, we only have the criterion~\eqref{eq:spectre-weyl}, which seems hard to use.
We use instead a function of $\lambda$ built on the projective structure.
By Proposition~\ref{p:config}~(iv), the eigenvalues of the problem of the chord $\{a, b\}$ are the $\lambda \in \C$ such that $p_a(\lambda) = p_b(\lambda)$, that is, the zeros of $W_{ab}$.
The Wronskians depend on the normalization of the $u_j$, and the coordinate $\chi$ depends on the point $x = 0$ where the Cauchy data are taken.
The condition $p_a = p_b$, however, depends on none of these choices.
We therefore express it by quantities that do not depend on them either: the cross-ratios of the configuration, which are invariant under the homographies of each fibre.
Moreover, the dihedral group acts simply on them: $\mathcal R$ preserves them, and $\sigma$, which reads $\chi \mapsto -\bar\chi$, changes them into their complex conjugates.

Recall that the cross-ratio of four points $a$, $b$, $c$, $d$ of $\C \cup \{\infty\}$ is
\begin{equation*}
  [a, b, c, d] = \frac{(c - a)(d - b)}{(c - b)(d - a)} ,
\end{equation*}
and that it equals $\displaystyle\frac{c - a}{c - b}$ when $d = \infty$.

Cross-ratios can be expressed by Wronskians: by Proposition~\ref{p:config}~(iv), outside the discrete set where one of the points is infinite,
\begin{equation}\label{eq:birapport-W}
  [p_a, p_b, p_c, p_d] = \frac{W_{ac}/W_{bc}}{W_{ad}/W_{bd}} .
\end{equation}
Each $u_j$ appears once in the numerator and once in the denominator, and a change of basis of $E_\lambda$ multiplies each Wronskian by the same determinant.
The quotient $W_{ac}/W_{bc}$ is the coefficient of $u_b$ in the expansion of $u_a$ in the basis $(u_b, u_c)$.
When $a$, $b$ and $c$ are three consecutive vertices, this decomposition is Sibuya's connection formula, whose coefficients are the Stokes multipliers \cite[(21.9)]{Sibuya:1975}.
At an eigenvalue of the problem of the chord $\{a, b\}$, $u_a = D\,u_b$, so that $W_{ac}/W_{bc} = D$ for every $c$, and the cross-ratio equals $1$.
This is how cross-ratios express the condition $p_a = p_b$, that is, the eigenvalue condition.

\section{Reality and simplicity of the spectrum}\label{sec:selle}

\subsection{The symmetrized cross-ratio}\label{sec:birapport}

We fix $1 \le \ell \le n$. From now on, if the value of $\ell$ is clear from the context, we write $a = a_\ell$, $b = b_\ell$ and $s = s_\ell$.
Since $\Lambda_j(\lambda) = -e^{2i\theta_j}\lambda$ by~\eqref{eq:uj} and $\theta_b = \pi - \theta_a$, $\Lambda_a(\lambda) = -e^{2i\theta_a}\lambda$ and $\Lambda_b(\lambda) = -e^{-2i\theta_a}\lambda$.
Recall that $F(\mu) = f(0, \mu)$, where $f(\cdot, \mu)$ is Sibuya's solution of $g'' = (t^m + \mu)\,g$, so that $u_j(0, \lambda) = F(\Lambda_j(\lambda))$ by~\eqref{eq:uj}.

We denote by $\C_\pm$ the open half-plane $\pm\Im\lambda > 0$.
The sign $s=\pm 1$ tells in which half-plane the half-line $e^{-2i\theta_a}\R_+$ lies: $e^{-2i\theta_a} = e^{is\varphi_\ell} \in \C_s$ by~\eqref{eq:vartheta}, since $0 < \varphi_\ell < \pi$.
We denote by $D_\ell$ the ratio of the values at $0$ of $u_a$ and $u_b$:
\begin{equation}\label{eq:Ddef}
  D_\ell = \frac{F(\Lambda_a)}{F(\Lambda_b)} .
\end{equation}

\begin{lemme}\label{l:zeros-F}
We have $F(\mu) = F(0)\prod_j (1 + \mu/e_j)$, with the $e_j$ of Lemma~\ref{l:zeros-FG}.
In particular,
\begin{equation}\label{eq:Dl}
  D_\ell(\lambda) = \prod_j \frac{1 + \Lambda_a(\lambda)/e_j}{1 + \Lambda_b(\lambda)/e_j} .
\end{equation}
\end{lemme}

\begin{proof}
Since $F$ has order at most $\rho < 1$ (Proposition~\ref{p:sibuya-globale}~(iv)) and $F(0) \ne 0$ (proof of Lemma~\ref{l:valeurs-zero}), the Hadamard product of $F$ has genus $0$ \cite[Chapter~I, §10, Theorem~13]{Levin:1964}. Its zeros are simple (Lemma~\ref{l:zeros-FG}).
Formula~\eqref{eq:Dl} follows.
\end{proof}

Starting from $b$, the vertices of the short arc of $C_\ell$ are $c_k = b + s\,k$, $1 \le k \le \ell$, since $b + s$ is the neighbour of $b$ on this arc (Lemma~\ref{l:cordes}~(ii)), and $c_{\ell+1} = a$.
The symmetry $\sigma$ exchanges $c_k$ and $c_{\ell+1-k}$.
For $1 \le k \le \ell$, we set
\begin{equation}\label{eq:birapdouble}
    \mathfrak b_\ell^{(k)} = \frac{p_{c_k} - p_a}{p_{c_k} - p_b} , \qquad
  \CB_\ell^{(k)} = \mathfrak b_\ell^{(k)}\,\mathfrak b_\ell^{(\ell+1-k)} .
\end{equation}
The number $\mathfrak b_\ell^{(k)}(\lambda)$ is the cross-ratio of the points $p_a$, $p_b$, $p_{c_k}$ and $p_\infty$.
These are the points associated with the vertices of the quadrilateral $\{a, c_k, b, \infty\}$, made of three vertices of the polygon of sectors and its centre.
The cross-ratio is a meromorphic function of $\lambda$ which equals $1$ when $p_a = p_b$. Its zeros and poles are collisions on the sides $\{a, c_k\}$, $\{c_k, b\}$, $\{b, \infty\}$ and $\{\infty, a\}$ of the quadrilateral.
For $k = 1$, $\mathfrak b_\ell^{(1)}$ is the cross-ratio $\mathfrak b_\ell$ of Section~\ref{sec:comptage-intro}, with $c = c_1$, and $\mathfrak b_n^{(1)} = \mathfrak b$.
We take $c_k$ on the short arc because the chords $\{a, c_k\}$ and $\{c_k, b\}$ then have levels lower than $\ell$, which will allow an induction on $\ell$.
We call $\CB_\ell^{(k)}$ the symmetrized cross-ratio.
At an eigenvalue $\lambda_*$ of $\P_n^\ell$, $u_a = D_\ell(\lambda_*)\,u_b$ by~\eqref{eq:Ddef}.
By the remark at the end of Section~\ref{sec:birapports-wronskiens}, applied with $c = c_k$ and the Dirichlet point as fourth point, $\mathfrak b_\ell^{(k)}(\lambda_*) = 1$.

Our proofs of reality and of the counting rest on this identity.
At level $1$, where $c_1$ is the neighbour of $b$, the function of Dorey, Dunning and Tateo \cite{Dorey:2001}, later used by Shin \cite{Shin:2002}, whose modulus equals $1$ at every eigenvalue, is the coefficient $D_1$, and $\mathfrak b_1^{(1)}$ is its inverse up to a constant.
The symmetrized cross-ratio provides such a function at every level.
By Proposition~\ref{p:config}~(ii), $p_{\sigma(j)}(\lambda) = -\overline{p_j(\bar\lambda)}$, hence
\begin{equation}\label{eq:zPT}
  \mathfrak b_\ell^{(\ell+1-k)}(\lambda) = \frac{1}{\overline{\mathfrak b_\ell^{(k)}(\bar\lambda)}} , \qquad
  \CB_\ell^{(k)}(\lambda) = \frac{\mathfrak b_\ell^{(k)}(\lambda)}{\overline{\mathfrak b_\ell^{(k)}(\bar\lambda)}} .
\end{equation}
For real $\lambda$, $\CB_\ell^{(k)}(\lambda) = \mathfrak b_\ell^{(k)}(\lambda)\big/\overline{\mathfrak b_\ell^{(k)}(\lambda)} = e^{2i\arg \mathfrak b_\ell^{(k)}(\lambda)}$.
We also have, by Proposition~\ref{p:config}~(iv),
\begin{equation}\label{eq:z-W}
  \mathfrak b_\ell^{(k)} = \frac{F(\Lambda_b)\,W_{a c_k}}{F(\Lambda_a)\,W_{b c_k}} .
\end{equation}
For $1 \le k \le \ell$, we denote by $\mathcal Q_\ell^{(k)}$ the family of the points $e_j e^{-2i\theta_a}$, each counted twice, the $\omega^{sk}\nu$, $\nu \in \spec(C_{\ell-k})$, and the $\omega^{s(\ell+1-k)}\nu'$, $\nu' \in \spec(C_{k-1})$.
These points are collisions on the sides of the quadrilaterals $\{a, c_k, b, \infty\}$ and $\{a, c_{\ell+1-k}, b, \infty\}$.
The points $e_j e^{-2i\theta_a}$ are those where $u_a$ vanishes at $0$, that is, the collisions on the ray $\{a, \infty\}$.
They are counted twice because each of the two factors $\mathfrak b_\ell^{(k)}$ and $\mathfrak b_\ell^{(\ell+1-k)}$ of $\CB_\ell^{(k)}$ has a pole there.
At $\omega^{sk}\nu$, the collision is on the chord $\{b, c_{\ell+1-k}\}$, and at $\omega^{s(\ell+1-k)}\nu'$ on the chord $\{b, c_k\}$.
Their conjugates are the images of these collisions under $\sigma$, on the ray $\{b, \infty\}$ and on the chords $\{a, c_k\}$ and $\{a, c_{\ell+1-k}\}$.

\begin{proposition}\label{p:identite}\sanscoupure
Let $1 \le \ell \le n$ and $1 \le k \le \ell$.
\begin{enumerate}
\item[(i)]
There is a constant $\kappa$ of modulus $1$ such that
\begin{equation*}
  \CB_\ell^{(k)}(\lambda) = \kappa\prod_{w \in \mathcal Q_\ell^{(k)}}\frac{1 - \lambda/\bar w}{1 - \lambda/w} ,
\end{equation*}
the product converging absolutely and locally uniformly outside $\mathcal Q_\ell^{(k)}$.
For $\ell = n$, $\kappa = -e^{i\theta_*}$.
\item[(ii)]
Let $\lambda_*$ be an eigenvalue of $\P_n^\ell$ such that $p_{c_k} \ne p_{b_\ell}$ at $\lambda_*$ and at $\bar\lambda_*$.
Then $\CB_\ell^{(k)}$ is holomorphic and nonzero at $\lambda_*$, with $\CB_\ell^{(k)}(\lambda_*) = 1$.
\end{enumerate}
\end{proposition}

\begin{proof}
(i) By~\eqref{eq:z-W}, applied to $k$ and to $\ell + 1 - k$,
\begin{equation*}
  \CB_\ell^{(k)} = \frac{1}{D_\ell^2}\,\frac{W_{ac_k}\,W_{ac_{\ell+1-k}}}{W_{bc_k}\,W_{bc_{\ell+1-k}}} .
\end{equation*}
Formula~\eqref{eq:Dl} gives the factor $1/D_\ell^2$, with the points $e_j e^{-2i\theta_a}$ counted twice.
Each Wronskian is entire of order at most $\rho$, and it is constant if the chord is a side.
Otherwise, $W(0) \ne 0$ by Lemmas~\ref{l:valeurs-zero} and~\ref{l:lieux}, and the Hadamard product gives $W(\lambda) = W(0)\prod_\nu(1 - \lambda/\nu)$ over the zeros $\nu$ of $W$.
The chords $\{b, c_k\}$ and $\{a, c_{\ell+1-k}\}$ have level $k - 1$, and the chords $\{b, c_{\ell+1-k}\}$ and $\{a, c_k\}$ level $\ell - k$.
By Lemma~\ref{l:lieux}, and since $a + b \equiv n+1$, $b - a \equiv -s(\ell+1)$ and $2b \equiv n + 1 - s(\ell+1)$, the zeros are
\begin{equation*}
  \begin{gathered}
  \omega^{s(\ell+1-k)}\spec(C_{k-1}) , \quad
  \omega^{-s(\ell+1-k)}\spec(C_{k-1}) , \\
  \omega^{sk}\spec(C_{\ell-k}) , \quad
  \omega^{-sk}\spec(C_{\ell-k})
  \end{gathered}
\end{equation*}
respectively.
The spectra are invariant under conjugation, so the zeros of the numerator are the conjugates of those of the denominator.
The product converges: the exponent of convergence of the zeros of an entire function is at most its order (Levin \cite[Chapter~I, §5, Theorem~6]{Levin:1964}), hence $\sum 1/|w| < \infty$, since $\rho < 1$.
We obtain the formula with $\kappa = \CB_\ell^{(k)}(0)$, which has modulus $1$ by~\eqref{eq:zPT}.
For $\ell = n$, $a = n+1$, $b = 0$, $s = 1$ and $c_k = k$.
At $\lambda = 0$, each $p_j$ equals $e^{-i\theta_j}G(0)/F(0)$ by~\eqref{eq:Fj}, and a direct computation gives
\begin{equation*}
  \mathfrak b_n^{(k)}(0) = \frac{e^{-i\theta_k} - e^{-i\theta_{n+1}}}{e^{-i\theta_k} - e^{-i\theta_0}} = i\,\frac{\cos\frac{(2k+1)\theta_*}{2}}{\sin(k\theta_*)}\,e^{i\theta_*/2} ,
\end{equation*}
whose argument is $\frac\pi2 + \frac{\theta_*}2$, since $2k + 1 < m+2$.
By~\eqref{eq:zPT}, $\kappa = e^{i(\pi + \theta_*)}$.

(ii) By rule~(iii) of Lemma~\ref{l:regles}, $\bar\lambda_*$ is also an eigenvalue.
By Lemma~\ref{l:localisation}, $|\arg\lambda_*| < \varphi_\ell = |2\theta_a|$, so $\lambda_*$ is none of the $e_j e^{\mp2i\theta_a}$, and $F(\Lambda_a)$ and $F(\Lambda_b)$ do not vanish at $\lambda_*$.
By assumption, $W_{bc_k}(\lambda_*) \ne 0$.
Since $p_a(\lambda_*) = p_b(\lambda_*)$, also $W_{ac_k}(\lambda_*) \ne 0$, and $\mathfrak b_\ell^{(k)}(\lambda_*) = 1$.
Proposition~\ref{p:config}~(ii) gives $p_{c_{\ell+1-k}}(\lambda_*) = -\overline{p_{c_k}(\bar\lambda_*)}$ and $p_b(\lambda_*) = -\overline{p_a(\bar\lambda_*)} = -\overline{p_b(\bar\lambda_*)}$.
From $p_{c_k}(\bar\lambda_*) \ne p_b(\bar\lambda_*)$ we get $p_{c_{\ell+1-k}}(\lambda_*) \ne p_b(\lambda_*)$, and similarly $\mathfrak b_\ell^{(\ell+1-k)}(\lambda_*) = 1$.
The Wronskians of (i) and $F(\Lambda_a)$, $F(\Lambda_b)$ are thus nonzero at $\lambda_*$, so that $\CB_\ell^{(k)}(\lambda_*) = 1$.
\end{proof}

\begin{corollaire}\label{c:birapport}
Let $1 \le \ell \le n$ and $1 \le k \le \ell$ be such that all the points of $\mathcal Q_\ell^{(k)}$ lie in $\overline{\C_{s_\ell}}$.
Then $|\CB_\ell^{(k)}| > 1$ on $\C_{s_\ell}$ and $|\CB_\ell^{(k)}| < 1$ on $\C_{-s_\ell}$, outside the poles and zeros.
\end{corollaire}

\begin{proof}
By Proposition~\ref{p:identite}~(i), $|\CB_\ell^{(k)}(\lambda)|$ is the product of the $|\lambda - \bar w|/|\lambda - w|$, $w \in \mathcal Q_\ell^{(k)}$.
Since
\begin{equation}\label{eq:blaschke}
  |\lambda - \bar w|^2 - |\lambda - w|^2 = 4\,\Im\lambda\,\Im w ,
\end{equation}
each of these factors is greater than $1$ when $\lambda$ and $w$ lie in the same open half-plane, less than $1$ when they lie in opposite half-planes, and equal to $1$ if $w$ is real.
Under the assumption, all the $w$ lie in $\overline{\C_s}$, and the points $e_j e^{-2i\theta_a}$ lie in $\C_s$, since $e^{-2i\theta_a} \in \C_s$.
Hence $|\CB_\ell^{(k)}| > 1$ on $\C_s$ and $|\CB_\ell^{(k)}| < 1$ on $\C_{-s}$.
Up to a constant of modulus $1$, $1/\CB_\ell^{(k)}$ is thus a Blaschke product of the half-plane $\C_s$.
\end{proof}

\subsection{Reality of the spectrum}\label{sec:realite}

\begin{lemme}\label{l:demi-plan}
Let $1 \le \ell \le n$. If all the points of $\mathcal Q_\ell^{(1)}$ lie in $\C_{s_\ell}$, the spectrum of $\P_n^\ell$ is contained in $(0, +\infty)$.
\end{lemme}

\begin{proof}
Let $\lambda_*$ be an eigenvalue of $\P_n^\ell$.
Since the chord $\{b, c_1\}$ is a side, $p_{c_1} \ne p_b$ everywhere, and $\lambda_*$ satisfies the assumption of Proposition~\ref{p:identite}~(ii).
Hence $\CB_\ell^{(1)}(\lambda_*) = 1$.
By Corollary~\ref{c:birapport}, $|\CB_\ell^{(1)}| \ne 1$ off $\R$, so $\lambda_*$ is real, and $\lambda_* > 0$ by Lemma~\ref{l:localisation}.
\end{proof}

\begin{proposition}\label{c:realite}
For $1 \le \ell \le n$, the spectrum of $\P_n^\ell$ is contained in $(0, +\infty)$.
\end{proposition}

\begin{proof}
We argue by induction on $\ell$.
The points of $\mathcal Q_\ell^{(1)}$ are the $e_j e^{-2i\theta_a}$, which lie in $\C_s$, and the $\omega^s\nu$, $\nu \in \spec(C_{\ell-1})$.
For $\ell = 1$, there are no points $\omega^{s_1}\nu$, since $\spec(C_0)$ is empty ($\Delta_0 = 2$), and Lemma~\ref{l:demi-plan} gives the proposition.
Let $\ell \ge 2$, and assume the proposition at level $\ell - 1$.
The $\nu$ lie in $(0, +\infty)$, and the $\omega^s\nu$ lie on the half-line $\omega^s\R_+$, which is in $\C_s$.
Lemma~\ref{l:demi-plan} gives the proposition at level $\ell$.
\end{proof}

For $\ell = 1$, Proposition~\ref{c:realite} is due to Dorey, Dunning and Tateo \cite[Appendix~B]{Dorey:2001}, and their argument is that of Corollary~\ref{c:birapport}: at an eigenvalue, a product of Blaschke factors has modulus $1$.
For $\ell \ge 2$, it is Shin's theorem \cite[Theorem~2]{Shin:2005} (see Remark~\ref{r:shin-H}), and the proof follows his, but written in terms of the symmetrized cross-ratio instead of Stokes multipliers.

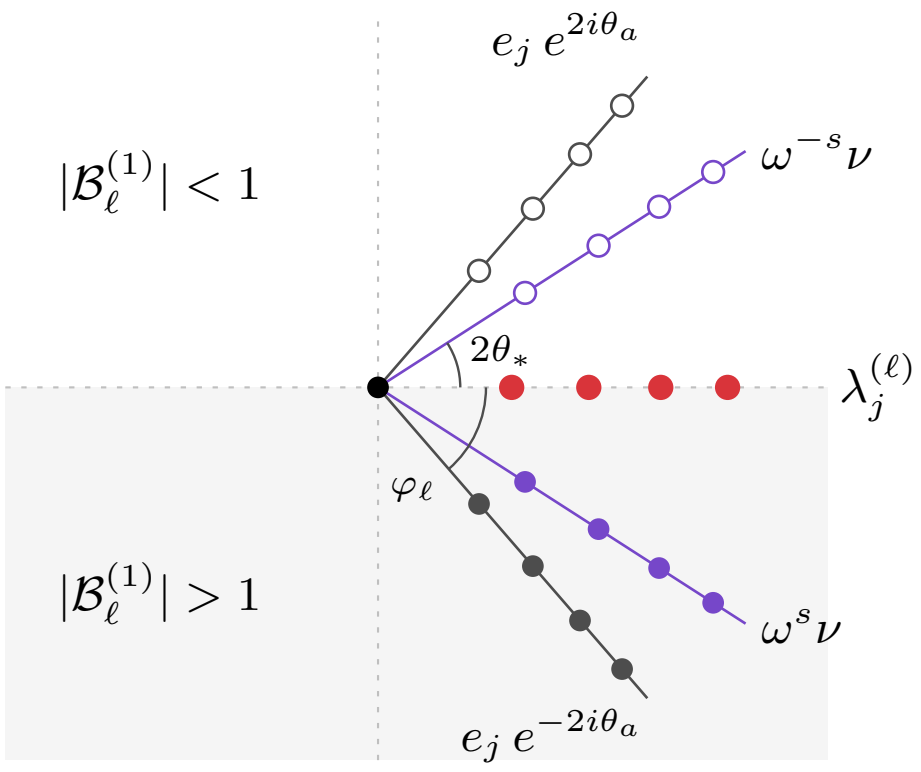
\begin{figure}[!htb]
\centering
\begin{tikzpicture}
  \definecolor{niveaudeux}{HTML}{7647C9}
  \definecolor{niveautrois}{HTML}{D9343A}
  \begin{scope}[scale=1.7]
    \pgfmathsetmacro\ph{180-8*180/11}
    \pgfmathsetmacro\dt{2*180/11}
    % demi-plan C_s (en bas)
    \fill[gray!8] (-1.45,0) rectangle (1.75,-1.45);
    \draw[gray!50, line width=0.4pt, dash pattern=on 1pt off 2pt] (-1.45,0) -- (1.75,0);
    \draw[gray!50, line width=0.4pt, dash pattern=on 1pt off 2pt] (0,-1.45) -- (0,1.45);
    % demi-droites
    \foreach \sg in {1,-1} {
      \draw[black!70, line width=0.5pt] (0,0) -- (\sg*\ph:1.6);
      \draw[niveaudeux, line width=0.5pt] (0,0) -- (\sg*\dt:1.7);
    }
    % pôles (C_s) : points pleins ; zéros (conjugués) : cercles vides
    \foreach \r in {0.6, 0.92, 1.2, 1.45} {
      \fill[black!70] (-\ph:\r) circle (1.2pt);
      \draw[black!70, line width=0.5pt, fill=white] (\ph:\r) circle (1.2pt);
    }
    \foreach \r in {0.68, 1.02, 1.3, 1.55} {
      \fill[niveaudeux] (-\dt:\r) circle (1.2pt);
      \draw[niveaudeux, line width=0.5pt, fill=white] (\dt:\r) circle (1.2pt);
    }
    % angles
    \draw[black!70, line width=0.45pt] (0:0.32) arc[start angle=0, end angle=\dt, radius=0.32];
    \node[black] at (\dt/2:0.5) {\scriptsize $2\theta_*$};
    \draw[black!70, line width=0.45pt] (0:0.42) arc[start angle=0, end angle=-\ph, radius=0.42];
    \node[black] at (-71:0.42) {\scriptsize $\varphi_\ell$};
    % étiquettes des familles
    \node[black, anchor=north east, inner sep=1pt] at (-\ph:1.62) {\small $e_j\,e^{-2i\theta_a}$};
    \node[black, anchor=west, inner sep=2pt] at (-\dt:1.72) {\small $\omega^s\nu$};
    \node[black, anchor=south east, inner sep=1pt] at (\ph:1.62) {\small $e_j\,e^{2i\theta_a}$};
    \node[black, anchor=west, inner sep=2pt] at (\dt:1.72) {\small $\omega^{-s}\nu$};
    % valeurs propres de P_n^ℓ
    \foreach \r in {0.52, 0.82, 1.1, 1.36} { \fill[niveautrois] (\r,0) circle (1.4pt); }
    \node[black, anchor=west, inner sep=2pt] at (1.75,0) {\small $\lambda_j^{(\ell)}$};
    % régions
    \node[black] at (-0.85,0.8) {\small $|\CB_\ell^{(1)}| < 1$};
    \node[black] at (-0.85,-0.8) {\small $|\CB_\ell^{(1)}| > 1$};
    \fill[black] (0,0) circle (1.2pt);
  \end{scope}
\end{tikzpicture}
\caption{Poles and zeros of $\CB_3^{(1)}$ ($m = 9$).}
\label{fig:realite}
\end{figure}

Figure~\ref{fig:realite} shows, for $m = 9$ and $\ell = 3$, the points of $\mathcal Q_3^{(1)}$ as filled dots and their conjugates as open circles.
By Proposition~\ref{p:identite}~(i), they are the poles and the zeros of $\CB_3^{(1)}$.

\subsection{Simplicity of the spectrum}\label{sec:simplicite}

\begin{lemme}\label{l:phase}\enbloc
Let $1 \le \ell \le n$ and $1 \le k \le \ell$.
Then $\mathfrak b_\ell^{(k)}$ is holomorphic and nonzero in a neighbourhood of $\R$. Any continuous branch of its argument satisfies, for $\lambda \in \R$,
\begin{equation*}
  \bigl(\arg \mathfrak b_\ell^{(k)}\bigr)'(\lambda) = -\sum_{w \in \mathcal Q_\ell^{(k)}} \frac{\Im w}{|\lambda - w|^2} .
\end{equation*}
In particular, $s_\ell\,\bigl(\arg \mathfrak b_\ell^{(k)}\bigr)' < 0$.
\end{lemme}

\begin{proof}
By Proposition~\ref{c:realite}, the spectra of $C_{k-1}$ and $C_{\ell-k}$ are contained in $(0, +\infty)$, that of $C_0$ being empty.
Since $0 < 2k\theta_* < \pi$ and $0 < 2(\ell+1-k)\theta_* < \pi$, the points $\omega^{sk}\nu$ and $\omega^{s(\ell+1-k)}\nu'$ of $\mathcal Q_\ell^{(k)}$ lie in $\C_s$, as do the $e_j e^{-2i\theta_a}$.
By~\eqref{eq:z-W} and the proof of Proposition~\ref{p:identite}, the poles and zeros of $\mathfrak b_\ell^{(k)}$ are among the points of $\mathcal Q_\ell^{(k)}$ and their conjugates, none of which is real.
On $\R$, $\CB_\ell^{(k)}(\lambda) = e^{2i\arg \mathfrak b_\ell^{(k)}(\lambda)}$ by~\eqref{eq:zPT}, and each factor of the product in Proposition~\ref{p:identite}~(i) equals $e^{-2i\arg(1 - \lambda/w)}$, where $\arg(1 - \lambda/w)$ is continuous on $\R$ since $1 - \lambda/w$ does not cross $\R_-$.
The series $\sum_w \arg(1 - \lambda/w)$ converges locally uniformly on $\R$, because $|\arg(1 - \lambda/w)| \le 2|\lambda|/|w|$ when $|\lambda| \le |w|/2$, and $\sum_w 1/|w| < \infty$ (proof of Proposition~\ref{p:identite}).
The function $\lambda \mapsto \arg \mathfrak b_\ell^{(k)}(\lambda) + \sum_w \arg(1 - \lambda/w)$ is thus continuous on $\R$.
By Proposition~\ref{p:identite}~(i), $\exp\bigl(2i\arg \mathfrak b_\ell^{(k)}(\lambda) + 2i\sum_w \arg(1 - \lambda/w)\bigr) = \kappa$, so this function is constant.
Since the series of derivatives also converges locally uniformly, $\partial_\lambda\arg(1 - \lambda/w) = \Im w/|\lambda - w|^2$ gives the formula.
Each term has the sign of $\Im w$, that is, of $s$.
\end{proof}

For $\ell = 1$, the following proposition is due to Trinh, who proves it by the same argument \cite[Theorem~9]{Trinh:2006}.

\begin{proposition}\label{th:zeros-simples}
For $1 \le \ell \le n$, all the zeros of $\Delta_\ell$ are simple.
In particular, so are those of $\mathcal W = -\Delta_n$.
\end{proposition}

\begin{proof}
We take $k = 1$.
By Proposition~\ref{p:config}~(iv),
\begin{equation*}
  \mathfrak b_\ell^{(1)} - 1 = \frac{p_b - p_a}{p_{c_1} - p_b} = \frac{\Delta_\ell\,F(\Lambda_{c_1})}{F(\Lambda_a)\,W_{bc_1}} .
\end{equation*}
For $\lambda > 0$, no $F(\Lambda_j(\lambda))$ vanishes.
Indeed, $F(\Lambda_j(\lambda)) = 0$ would require $\Lambda_j(\lambda)$ to be a zero of $F$, hence negative (Lemma~\ref{l:zeros-FG}), that is, $e^{2i\theta_j}\lambda > 0$, so that $\theta_j \in \pi\Z$, which never happens since $4j + 1$ is odd.
The Wronskian $W_{bc_1}$ is a nonzero constant, since $\{b, c_1\}$ is a side.
Let $\lambda_*$ be a zero of $\Delta_\ell$, which is real and positive by Proposition~\ref{c:realite}.
Then $\mathfrak b_\ell^{(1)}(\lambda_*) = 1$, and $\mathfrak b_\ell^{(1)} - 1$ vanishes at $\lambda_*$ to the same order as $\Delta_\ell$.
On $\R$, we write $\mathfrak b_\ell^{(1)} = e^{\log|\mathfrak b_\ell^{(1)}| + i\arg \mathfrak b_\ell^{(1)}}$, and $(\mathfrak b_\ell^{(1)})'(\lambda_*) = (\log|\mathfrak b_\ell^{(1)}|)'(\lambda_*) + i\,(\arg \mathfrak b_\ell^{(1)})'(\lambda_*)$, whose imaginary part does not vanish by Lemma~\ref{l:phase}.
The zero is therefore simple.
\end{proof}

Recall that $u_-$ and $u_+$ are the solutions that decay at $-\infty$ and at $+\infty$. The eigenvalues of $\P_n$ are the zeros of their Wronskian $\mathcal W = W[u_-, u_+] = -\Delta_n$ (Section~\ref{sec:fibre}).
It remains to relate the order of a zero of $\mathcal W$ to the Jordan structure of $\P_n$.

\begin{lemme}\label{l:jordan}
Let $\lambda_j$ be an eigenvalue of $\P_n$, with eigenfunction $\psi_j$.
There is a generalized eigenvector, that is, $w$ with $(\P_n - \lambda_j)w = \psi_j$, if and only if $\int_\R \psi_j^2\,dx = 0$, that is, $[\psi_j, \psi_j] = 0$.
\end{lemme}

\begin{proof}
Let $\mathcal T$ be the conjugation $u \mapsto \bar u$.
We use the general facts of Appendix~\ref{sec:annexe-spectre}: $\P_n$ is closed, maximal accretive, with compact resolvent, and its eigenspaces have dimension $1$.
For $u, v \in \CD_n$, $(\P_n u \,|\, v) = (u \,|\, \mathcal T\P_n\mathcal T\,v)$, by Plancherel and because $\bar V = -V$.
Hence $\mathcal T\P_n\mathcal T \subset \P_n^*$.
Since $m$ is odd, the operator $\mathcal T\P_n\mathcal T$ is unitarily equivalent to $\P_n$ through the symmetry $u \mapsto u(-\,\cdot)$.
It is thus maximal accretive, like $\P_n$, and has no proper accretive extension \cite[§V.3.10]{Kato:1995wla}.
As $\P_n^*$ is accretive \cite[Problem~V.3.31]{Kato:1995wla}, $\P_n^* = \mathcal T\P_n\mathcal T = -\partial_x^2 - i\,x^m$, with domain $\CD_n$.
Since $\mathcal T$ is antilinear, $\P_n^* - \bar\lambda_j = \mathcal T(\P_n - \lambda_j)\mathcal T$, and its kernel is spanned by $\bar\psi_j$.
Since $\P_n$ is closed with compact resolvent, $\P_n - \lambda_j$ is a Fredholm operator of index $0$.
Its range is therefore closed and equal to the orthogonal complement of this kernel:
\begin{equation*}
  \operatorname{Im}(\P_n - \lambda_j) = \Bigl\{f \in L^2(\R) : \int_\R f\,\psi_j\,dx = 0\Bigr\} .
\end{equation*}
The equation $(\P_n - \lambda_j)w = \psi_j$ thus has a solution if and only if $\int_\R \psi_j^2\,dx = 0$.
Since $\lambda_j$ is real, $x \mapsto \overline{\psi_j(-x)}$ is a nonzero multiple of $\psi_j$, and $[\psi_j, \psi_j]$ vanishes exactly when $\int_\R \psi_j^2\,dx$ does.
\end{proof}

For $1 \le \ell \le n$ and $C_\ell = \{a, b\}$, we denote by $\mathcal L_\ell$ the path made of the half-line $\arg x = \theta_b$, from infinity to $0$, followed by the half-line $\arg x = \theta_a$, from $0$ to infinity.
It is invariant under $x \mapsto -\bar x$, since $\theta_b = \pi - \theta_a$.

For $\ell = 1$, the following lemma is due to Trinh, who writes it in terms of the Stokes multiplier \cite[Theorem~8]{Trinh:2005}.

\begin{lemme}\label{l:derivee-wronskien}
Let $1 \le \ell \le n$, $C_\ell = \{a, b\}$, and let $\lambda_*$ be an eigenvalue of $\P_n^\ell$.
Then
\begin{equation*}
  \Delta_\ell'(\lambda_*) = -\int_{\mathcal L_\ell} u_a(x, \lambda_*)\, u_b(x, \lambda_*)\,dx .
\end{equation*}
For $\ell = n$, $\mathcal L_n$ can be replaced by $\R$, and $\mathcal W'(\lambda_*) = \int_\R u_-(x, \lambda_*)\, u_+(x, \lambda_*)\,dx$.
\end{lemme}

\begin{proof}
The functions $u_j$ are entire in $\lambda$, and the asymptotics of $f$ and $f'$ in Proposition~\ref{p:sibuya-globale}~(ii) are uniform for $\mu$ in a compact set.
By the Cauchy inequalities in $\mu$, $\partial_\lambda u_j$ and its derivative $\partial_\lambda u_j'$ thus decay, like $u_j$, along every half-line inside the sector $e^{i\theta_0}S_j$.
Differentiating $u_j'' = (i\,x^m - \lambda)u_j$ gives $(\partial_\lambda u_j)'' = (i\,x^m - \lambda)\partial_\lambda u_j - u_j$.
We deduce
\begin{equation*}
  \partial_x W[u_a, \partial_\lambda u_b] = -u_a u_b , \qquad \partial_x W[\partial_\lambda u_a, u_b] = u_a u_b .
\end{equation*}
Now $\Delta_\ell' = W[\partial_\lambda u_a, u_b] + W[u_a, \partial_\lambda u_b]$, which does not depend on $x$.
At $\lambda = \lambda_*$, $u_a$ is proportional to $u_b$, so it decays along the half-line $\arg x = \theta_b$, like $\partial_\lambda u_b$, and $u_b$ decays along the half-line $\arg x = \theta_a$, like $\partial_\lambda u_a$.
Hence $W[u_a, \partial_\lambda u_b]$ tends to $0$ at the end of $\mathcal L_\ell$ lying in $e^{i\theta_0}S_b$, and $W[\partial_\lambda u_a, u_b]$ tends to $0$ at the end lying in $e^{i\theta_0}S_a$.
For $x$ on $\mathcal L_\ell$, we denote by $\mathcal L_\ell^-(x)$ and $\mathcal L_\ell^+(x)$ the parts of $\mathcal L_\ell$ before and after $x$.
We get
\begin{equation*}
  \begin{aligned}
  \Delta_\ell'(\lambda_*) &= W[u_a, \partial_\lambda u_b](x) + W[\partial_\lambda u_a, u_b](x) \\
  &= -\int_{\mathcal L_\ell^-(x)} u_a u_b\,dy - \int_{\mathcal L_\ell^+(x)} u_a u_b\,dy = -\int_{\mathcal L_\ell} u_a u_b\,dy .
  \end{aligned}
\end{equation*}

For $\ell = n$, $a = n+1$ and $b = 0$, so $u_a = u_+$, $u_b = u_-$ and $\mathcal W = -\Delta_n$.
The half-lines $\R_+$ and $\arg x = \theta_{n+1}$ are inside the sector $e^{i\theta_0}S_{n+1}$, and $\R_-$ and $\arg x = \theta_0$ inside $e^{i\theta_0}S_0$.
At $\lambda_*$, the function $u_-u_+$ decays exponentially in the closed sectors between them, and Cauchy's theorem allows us to replace $\mathcal L_n$ by $\R$.
\end{proof}

\begin{proof}[End of the proof of Theorem~\ref{th:simple}]
Point (i) is Proposition~\ref{th:zeros-simples}.
For (ii), let $\lambda_j$ be an eigenvalue.
By Proposition~\ref{th:zeros-simples}, $\mathcal W'(\lambda_j) \ne 0$.
At $\lambda_j$, $u_- = c\,u_+$ with $c \ne 0$, and $u_+$ is an eigenfunction.
Lemma~\ref{l:derivee-wronskien} with $\ell = n$ gives $[u_+, u_+] = c\int_\R u_+^2\,dx = \mathcal W'(\lambda_j) \ne 0$.
By Lemma~\ref{l:jordan}, there is no generalized eigenvector.
Since the eigenspace has dimension $1$, the eigenvalue is algebraically simple.
\end{proof}

\begin{remarque}\label{r:transverse}
Let $\lambda_j$ be an eigenvalue of $\P_n$. By Corollary~\ref{c:weyl}, and since $\Re\mathfrak m(\lambda_j) = 0$,
\begin{equation}\label{eq:Wprime-m}
  \mathcal W'(\lambda_j) = 2\,\bigl|F(-e^{2i\theta_{n+1}}\lambda_j)\bigr|^2\,(\Re\mathfrak m)'(\lambda_j) .
\end{equation}
An eigenvalue is thus algebraically simple if and only if the point $\mathfrak m(\lambda)$ crosses the circle $\mathcal C$ transversally at $\lambda_j$.
At every level, the sections $p_a$ and $p_b$ likewise cross transversally at the eigenvalues of $\P_n^\ell$, since $\Delta_\ell = F(\Lambda_a)F(\Lambda_b)(p_b - p_a)$ has simple zeros (Proposition~\ref{th:zeros-simples}).
\end{remarque}

\begin{proof}[Proof of Corollary~\ref{c:wronskiens}]
Let $r$ be such that $2r \equiv j + k - (n+1) \cmod{m+2}$.
The level of $\{j, k\}$ is that of the chord, and Lemma~\ref{l:lieux} gives $W_{jk}(\lambda) = \pm\,\omega^{-r}\Delta_\ell(\omega^{2r}\lambda)$.
The zeros of $W_{jk}$ are thus the points $\omega^{-2r}\lambda$, where $\lambda$ runs over the spectrum of $\P_n^\ell$, and $\omega^{-2r} = \omega^{n+1-j-k} = e^{2i(n+1-j-k)\theta_*}$.
They are simple by Theorem~\ref{th:simple}.
\end{proof}

\begin{proof}[Proof of Corollary~\ref{c:signe-PT}]
Let $C_\ell = \{a, b\}$.
The integral $\int_{\mathcal L_\ell} u(x)\,\overline{u(-\bar x)}\,dx$ of the corollary is multiplied by $|c|^2$ when $u$ is replaced by $c\,u$.
Since $u$ is a nonzero multiple of $u_a(\cdot, \lambda_j^{(\ell)})$, we may take $u = u_a(\cdot, \lambda_j^{(\ell)})$.
For real $\lambda$, the rule $\sigma u_a(\cdot, \lambda) = u_b(\cdot, \lambda)$ of Lemma~\ref{l:regles}, with $b = \sigma(a)$, reads $u_b(x, \lambda) = \overline{u_a(-\bar x, \lambda)}$.
Lemma~\ref{l:derivee-wronskien} gives
\begin{equation*}
  \int_{\mathcal L_\ell} u_a(x, \lambda_j^{(\ell)})\,\overline{u_a(-\bar x, \lambda_j^{(\ell)})}\,dx = -\Delta_\ell'(\lambda_j^{(\ell)}) ,
\end{equation*}
and similarly with $\R$ instead of $\mathcal L_n$ for $\ell = n$.
The function $\Delta_\ell$ is real on $\R$. Its zeros are the $\lambda_j^{(\ell)}$, which are positive and simple (Propositions~\ref{c:realite} and~\ref{th:zeros-simples}).
Since $\Delta_\ell(0) > 0$ (Lemma~\ref{l:valeurs-zero}), $\Delta_\ell'(\lambda_0^{(\ell)}) < 0$, and the sign of $\Delta_\ell'(\lambda_j^{(\ell)})$ changes from one zero to the next.
Hence $(-1)^j\,\Delta_\ell'(\lambda_j^{(\ell)}) < 0$.
\end{proof}

\section{The counting functions}\label{sec:comptage}

\subsection{The action of level \texorpdfstring{$\ell$}{l}}\label{sec:action}

For $0 \le \ell \le n$, with $K_m$ given by~\eqref{eq:Km} for $m=2n+1$ and $\varphi_\ell$ from \eqref{eq:vartheta}, we set
\begin{equation}\label{eq:beta}
  \beta_\ell = 2K_m\cos(\rho\varphi_\ell) = 2K_m\sin\frac{\ell\pi}{m} ,
\end{equation}
since $\rho\varphi_\ell = \frac\pi2 - \frac{\ell\pi}{m}$.
We have $\beta_0 = 0$ and $\beta_\ell > 0$ for $\ell \ge 1$.
Since $(n+1)\pi/m = \pi- n\pi/m$, we have $\beta_{\ell+1} + \beta_{\ell-1} = 2\cos\frac\pi m\,\beta_\ell$ for $1 \le \ell \le n$, with the convention $\beta_{n+1} = \beta_n$.

Let $1 \le \ell \le n$ and $\lambda > 0$. Let $x_a = \lambda^{1/m}e^{-is(\pi/2 - \ell\pi/m)}$ and $x_b = -\bar x_a$.
They are two roots of $i\,x^m = \lambda$, that is, two turning points of~\eqref{eq:eqdiff}, since $s = (-1)^{n-\ell}$, and the real part of $x_a$ is $\sin\frac{\ell\pi}{m}\,\lambda^{1/m}$.
On the disc $|x| \le \lambda^{1/m}$, $\lambda - i\,x^m$ has nonnegative real part, so the root $\sqrt{\lambda - i\,x^m}$ is continuous there, and holomorphic in the interior.
The action of level $\ell$ is
\begin{equation*}
  Z_\ell(\lambda) = \int_{[x_b, x_a]}\sqrt{\lambda - i\,x^m}\,dx .
\end{equation*}
Eremenko, Gabrielov and Shapiro showed in \cite[Theorem~1]{Eremenko:2008} that $x_a$ and $x_b$ are joined by a saddle connection, that is, a curve along which $\sqrt{\lambda - i\,x^m}\,dx$ is real.
The change of variable $x = x_a t$ gives $\int_0^{x_a}\sqrt{\lambda - i\,x^m}\,dx = \lambda^{1/2}x_a\int_0^1\sqrt{1 - t^m}\,dt = \frac{\B_m}{2}\,\lambda^{1/2}x_a$, and similarly for $x_b$.
Since $x_a - x_b = 2\Re x_a$, Cauchy's theorem gives
\begin{equation}\label{eq:Zl}
  Z_\ell(\lambda) = \B_m\sin\frac{\ell\pi}{m}\,\lambda^\rho ,
\end{equation}
and this formula extends $Z_\ell$ holomorphically to $|\arg\lambda| < \pi$.
In particular, $Z_n(\lambda) = \B_m\cos\frac{\pi}{2m}\,\lambda^\rho$, and $Z_\ell(\lambda) = \beta_\ell\cos\frac\pi m\,\lambda^\rho$ by~\eqref{eq:Km} and~\eqref{eq:beta}.

\subsection{The asymptotics of the symmetric Wronskians outside \texorpdfstring{$\R_+$}{R+}}\label{sec:T}

Up to notation, the following lemma is very close to a result of Shin \cite[Lemma~4.1]{Shin:2011}.

\begin{lemme}\label{l:loin}\enbloc
Let $0 \le \ell \le n$ and $\delta > 0$.
Uniformly for $\varphi_\ell + \delta \le |\arg\lambda| \le \pi$,
\begin{equation*}
  \Delta_\ell(\lambda) = 2\exp\bigl(\beta_\ell\,(-\lambda)^\rho\bigr)\bigl(1 + O(|\lambda|^{-\rho})\bigr) \qquad \text{as } |\lambda| \to \infty.
\end{equation*}
For $\ell \ge 1$, $\Delta_\ell$ has order $\rho$ and infinitely many zeros, and
\begin{equation}\label{eq:Delta-produit}
  \Delta_\ell(\lambda) = \Delta_\ell(0)\prod_w\Bigl(1 - \frac{\lambda}{w}\Bigr) ,
\end{equation}
the product running over its zeros $w$ counted with their order.
\end{lemme}

\begin{proof}
For $\ell = 0$, this is $\Delta_0 = 2$.
Let $\ell \ge 1$, and $C_\ell = \{a, b\}$.
We have $|2\theta_a| = \varphi_\ell$ (see Figure~\ref{fig:angles}), $\Lambda_a = e^{2i\theta_a}(-\lambda)$ and $\Lambda_b = e^{-2i\theta_a}(-\lambda)$.
Since $|\arg(-\lambda)| \le \pi - \varphi_\ell - \delta$, the numbers $\arg(-\lambda) \pm 2\theta_a$ lie in $[-\pi + \delta, \pi - \delta]$.
Hence $\Lambda_a$ and $\Lambda_b$ lie in $\Sigma_\delta$, and the principal powers satisfy $\Lambda_a^{\pm1/4} = e^{\pm i\theta_a/2}(-\lambda)^{\pm1/4}$, $\Lambda_a^\rho = e^{2i\rho\theta_a}(-\lambda)^\rho$, and similarly for $\Lambda_b$ with $-\theta_a$ instead of $\theta_a$.
Then
\begin{align*}
  \Delta_\ell &= e^{-i\theta_b}F(\Lambda_a)G(\Lambda_b) - e^{-i\theta_a}F(\Lambda_b)G(\Lambda_a) \\
  &= e^{K_m(\Lambda_a^\rho + \Lambda_b^\rho)}\Bigl[-e^{-i\theta_b}\Lambda_a^{-1/4}\Lambda_b^{1/4} + e^{-i\theta_a}\Lambda_a^{1/4}\Lambda_b^{-1/4} + O(|\lambda|^{-\rho})\Bigr] \\
  &= e^{2K_m\cos(2\rho\theta_a)(-\lambda)^\rho}\bigl[1 + 1 + O(|\lambda|^{-\rho})\bigr]
  = 2\exp\bigl(\beta_\ell(-\lambda)^\rho\bigr)\bigl(1 + O(|\lambda|^{-\rho})\bigr) .
\end{align*}
The first equality comes from~\eqref{eq:Fj}, and the second one from Proposition~\ref{th:A}.
The third one comes from these formulas and from $e^{-i\theta_b} = -e^{i\theta_a}$.
The last one comes from $|2\theta_a| = \varphi_\ell$ and~\eqref{eq:beta}.
For $\ell \ge 1$, $\beta_\ell > 0$ by~\eqref{eq:beta}, and on the half-line $\lambda = -r$, $r > 0$, the asymptotics give $\log\Delta_\ell(-r) \sim \beta_\ell r^\rho$ as $r \to +\infty$.
Hence $\Delta_\ell$ has order at least $\rho$, and thus exactly $\rho$, since $F$ and $G$ have order at most $\rho$ (Proposition~\ref{p:sibuya-globale}~(iv)).
Since $\rho < 1$ and $\Delta_\ell(0) \ne 0$ (Lemma~\ref{l:valeurs-zero}), Hadamard's factorization theorem gives~\eqref{eq:Delta-produit}.
Since its order $\rho$ is not an integer, $\Delta_\ell$ has infinitely many zeros.
\end{proof}

In the sector $|\arg\lambda| < \varphi_\ell$, the two terms of the bracket in the proof of Lemma~\ref{l:loin} cancel, and Proposition~\ref{th:A} only gives an upper bound for $\Delta_\ell$.
For $\ell \ge 2$, the half-line $\omega^s\R_+$, of angle $2s\theta_*$, lies inside the sector $|\arg\lambda| < \varphi_{\ell-1}$, where Lemma~\ref{l:loin} does not give the asymptotics of $\Delta_{\ell-1}$.
To overcome this difficulty, we use the Plücker relation between Wronskians to propagate these asymptotics to the other sectors, by steps of angle $2\theta_*$.
By~\eqref{eq:birapport-W}, Ptolemy's identity in projective form, $[z_1, z_2, z_3, z_4] + [z_1, z_3, z_2, z_4] = 1$, gives the Plücker relation
\begin{equation}\label{eq:plucker}
  W_{j_1j_3}\,W_{j_2j_4} = W_{j_1j_2}\,W_{j_3j_4} + W_{j_1j_4}\,W_{j_2j_3}
\end{equation}
where the four points are finite and distinct, hence everywhere, since the Wronskians are entire.
From~\eqref{eq:plucker} we deduce the following relation between neighbouring levels.

\begin{lemme}\label{l:T}
For $1 \le \ell \le n$ and every $\lambda \in \C$, with the convention $\Delta_{n+1} = \Delta_n$, we have
\begin{equation*}
  \Delta_\ell(\omega\lambda)\,\Delta_\ell(\omega^{-1}\lambda) = 4 + \Delta_{\ell+1}(\lambda)\,\Delta_{\ell-1}(\lambda).
\end{equation*}
\end{lemme}

\begin{proof}
Let $C_{\ell-1} = \{j, k\}$, the short arc running counterclockwise from $j$ to $k$, so that $k = j + \ell$.
Since $C_{\ell-1}$ is symmetric, $j + k \equiv n+1 \cmod{m+2}$.
Applied to the indices $j-1$, $j$, $k$, $k+1$, \eqref{eq:plucker} gives
\begin{equation}\label{eq:plucker-T}
  W_{j-1,k}\,W_{j,k+1} = W_{j-1,j}\,W_{k,k+1} + W_{j-1,k+1}\,W_{jk} .
\end{equation}
By rule~(ii) of Lemma~\ref{l:regles}, $W_{j-1,j}\,W_{k,k+1} = 4\,\omega^{m/2}e^{-i(\theta_{j-1} + \theta_k)}$.
Since $k = \sigma(j)$, $\theta_j + \theta_k = -\pi$, hence $\theta_{j-1} + \theta_k = -\pi - 2\theta_*$, while $\omega^{m/2} = e^{im\theta_*} = e^{i(\pi - 2\theta_*)}$.
Thus $W_{j-1,j}\,W_{k,k+1} = 4$.
The chords $\{j-1, k\}$ and $\{j, k+1\}$ have level $\ell$, and their index sums are $n$ and $n+2$.
By Lemma~\ref{l:lieux}, with $2r \equiv -1$, $W_{j-1,k}(\lambda) = \varepsilon\,\omega^{-r}\Delta_\ell(\omega^{-1}\lambda)$ and $W_{j,k+1}(\lambda) = \varepsilon\,\omega^{r}\Delta_\ell(\omega\lambda)$, with the same $\varepsilon = \pm1$, since $k - (j-1) = (k+1) - j$.
The left-hand side of~\eqref{eq:plucker-T} is thus $\Delta_\ell(\omega\lambda)\,\Delta_\ell(\omega^{-1}\lambda)$.
The chord $\{j-1, k+1\}$ is symmetric, and $(k+1) - (j-1) = \ell + 2$.
It is $C_{\ell+1}$ if $\ell \le n-1$, and $C_n$ if $\ell = n$, since then $\ell + 2 \equiv -(n+1)$.
Hence $W_{j-1,k+1}\,W_{jk} = \pm\Delta_{\ell+1}\Delta_{\ell-1}$.
The sign is $+$, since $\Delta_p(0) \ge 2$ for $0 \le p \le n$ by Lemma~\ref{l:valeurs-zero}, because $\theta_* \le (p+1)\theta_* < \frac\pi2$, and the sign $-$ would give $\Delta_\ell(0)^2 < 4$.
\end{proof}

\begin{remarque}\label{r:Y}
Lemma~\ref{l:T} is what Dorey and Tateo call a T-system \cite[§4]{Dorey:1999a}.
Following them \cite[(6.1)]{Dorey:1999a}, we set $Y_\ell = \frac14\,\Delta_{\ell+1}\,\Delta_{\ell-1}$ for $1 \le \ell \le n$, with $\Delta_{n+1} = \Delta_n$.
With the notation of the proof of Lemma~\ref{l:T}, and by Proposition~\ref{p:config}~(iv),
\begin{equation*}
  Y_\ell = \frac{W_{j-1,k+1}\,W_{jk}}{W_{j-1,j}\,W_{k,k+1}} = \frac{(p_{k+1} - p_{j-1})(p_k - p_j)}{(p_j - p_{j-1})(p_{k+1} - p_k)} .
\end{equation*}
It is a cross-ratio of four points of the configuration, the endpoints of $C_{\ell-1}$ and their outer neighbours.
The Dirichlet point does not appear in it. Dorey and Tateo also write their $Y$-functions as cross-ratios \cite[(6.13)]{Dorey:1999a}.
Lemma~\ref{l:T} reads $\Delta_\ell(\omega\lambda)\,\Delta_\ell(\omega^{-1}\lambda) = 4\,\bigl(1 + Y_\ell(\lambda)\bigr)$.
With $Y_0 = 0$ and $Y_{n+1} = Y_n$, we deduce
\begin{equation*}
  Y_\ell(\omega\lambda)\,Y_\ell(\omega^{-1}\lambda) = \bigl(1 + Y_{\ell+1}(\lambda)\bigr)\bigl(1 + Y_{\ell-1}(\lambda)\bigr) , \qquad 1 \le \ell \le n ,
\end{equation*}
which is what Dorey and Tateo call a Y-system \cite[§6]{Dorey:1999a}.
\end{remarque}

We can now extend Lemma~\ref{l:loin} to the sector $\delta \le |\arg\lambda| \le \pi$.

\begin{proposition}\label{l:rayon-eval}
Let $\delta > 0$.
For $0 \le \ell \le n$, uniformly for $\delta \le |\arg\lambda| \le \pi$,
\begin{equation}\label{eq:rayon-eval}
  \Delta_\ell(\lambda) = 2\exp\bigl(\beta_\ell\,(-\lambda)^\rho\bigr)\bigl(1 + O(|\lambda|^{-\rho})\bigr) \qquad \text{as } |\lambda| \to \infty,
\end{equation}
with $\beta_\ell$ given by~\eqref{eq:beta}.
\end{proposition}

\begin{proof}
Since $\Delta_\ell$ is real on $\R$ and~\eqref{eq:rayon-eval} is invariant under conjugation, it suffices to consider $\arg\lambda \ge 0$.
For $\ell = 0$, $\Delta_0 = 2$ and $\beta_0 = 0$.
If $\delta > \pi - 4\theta_*$, the statement is Lemma~\ref{l:loin}, since $\varphi_\ell \le \varphi_1 = \pi - 4\theta_*$ for $\ell \ge 1$.
We now assume $\delta \le \pi - 4\theta_*$, and for $\tau \in (0, \pi)$ we consider the assertion
\begin{equation*}
  \mathcal H(\tau)\colon \quad \text{for every $1 \le \ell \le n$, \eqref{eq:rayon-eval} holds uniformly for $\tau \le \arg\lambda \le \pi$} .
\end{equation*}
Let $N \ge 1$ be the smallest integer such that $\delta + 2N\theta_* > \pi - 4\theta_*$, and set $\tau_k = \delta + 2k\theta_*$ for $0 \le k \le N$.
Then $\tau_N \le \pi - 2\theta_*$, and Lemma~\ref{l:loin} gives $\mathcal H(\tau_N)$.
For $k < N$, $\tau_k$ lies in $[\delta, \pi - 4\theta_*]$.

We show that $\mathcal H(\tau_{k+1})$ implies $\mathcal H(\tau_k)$ for $0 \le k < N$.
Let $\tau = \tau_k$, $t = \arg\lambda \in [\tau, \tau + 2\theta_*]$ and $1 \le \ell \le n$.
Lemma~\ref{l:T}, applied at $\omega\lambda$, gives
\begin{equation*}
  \Delta_\ell(\lambda)\,\Delta_\ell(\omega^2\lambda) = 4 + \Delta_{\ell+1}(\omega\lambda)\,\Delta_{\ell-1}(\omega\lambda) .
\end{equation*}
We have $\arg(\omega\lambda) = t + 2\theta_* \in [\tau + 2\theta_*, \pi]$.
The argument of $\omega^2\lambda$, taken in $(-\pi, \pi]$, has modulus at least $\min(t + 4\theta_*, 2\pi - t - 4\theta_*) \ge \tau + 2\theta_*$, since $\tau \le \pi - 4\theta_*$.
The assumption $\mathcal H(\tau + 2\theta_*)$, together with conjugation, thus applies to $\Delta_\ell(\omega^2\lambda)$, $\Delta_{\ell+1}(\omega\lambda)$ and $\Delta_{\ell-1}(\omega\lambda)$, with $\Delta_{n+1} = \Delta_n$, \eqref{eq:rayon-eval} being continuous across $\R_-$.
Therefore
\begin{equation*}
  \Delta_{\ell+1}(\omega\lambda)\,\Delta_{\ell-1}(\omega\lambda) = 4\exp\bigl((\beta_{\ell+1} + \beta_{\ell-1})(-\omega\lambda)^\rho\bigr)\bigl(1 + O(|\lambda|^{-\rho})\bigr) .
\end{equation*}
Since $\beta_{\ell+1} + \beta_{\ell-1} = 2\cos\frac\pi m\,\beta_\ell$, $|\arg(-\omega\lambda)| = \pi - t - 2\theta_*$ and $\rho(\pi - 2\theta_*) = \frac\pi2$,
\begin{equation*}
  \Re\bigl((\beta_{\ell+1} + \beta_{\ell-1})(-\omega\lambda)^\rho\bigr) = 2\beta_\ell\cos\frac\pi m\,|\lambda|^\rho\cos\bigl(\tfrac\pi2 - \rho t\bigr) = 2\beta_\ell\cos\frac\pi m\,|\lambda|^\rho\sin(\rho t) .
\end{equation*}
As $\delta \le t \le \pi - 2\theta_*$, we have $0 < \rho\delta \le \rho t \le \frac\pi2$, hence $\sin(\rho t) \ge \sin(\rho\delta)$.
The product thus has modulus at least $e^{c|\lambda|^\rho}$ for large $|\lambda|$, with $c = \beta_\ell\cos\frac\pi m\,\sin(\rho\delta) > 0$, so that
\begin{equation*}
  4 + \Delta_{\ell+1}(\omega\lambda)\,\Delta_{\ell-1}(\omega\lambda) = \Delta_{\ell+1}(\omega\lambda)\,\Delta_{\ell-1}(\omega\lambda)\bigl(1 + O(e^{-c|\lambda|^\rho})\bigr) .
\end{equation*}
Finally, $\arg(-\lambda) + 2\theta_*$ and $\arg(-\lambda) + 4\theta_*$ lie in $(-\pi, \pi]$, and $2\rho\theta_* = \frac\pi m$, so that
\begin{equation*}
  (-\omega\lambda)^\rho = e^{i\pi/m}(-\lambda)^\rho , \qquad (-\omega^2\lambda)^\rho = e^{2i\pi/m}(-\lambda)^\rho .
\end{equation*}
We get
\begin{equation*}
  \Delta_\ell(\lambda) = \frac{4\exp\bigl((\beta_{\ell+1} + \beta_{\ell-1})(-\omega\lambda)^\rho\bigr)}{2\exp\bigl(\beta_\ell(-\omega^2\lambda)^\rho\bigr)}\bigl(1 + O(|\lambda|^{-\rho})\bigr) ,
\end{equation*}
and the exponent is $\beta_\ell(-\lambda)^\rho\bigl(2\cos\frac\pi m\,e^{i\pi/m} - e^{2i\pi/m}\bigr) = \beta_\ell(-\lambda)^\rho$.
Together with $\mathcal H(\tau + 2\theta_*)$, this is $\mathcal H(\tau)$.
By descending induction on $k$, we obtain $\mathcal H(\tau_0)$, that is, $\mathcal H(\delta)$.
\end{proof}

\begin{remarque}
The conclusions of Proposition~\ref{l:rayon-eval} may be recovered by combining several statements of Shin \cite{Shin:2011}.
Our proof rests on an induction on the angle instead of the level.
\end{remarque}

\subsection{The argument of the cross-ratio on \texorpdfstring{$\R_+$}{R+}}\label{sec:phases}

Recall that we write $a = a_\ell$, $b = b_\ell$ and $s = s_\ell$ when the value of $\ell$ is clear from the context.
We denote by $c_1 = b + s$ the neighbour of $b$ on the short arc of $C_\ell$.

The cross-ratio $\mathfrak b_\ell^{(1)}$, defined by~\eqref{eq:birapdouble}, is meromorphic on $\C$.
We want to study its argument on $[0, +\infty)$, followed continuously from $0$.
By~\eqref{eq:z-W},
\begin{equation*}
  \mathfrak b_\ell^{(1)} = \frac{F(\Lambda_b)\,W_{ac_1}}{F(\Lambda_a)\,W_{bc_1}} .
\end{equation*}
Since the chord $\{b, c_1\}$ is a side, $W_{bc_1}$ is a constant of modulus $2$ (rule~(ii) of Lemma~\ref{l:regles}).
By Lemma~\ref{l:cordes}~(ii), the chord $\{a, c_1\}$ has level $\ell - 1$, and $a + c_1 - (n+1) \equiv s \cmod{m+2}$.
By Lemma~\ref{l:lieux}, with $2r \equiv s$, $W_{ac_1}(\lambda) = \eta\,\Delta_{\ell-1}(\omega^s\lambda)$, where $\eta = \varepsilon\,\omega^{-r}$ and $\varepsilon = \pm1$, so that $|\eta| = 1$.
Hence
\begin{equation}\label{eq:b-facteurs}
  \mathfrak b_\ell^{(1)}(\lambda) = \frac{\eta}{W_{bc_1}}\,\frac{F(\Lambda_b(\lambda))\,\Delta_{\ell-1}(\omega^s\lambda)}{F(\Lambda_a(\lambda))} ,
\end{equation}
with $\Lambda_a(\lambda) = e^{is(\pi - \varphi_\ell)}\lambda$ and $\Lambda_b(\lambda) = e^{-is(\pi - \varphi_\ell)}\lambda$ by Lemma~\ref{l:cordes}~(i), and $0 < \pi - \varphi_\ell < \pi$.
For $\lambda > 0$, the factors of~\eqref{eq:b-facteurs} are evaluated at $\Lambda_a(\lambda)$, $\Lambda_b(\lambda)$ and $\omega^s\lambda$, which are not real.
There, we only know their asymptotics, by Propositions~\ref{th:A} and~\ref{l:rayon-eval}, and these give their arguments only modulo $2\pi$.
Each factor, however, is positive on a half-line, $F$ on $\R_+$ and $\Delta_{\ell-1}$ on $\R_-$, where its argument is known exactly.

The zeros of $F$ are the $-e_j$, with $0 < e_1 < e_2 < \cdots$ (Lemma~\ref{l:zeros-FG}).
For $\ell \ge 2$, the zeros of $\Delta_{\ell-1}$ are the $\lambda_j^{(\ell-1)} > 0$ (Proposition~\ref{c:realite}), and $\Delta_0 = 2$.
Since these zeros are real, and $F(0)$ and $\Delta_{\ell-1}(0)$ are positive (Lemma~\ref{l:valeurs-zero}), \eqref{eq:b-facteurs} shows that $\mathfrak b_\ell^{(1)}$ has no zero and no pole on $[0, +\infty)$.
We denote by $\arg\mathfrak b_\ell^{(1)}$ the continuous branch of its argument on $[0, +\infty)$ whose value at $0$ is the principal argument of $\mathfrak b_\ell^{(1)}(0)$.
This branch exists and is unique, since $[0, +\infty)$ is a half-line.
Any other choice of this value adds a constant in $2\pi\Z$.
The following lemma gives this value.

\begin{lemme}\label{l:b-zero}
For $1 \le \ell \le n$, we have
\begin{equation*}
  \mathfrak b_\ell^{(1)}(0) = -\frac{\sin\ell\theta_*}{\sin\theta_*}\,e^{-is_\ell(\ell+1)\theta_*} .
\end{equation*}
In particular, the principal argument of $\mathfrak b_\ell^{(1)}(0)$ is $s_\ell\bigl(\pi - (\ell+1)\theta_*\bigr)$.
\end{lemme}

\begin{proof}
By~\eqref{eq:Fj}, $p_j(0) = e^{-i\theta_j}G(0)/F(0)$, and the factor $G(0)/F(0)$ disappears from the quotient that defines $\mathfrak b_\ell^{(1)}$ in~\eqref{eq:birapdouble}.
Hence
\begin{equation*}
  \mathfrak b_\ell^{(1)}(0) = \frac{e^{-i\theta_{c_1}} - e^{-i\theta_a}}{e^{-i\theta_{c_1}} - e^{-i\theta_b}} = \frac{\sin\frac{\theta_a - \theta_{c_1}}2}{\sin\frac{\theta_b - \theta_{c_1}}2}\,e^{i(\theta_b - \theta_a)/2} .
\end{equation*}
By Lemma~\ref{l:cordes}~(i), we may take $\theta_a = -s\bigl(\frac\pi2 - (\ell+1)\theta_*\bigr)$, $\theta_b = -s\bigl(\frac\pi2 + (\ell+1)\theta_*\bigr)$ and $\theta_{c_1} = \theta_b + 2s\theta_*$.
Then $\theta_a - \theta_{c_1} = 2\ell s\theta_*$, $\theta_b - \theta_{c_1} = -2s\theta_*$ and $\theta_b - \theta_a = -2s(\ell+1)\theta_*$, which gives the formula.
Since $1 \le \ell \le n$, $\sin\ell\theta_* > 0$.
As $e^{is\pi}=-1$ and $0 < \pi - (\ell+1)\theta_* < \pi$, the last assertion holds.
\end{proof}

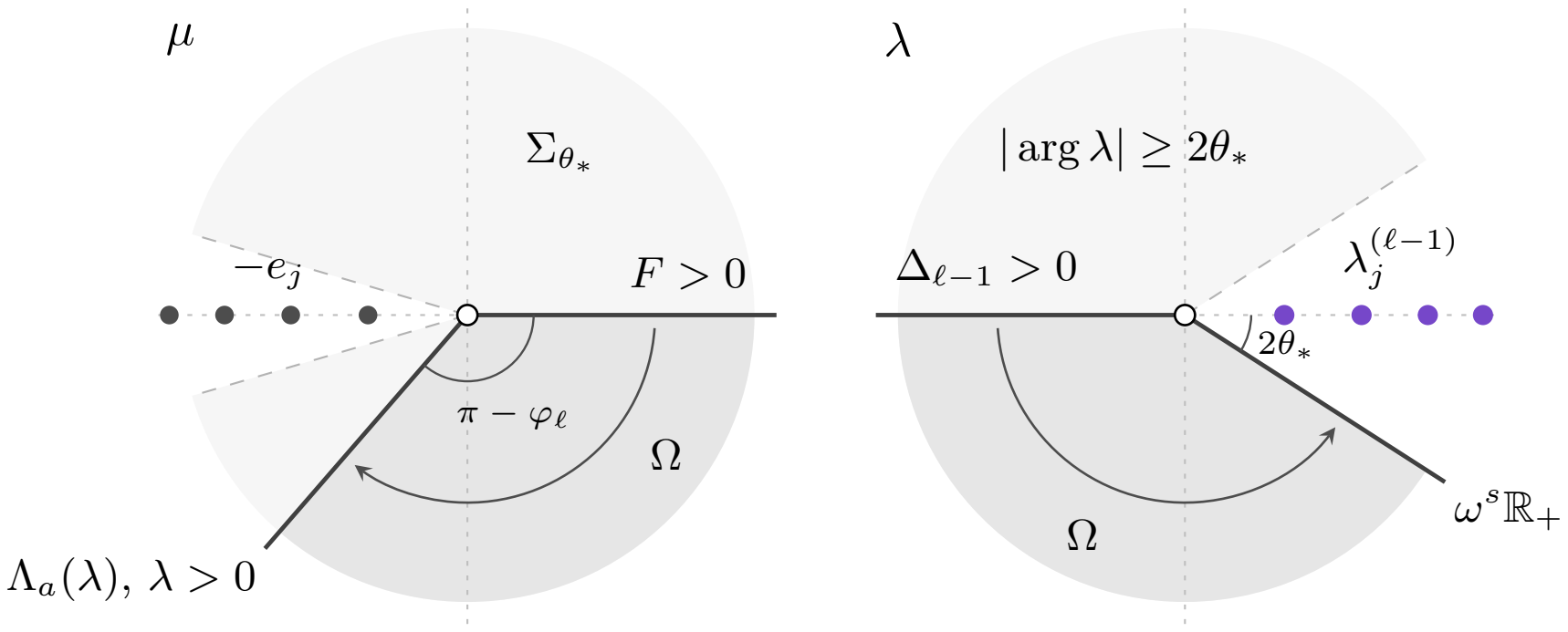
\begin{figure}[!htb]
\centering
\begin{tikzpicture}
  \definecolor{niveaudeux}{HTML}{7647C9}
  % ---------- plan des μ : g = F ----------
  \begin{scope}[scale=1.6]
    \pgfmathsetmacro\ta{-8*180/11}   % s(π - φ_ℓ) = -2(ℓ+1)θ_*
    \pgfmathsetmacro\ts{180/11}      % θ_*
    % région d'uniformité Σ_{θ_*}, puis Ω
    \fill[gray!7] (0,0) -- (-180+\ts:1.3) arc[start angle=-180+\ts, end angle=180-\ts, radius=1.3] -- cycle;
    \fill[gray!20] (0,0) -- (0:1.3) arc[start angle=0, end angle=\ta, radius=1.3] -- cycle;
    \draw[gray!60, line width=0.4pt, dashed] (0,0) -- (180-\ts:1.3);
    \draw[gray!60, line width=0.4pt, dashed] (0,0) -- (-180+\ts:1.3);
    \draw[gray!50, line width=0.4pt, dash pattern=on 1pt off 2pt] (-1.4,0) -- (0,0);
    \draw[gray!50, line width=0.4pt, dash pattern=on 1pt off 2pt] (0,-1.4) -- (0,1.4);
    \draw[black!75, line width=0.9pt] (0,0) -- (1.4,0);
    \draw[black!75, line width=0.9pt] (0,0) -- (\ta:1.4);
    \foreach \r in {0.45, 0.8, 1.1, 1.35} { \fill[black!70] (-\r,0) circle (1.2pt); }
    \node[black, anchor=south] at (-0.9,0.04) {\small $-e_j$};
    \node[black, anchor=south] at (1.0,0.04) {\small $F > 0$};
    \node[black, anchor=north east, inner sep=1pt] at (\ta:1.42) {\small $\Lambda_a(\lambda)$, $\lambda > 0$};
    \draw[->, >=stealth, black!70, line width=0.5pt] (-4:0.85) arc[start angle=-4, end angle=\ta+4, radius=0.85];
    \draw[black!70, line width=0.45pt] (0:0.3) arc[start angle=0, end angle=\ta, radius=0.3];
    \node[black] at (\ta/2:0.5) {\scriptsize $\pi - \varphi_\ell$};
    \node[black] at (-35:1.1) {\small $\Omega$};
    \node[black] at (60:0.85) {\small $\Sigma_{\theta_*}$};
    \draw[black, line width=0.5pt, fill=white] (0,0) circle (1.3pt);
    \node[black] at (-1.3,1.25) {$\mu$};
  \end{scope}
  % ---------- plan des λ : g = Δ_{ℓ-1} ----------
  \begin{scope}[xshift=5.2cm, scale=1.6]
    \pgfmathsetmacro\dt{-2*180/11}   % arg ω^s = 2sθ_*
    % région d'uniformité 2θ_* ≤ |arg λ| ≤ π, puis Ω
    \fill[gray!7] (0,0) -- (-\dt:1.3) arc[start angle=-\dt, end angle=360+\dt, radius=1.3] -- cycle;
    \fill[gray!20] (0,0) -- (180:1.3) arc[start angle=180, end angle=360+\dt, radius=1.3] -- cycle;
    \draw[gray!60, line width=0.4pt, dashed] (0,0) -- (-\dt:1.3);
    \draw[gray!50, line width=0.4pt, dash pattern=on 1pt off 2pt] (0,0) -- (1.4,0);
    \draw[gray!50, line width=0.4pt, dash pattern=on 1pt off 2pt] (0,-1.4) -- (0,1.4);
    \draw[black!75, line width=0.9pt] (0,0) -- (-1.4,0);
    \draw[black!75, line width=0.9pt] (0,0) -- (\dt:1.4);
    \foreach \r in {0.45, 0.8, 1.1, 1.35} { \fill[niveaudeux] (\r,0) circle (1.3pt); }
    \node[black, anchor=south] at (0.98,0.04) {\small $\lambda_j^{(\ell-1)}$};
    \node[black, anchor=south] at (-0.9,0.04) {\small $\Delta_{\ell-1} > 0$};
    \node[black, anchor=north west, inner sep=1pt] at (\dt:1.42) {\small $\omega^s\R_+$};
    \draw[->, >=stealth, black!70, line width=0.5pt] (184:0.85) arc[start angle=184, end angle=360+\dt-4, radius=0.85];
    \draw[black!70, line width=0.45pt] (0:0.3) arc[start angle=0, end angle=\dt, radius=0.3];
    \node[black] at (\dt/2:0.48) {\scriptsize $2\theta_*$};
    \node[black] at (-115:1.1) {\small $\Omega$};
    \node[black] at (110:0.8) {\small $|\arg\lambda| \ge 2\theta_*$};
    \draw[black, line width=0.5pt, fill=white] (0,0) circle (1.3pt);
    \node[black] at (-1.3,1.25) {$\lambda$};
  \end{scope}
\end{tikzpicture}
\caption{The sectors that fix the phases of $F$ and $\Delta_{\ell-1}$ ($m = 9$ and $\ell = 3$).}
\label{fig:phases}
\end{figure}

The function $F$ has no zero on the star-shaped domain $\C \setminus (-\infty, -e_1]$, and $F(0) > 0$ (see Figure~\ref{fig:phases}).
We denote by $\log F$ its holomorphic logarithm on this domain that is real at $0$.
Since $F$ is positive on $(-e_1, +\infty)$, $\log F$ is real there.
For $\ell \ge 2$, $\Delta_{\ell-1}$ has no zero on $\C \setminus [\lambda_0^{(\ell-1)}, +\infty)$, and $\Delta_{\ell-1}(0) > 0$.
We denote by $\log\Delta_{\ell-1}$ its holomorphic logarithm on this domain that is real at $0$, and it is real on $(-\infty, \lambda_0^{(\ell-1)})$.
For $\ell = 1$, we set $\log\Delta_0 = \log 2$.
Since $\mathfrak b_\ell^{(1)}(0) = \eta\,\Delta_{\ell-1}(0)/W_{bc_1}$ with $\Delta_{\ell-1}(0) > 0$, \eqref{eq:b-facteurs} shows that both sides of
\begin{equation}\label{eq:log-b}
  \begin{aligned}
  \arg\mathfrak b_\ell^{(1)}(\lambda) &= \arg\mathfrak b_\ell^{(1)}(0) + \Im\log F\bigl(\Lambda_b(\lambda)\bigr) - \Im\log F\bigl(\Lambda_a(\lambda)\bigr) \\
  &\quad + \Im\log\Delta_{\ell-1}(\omega^s\lambda),
  \end{aligned}
\end{equation}
are continuous arguments of $\mathfrak b_\ell^{(1)}$ on $[0, +\infty)$ with the same value at $0$, so they coincide.

As $\lambda \to +\infty$, Propositions~\ref{th:A} and~\ref{l:rayon-eval} give each term on the right-hand side of~\eqref{eq:log-b} up to an additive constant in $2\pi\Z$.
The following lemma determines these constants (see Figure~\ref{fig:phases}).

\begin{lemme}\label{l:secteur}
Let $\Omega$ be a closed sector with vertex $0$ and angle strictly less than $2\pi$, and let $g$ be an entire function without zeros on $\Omega$, positive on one of the two half-lines bounding $\Omega$.
Assume that
\begin{equation}\label{eq:secteur}
  g(\lambda) = e^{\Psi(\lambda)}\bigl(1 + O(|\lambda|^{-\rho})\bigr) \quad \text{uniformly on } \Omega \text{ as } |\lambda| \to \infty ,
\end{equation}
where $\Psi$ is continuous on $\Omega \setminus \{0\}$ and real on this half-line.
Then the continuous branch $\arg g$ of the argument of $g$ on $\Omega$ that vanishes at $0$ satisfies
\begin{equation*}
  \arg g = \Im\Psi + O(|\lambda|^{-\rho}) \quad \text{uniformly on } \Omega \text{ as } |\lambda| \to \infty .
\end{equation*}
\end{lemme}

\begin{proof}
Since $\Omega$ is star-shaped, $g$ has no zero on $\Omega$ and $g(0) > 0$, this branch exists and is unique.
Let $h = \arg g - \Im\Psi$.
Dividing both sides of~\eqref{eq:secteur} by their modulus gives $e^{ih} = 1 + O(|\lambda|^{-\rho})$ uniformly on $\Omega$.
Since the remainder is uniform, there is a single $R$ such that $e^{ih} \ne -1$ on $\Omega_R = \Omega \cap \{|\lambda| \ge R\}$.
This set is connected and meets the half-line where $g > 0$.
The continuous function $h$ avoids $\pi + 2\pi\Z$ on $\Omega_R$, so it takes values in a single interval $(2\pi q - \pi, 2\pi q + \pi)$, with the same $q$ in every direction of $\Omega$.
Moreover $h - 2\pi q$, which is the principal argument of $e^{ih}$, is $O(|\lambda|^{-\rho})$ uniformly on $\Omega_R$.
On the half-line where $g > 0$, $\arg g$ is continuous, vanishes at $0$ and takes values in $2\pi\Z$, so it is $0$, and $\Im\Psi = 0$.
Hence $q = 0$.
\end{proof}

\begin{proposition}\label{p:phase-niveaux}
Let $1 \le \ell \le n$.
On $[0, +\infty)$, $s_\ell\arg\mathfrak b_\ell^{(1)}$ is strictly decreasing.
As $\lambda \to +\infty$,
\begin{equation*}
  s_\ell\arg\mathfrak b_\ell^{(1)}(\lambda) = \pi - 2Z_\ell(\lambda) + O(\lambda^{-\rho}) , \qquad \bigl|\mathfrak b_\ell^{(1)}(\lambda)\bigr| = 1 + O(\lambda^{-\rho}) .
\end{equation*}
\end{proposition}

\begin{proof}
For real $\lambda$, $\Lambda_b(\lambda) = \overline{\Lambda_a(\lambda)}$.
Moreover $\log F(\bar\mu) = \overline{\log F(\mu)}$, since $\mu \mapsto \overline{\log F(\bar\mu)}$ is also a holomorphic logarithm of $F$ on $\C \setminus (-\infty, -e_1]$, real at $0$.
By~\eqref{eq:log-b}, for $\lambda \ge 0$,
\begin{equation*}
  s\arg\mathfrak b_\ell^{(1)}(\lambda) = \pi - (\ell+1)\theta_* - 2s\Im\log F\bigl(\Lambda_a(\lambda)\bigr) + s\Im\log\Delta_{\ell-1}(\omega^s\lambda) .
\end{equation*}

We apply Lemma~\ref{l:secteur} to $g = F$ on $\Omega = \{0 \le s\arg\mu \le \pi - \varphi_\ell\} \cup \{0\}$, with $\Psi(\mu) = K_m\mu^\rho - \frac14\log\mu$.
As $\pi - \varphi_\ell \le \pi - \theta_*$, $\Omega$ is contained in $\C \setminus (-\infty, -e_1]$, where $\Im\log F$ is the argument of $F$ that vanishes at $0$, and Proposition~\ref{th:A} with $\delta = \theta_*$ gives the asymptotics.
The function $F$ is positive on $\R_+$, where $\Psi$ is real.
Since $\rho(\pi - \varphi_\ell) = \frac{(\ell+1)\pi}{m}$ and $\pi - \varphi_\ell = 2(\ell+1)\theta_*$, we obtain
\begin{equation*}
  \Im\log F\bigl(\Lambda_a(\lambda)\bigr) = s\Bigl(K_m\sin\frac{(\ell+1)\pi}{m}\,\lambda^\rho - \frac{(\ell+1)\theta_*}{2}\Bigr) + O(\lambda^{-\rho}) .
\end{equation*}

For $\ell = 1$, $\Im\log\Delta_0 = 0$.
For $\ell \ge 2$, we apply Lemma~\ref{l:secteur} to $g = \Delta_{\ell-1}$ on $\Omega = \{2\theta_* \le s\arg\lambda \le \pi\} \cup \{0\}$, with $\Psi(\lambda) = \log 2 + \beta_{\ell-1}(-\lambda)^\rho$.
This sector is contained in $\C \setminus [\lambda_0^{(\ell-1)}, +\infty)$, where $\Im\log\Delta_{\ell-1}$ is the argument of $\Delta_{\ell-1}$ that vanishes at $0$.
The function $\Delta_{\ell-1}$ is positive on $\R_-$, where $\Psi$ is real.
Proposition~\ref{l:rayon-eval} with $\delta = 2\theta_*$ gives the asymptotics.
For $\lambda > 0$, the principal argument of $-\omega^s\lambda$ is $s(2\theta_* - \pi)$, and $\rho(\pi - 2\theta_*) = \frac\pi2$.
Hence
\begin{equation*}
  \Im\log\Delta_{\ell-1}(\omega^s\lambda) = -s\,\beta_{\ell-1}\,\lambda^\rho + O(\lambda^{-\rho}) .
\end{equation*}

The constant terms cancel. Since $2K_m\sin\frac{(\ell+1)\pi}{m} = \beta_{\ell+1}$ by~\eqref{eq:beta}, the recurrence satisfied by the $\beta_\ell$ and~\eqref{eq:Zl} give
\begin{equation*}
  s\arg\mathfrak b_\ell^{(1)}(\lambda) = \pi - (\beta_{\ell+1} + \beta_{\ell-1})\,\lambda^\rho + O(\lambda^{-\rho}) = \pi - 2Z_\ell(\lambda) + O(\lambda^{-\rho}) .
\end{equation*}

For the modulus, $|F(\Lambda_b(\lambda))| = |F(\Lambda_a(\lambda))|$, $|\eta| = 1$ and $|W_{bc_1}| = 2$, so that, by~\eqref{eq:b-facteurs}, $|\mathfrak b_\ell^{(1)}(\lambda)| = |\Delta_{\ell-1}(\omega^s\lambda)|/2$.
For $\lambda > 0$, $(-\omega^s\lambda)^\rho = -is\,\lambda^\rho$ is purely imaginary, and Proposition~\ref{l:rayon-eval} gives $|\Delta_{\ell-1}(\omega^s\lambda)| = 2\bigl(1 + O(\lambda^{-\rho})\bigr)$.

Finally, Lemma~\ref{l:phase} gives $s\,(\arg\mathfrak b_\ell^{(1)})' < 0$.
\end{proof}

Since $e^{is\pi} = -1$, Proposition~\ref{p:phase-niveaux} can also be written
\begin{equation}\label{eq:b-action}
  \mathfrak b_\ell^{(1)}(\lambda) = -e^{-2is Z_\ell(\lambda)}\bigl(1 + O(\lambda^{-\rho})\bigr) \qquad \text{as } \lambda \to +\infty .
\end{equation}
At infinity and up to sign, the cross-ratio is thus the exponential of $-2is$ times the action of level $\ell$.
On the real axis, Lemma~\ref{l:T} gives its modulus exactly.

\begin{lemme}\label{l:module}
Let $1 \le \ell \le n$.
If $\ell = 1$, $|\mathfrak b_1^{(1)}| = 1$ on $\R$.
If $\ell \ge 2$, then, for real $\lambda$,
\begin{equation*}
  \bigl|\mathfrak b_\ell^{(1)}(\lambda)\bigr|^2 = 1 + \frac14\,\Delta_\ell(\lambda)\,\Delta_{\ell-2}(\lambda) ,
\end{equation*}
and the modulus of $\mathfrak b_\ell^{(1)}$ equals $1$ exactly at the eigenvalues of levels $\ell$ and $\ell - 2$.
\end{lemme}

\begin{proof}
By the proof of Proposition~\ref{p:phase-niveaux}, $|\mathfrak b_\ell^{(1)}(\lambda)| = |\Delta_{\ell-1}(\omega^s\lambda)|/2$ for real $\lambda$, and $\Delta_0 = 2$.
For $2 \le \ell \le n$ and real $\lambda$, $\Delta_{\ell-1}(\omega^{-1}\lambda) = \overline{\Delta_{\ell-1}(\omega\lambda)}$. Lemma~\ref{l:T} at level $\ell - 1$ then gives $|\Delta_{\ell-1}(\omega\lambda)|^2 = 4 + \Delta_\ell(\lambda)\,\Delta_{\ell-2}(\lambda)$, hence the formula.
\end{proof}

\begin{remarque}\label{r:module}\enbloc
We can improve the remainder of the modulus in~\eqref{eq:b-action}.
For $1 \le \ell \le n$ and $0 < c < \beta_\ell\sin\frac\pi m$, there is $C > 0$ such that, for every $\lambda \ge 0$, $|\Delta_\ell(\lambda)| \le C\,e^{-c\lambda^\rho}$, and $\bigl|\mathfrak b_\ell^{(1)}(\lambda)\bigr| = 1 + O(e^{-c\lambda^\rho})$ as $\lambda \to +\infty$.
Indeed, for $\delta > 0$ small enough, Proposition~\ref{l:rayon-eval} bounds the function $\Delta_\ell(\lambda)\,e^{c\lambda^\rho}$ on the half-lines $\arg\lambda = \pm\delta$.
We apply the Phragmén--Lindelöf principle to this function, which has order $\rho < \pi/(2\delta)$, in the sector $|\arg\lambda| \le \delta$.
For $\ell \ge 2$, $\Delta_{\ell-2}$ is bounded on $\R_+$, by the same argument or because $\Delta_0 = 2$, and the estimate of the modulus follows from Lemma~\ref{l:module}.
\end{remarque}

\subsection{Counting the eigenvalues}\label{sec:demo-comptage}

The eigenvalues of $\P_n^\ell$ are among the points of $[0, +\infty)$ where the argument of $\mathfrak b_\ell^{(1)}$ lies in $2\pi\Z$, since $\mathfrak b_\ell^{(1)} = 1$ there.
We want to show that every such point is an eigenvalue,
and we use a counting argument.
By~\eqref{eq:Delta-produit}, the logarithm of $\Delta_\ell(-r)/\Delta_\ell(0)$ is the sum of $\log(1 + r/w)$ over the eigenvalues $w$ of $\P_n^\ell$, and Lemma~\ref{l:loin} gives its growth up to $O(1)$.
We compute the same sum over the points where $Z_\ell = (j + \frac12)\pi$, $j \ge 0$, which, by Proposition~\ref{p:phase-niveaux}, are close to the points where the argument of $\mathfrak b_\ell^{(1)}$ lies in $2\pi\Z$.
A missing eigenvalue would cost a term of order $\log r$.

\begin{lemme}\label{l:somme}
Let $1 \le \ell \le n$ and, for $j \ge 0$, let $\lambda^0_j > 0$ be such that $Z_\ell(\lambda^0_j) = (j + \frac12)\pi$, with $Z_\ell$ given by~\eqref{eq:Zl}.
As $r \to +\infty$,
\begin{equation*}
  \sum_{j \ge 0}\log\Bigl(1 + \frac{r}{\lambda^0_j}\Bigr) = \beta_\ell\,r^\rho + O(1) ,
\end{equation*}
with $\beta_\ell$ given by~\eqref{eq:beta}.
\end{lemme}

\begin{proof}
Since $Z_\ell$ is proportional to $\lambda^\rho$ by~\eqref{eq:Zl},
\begin{equation*}
  \Bigl(\frac{r}{\lambda^0_j}\Bigr)^\rho = \frac{Z_\ell(r)}{Z_\ell(\lambda^0_j)} = \frac{Z_\ell(r)}{(j + \frac12)\pi} = \frac1{u_j} ,
\end{equation*}
where $u_j = (j + \frac12)h$ and $h = \pi/Z_\ell(r)$.
With $q(u) = \log(1 + u^{-1/\rho})$, we thus have $\log(1 + r/\lambda^0_j) = q(u_j)$, hence
\begin{align*}
  \sum_{j \ge 0}\log\Bigl(1 + \frac{r}{\lambda^0_j}\Bigr) &= \frac{Z_\ell(r)}{\pi}\sum_{j \ge 0}h\,q(u_j) \\
  &= \frac{Z_\ell(r)}{\pi}\int_0^\infty q(u)\,du + \frac{Z_\ell(r)}{\pi}\Bigl(\sum_{j \ge 0}h\,q(u_j) - \int_0^\infty q(u)\,du\Bigr) .
\end{align*}
An integration by parts, whose boundary terms vanish, and the change of variable $u = t^\rho$ give
\begin{equation*}
  \int_0^\infty q(u)\,du = \frac1\rho\int_0^\infty\frac{du}{1 + u^{1/\rho}} = \int_0^\infty\frac{t^{\rho-1}}{1 + t}\,dt = \Gamma(\rho)\,\Gamma(1 - \rho) = \frac{\pi}{\sin\pi\rho} .
\end{equation*}
Since $\sin\pi\rho = \cos\frac\pi m$ and $Z_\ell(r) = \beta_\ell\cos\frac\pi m\,r^\rho$ (Section~\ref{sec:action}), the first term is $\beta_\ell\,r^\rho$.

Since $Z_\ell(r)/\pi = 1/h$, it remains to show that the term in parentheses is $O(h)$ for $h \le 1$.
The sum $\sum_j h\,q(u_j)$ is the Riemann sum of $q$ with step $h$ at the midpoints $u_j$ of the intervals $[jh, (j+1)h]$.
We have $0 \le q''(u) \le c\,u^{-2}$, with $c = \frac1\rho\bigl(1 + \frac1\rho\bigr)$.
On $[jh, (j+1)h]$, $j \ge 1$, the error of the midpoint rule is thus at most $\frac{h^3}{24}\sup_{[jh, (j+1)h]}|q''| \le \frac{c\,h}{24\,j^2}$, and these errors have a sum $O(h)$.
On $[0, h]$, we write $q(u) = -\frac1\rho\log u + \log(1 + u^{1/\rho})$.
The first term gives the error $\frac h\rho(1 - \log 2)$, and the second one an error at most $h\log 2$, since $0 \le \log(1 + u^{1/\rho}) \le \log 2$ for $u \le 1$.
\end{proof}

For any sequence of positive numbers whose counting function is equivalent to $Z_\ell(r)/\pi$, Levin \cite[Chapter~I, §17, Theorem~25]{Levin:1964} gives the same main term $\beta_\ell\,r^\rho$, with remainder $o(r^\rho)$.
The counting requires the remainder $O(1)$ of the previous lemma.

\begin{proposition}\label{p:comptage-niveaux}\sanscoupure
Let $1 \le \ell \le n$, let $\lambda_j^{(\ell)}$, $j \ge 0$, be the eigenvalues of $\P_n^\ell$ in increasing order, and $\CN_\ell$ their counting function (Section~\ref{sec:comptage-intro}).
\begin{enumerate}
\item[(i)]
For every $\lambda \ge 0$, with the branch of $\arg\mathfrak b_\ell^{(1)}$ of Section~\ref{sec:phases},
\begin{equation*}
  \CN_\ell(\lambda) = 1 + \Bigl\lfloor -\frac{s_\ell\arg\mathfrak b_\ell^{(1)}(\lambda)}{2\pi} \Bigr\rfloor .
\end{equation*}
In other words, for every $j \ge 0$, $s_\ell\arg\mathfrak b_\ell^{(1)}\bigl(\lambda_j^{(\ell)}\bigr) = -2\pi j$.
\item[(ii)]
There is $C > 0$ such that, for every $\lambda > 0$, $|\CN_\ell(\lambda) - Z_\ell(\lambda)/\pi| \le \frac12 + C\lambda^{-\rho}$.
\item[(iii)]
There is $C > 0$ such that, for every $j \ge 0$, $\bigl|Z_\ell\bigl(\lambda_j^{(\ell)}\bigr) - (j + \frac12)\pi\bigr| \le C\bigl(\lambda_j^{(\ell)}\bigr)^{-\rho}$.
\end{enumerate}
\end{proposition}

\begin{proof}
Let $\Theta = s\arg\mathfrak b_\ell^{(1)}$.
By Lemma~\ref{l:b-zero}, $\Theta(0) = \pi - (\ell+1)\theta_* \in (0, \pi)$.
By Proposition~\ref{p:phase-niveaux}, $\Theta$ is strictly decreasing, and it tends to $-\infty$.
For every $j \ge 0$, there is a unique $\nu_j > 0$ such that $\Theta(\nu_j) = -2\pi j$, and these are the only points of $[0, +\infty)$ where $\Theta \in 2\pi\Z$.
We know that the eigenvalues of $\P_n^\ell$ are the zeros of $\Delta_\ell$ (Section~\ref{sec:secteurs-intro}), that they lie in $(0, +\infty)$ (Proposition~\ref{c:realite}), and that $\mathfrak b_\ell^{(1)} = 1$ there (proof of Proposition~\ref{th:zeros-simples}).
They are thus among the $\nu_j$.
Let $\mathcal J \subset \N$ be the set of $j$ such that $\nu_j$ is an eigenvalue.
It remains to show that $\mathcal J = \N$.

On the one hand, since the zeros of $\Delta_\ell$ are simple (Proposition~\ref{th:zeros-simples}), each $\nu_j$, $j \in \mathcal J$, appears only once in~\eqref{eq:Delta-produit}, which reads $\Delta_\ell(\lambda) = \Delta_\ell(0)\prod_{j \in \mathcal J}(1 - \lambda/\nu_j)$.
A multiple zero would be counted several times in the sum below, and could make up for a missing eigenvalue.
At $\lambda = -r$, the asymptotics of Lemma~\ref{l:loin} give, as $r \to +\infty$,
\begin{equation*}
  \sum_{j \in \mathcal J}\log\Bigl(1 + \frac{r}{\nu_j}\Bigr) = \beta_\ell\,r^\rho + O(1) .
\end{equation*}
On the other hand, $\Theta(\nu_j) = -2\pi j$ and Proposition~\ref{p:phase-niveaux} give, for every $j \ge 0$,
\begin{equation*}
  Z_\ell(\nu_j) = \Bigl(j + \frac12\Bigr)\pi + O(\nu_j^{-\rho}) .
\end{equation*}
In particular, $Z_\ell(\nu_j) \sim j\pi$ as $j \to \infty$, so that $\nu_j^{-\rho} = O(1/j)$ by~\eqref{eq:Zl}.
With the $\lambda^0_j$ of Lemma~\ref{l:somme}, we have, for $j \ge 1$,
\begin{equation*}
  \Bigl(\frac{\nu_j}{\lambda^0_j}\Bigr)^\rho = \frac{Z_\ell(\nu_j)}{Z_\ell(\lambda^0_j)} = 1 + O(j^{-2}) ,
\end{equation*}
so that the series $\sum_j |\log(\nu_j/\lambda^0_j)|$ converges.
For every $r > 0$, the function \mbox{$t \mapsto \log(1 + r\,e^{-t})$} is $1$-Lipschitz.
Therefore
\begin{equation*}
  \Bigl|\log\Bigl(1 + \frac{r}{\nu_j}\Bigr) - \log\Bigl(1 + \frac{r}{\lambda^0_j}\Bigr)\Bigr| \le \Bigl|\log\frac{\nu_j}{\lambda^0_j}\Bigr| ,
\end{equation*}
the general term of a convergent series that does not depend on $r$.
Lemma~\ref{l:somme} gives
\begin{equation*}
  \sum_{j \ge 0}\log\Bigl(1 + \frac{r}{\nu_j}\Bigr) = \beta_\ell\,r^\rho + O(1) .
\end{equation*}
Taking the difference with the sum over $\mathcal J$, we obtain that $\sum_{j \notin \mathcal J}\log(1 + r/\nu_j)$ is bounded as $r \to +\infty$.
But each of its terms tends to $+\infty$:
the sum is empty, $\mathcal J = \N$, and $\lambda_j^{(\ell)} = \nu_j$, which is the second assertion of (i).

It implies the first one. Indeed
for $\lambda \in [\nu_j, \nu_{j+1})$, there are $j + 1$ eigenvalues in $[0, \lambda]$, and $-\Theta(\lambda)/2\pi \in [j, j+1)$.
For $0 \le \lambda < \nu_0$, there are none, and $-\Theta(\lambda)/2\pi \in [-1, 0)$.
In both cases, $\CN_\ell(\lambda) = 1 + \lfloor -\Theta(\lambda)/2\pi \rfloor$.
Conversely, if the first assertion holds, $-\Theta/2\pi$ is less than $j$ just before $\lambda_j^{(\ell)}$, where $\CN_\ell$ jumps from $j$ to $j + 1$, and at least $j$ at this point.
Since $\Theta$ is continuous, $\Theta(\lambda_j^{(\ell)}) = -2\pi j$.

Since $\lambda_j^{(\ell)} = \nu_j$, the estimate of $Z_\ell(\nu_j)$ above is (iii).
By Proposition~\ref{p:phase-niveaux}, $-\Theta(\lambda)/2\pi = Z_\ell(\lambda)/\pi - \frac12 + R(\lambda)$, with $|R(\lambda)| \le C\lambda^{-\rho}$ for $\lambda \ge 1$.
By (i), $\CN_\ell(\lambda) - 1 \le -\Theta(\lambda)/2\pi < \CN_\ell(\lambda)$, hence $|\CN_\ell(\lambda) - Z_\ell(\lambda)/\pi| \le \frac12 + |R(\lambda)|$.
This gives (ii) for $\lambda \ge 1$.
On $(0, 1)$, the left-hand side is bounded, and (ii) holds after increasing $C$.
\end{proof}

\begin{proof}[Proof of Theorem~\ref{th:comptage} and Corollary~\ref{c:rang}]
For $\ell = n$, we have $s_n = 1$, $\mathfrak b_n^{(1)} = \mathfrak b$, and $Z_n(\lambda) = \B_m\cos\frac{\pi}{2m}\,\lambda^\rho$ by~\eqref{eq:Zl}.
We have seen after~\eqref{eq:b-facteurs} that $\mathfrak b$ has no zero and no pole on $[0, +\infty)$.
By Lemma~\ref{l:b-zero}, the branch of $\arg\mathfrak b$ that equals $\pi - (n+1)\theta_*$ at $0$ is the branch of Section~\ref{sec:phases}.
It is the only one for which the formula of point (i) holds at $\lambda = 0$, where there is no eigenvalue.
The rest of Theorem~\ref{th:comptage} is Proposition~\ref{p:phase-niveaux} and points (i) and (ii) of Proposition~\ref{p:comptage-niveaux}.
Corollary~\ref{c:rang} is Proposition~\ref{p:comptage-niveaux}~(iii), by~\eqref{eq:Zl}, and the comparison with~\eqref{eq:principal} gives $N_0(m, \ell) = 0$.
\end{proof}

\begin{remarque}\label{r:sibuya-seul}
Point (i) and the vanishing of $N_0(m, \ell)$ only require Sibuya's $o(1)$. Shin's remainders $O(|\mu|^{-\rho})$ are only used in points (ii), (iii) and in Corollary~\ref{c:rang}.
With $o(1)$, the proof above gives $\log(\nu_j/\lambda^0_j) = o(1/j)$ instead of $O(j^{-2})$.
Since the derivative of $t \mapsto \log(1 + r\,e^{-t})$ is bounded by $\min(1, r\,e^{-t})$, splitting the comparison of the two sums at $j \simeq r^\rho$ still gives $\sum_{j \notin \mathcal J}\log(1 + r/\nu_j) = o(\log r)$, whereas each of its terms is equivalent to $\log r$.
The vanishing of $N_0(m, \ell)$ also follows from Theorem~1.1 of Shin \cite{Shin:2011} and Lemmas~\ref{l:loin} and~\ref{l:somme} of the present paper, which do not involve cross-ratios.
Indeed, in~\eqref{eq:principal}, the eigenvalue $\lambda_j^{(\ell)}$ is close to the point $\lambda^0_{j+N_0}$ of Lemma~\ref{l:somme}.
The comparison made in the proof of Proposition~\ref{p:comptage-niveaux}, with this shift of the index, gives $\sum_j \log(1 + r/\lambda_j^{(\ell)}) = \beta_\ell\,r^\rho - N_0\log r + O(1)$, whereas Lemma~\ref{l:loin} gives $\beta_\ell\,r^\rho + O(1)$.
\end{remarque}

\begin{remarque}\label{r:niveau-un}
At level $1$, the counting argument in the proof of Proposition~\ref{p:comptage-niveaux} is not needed.
Since $|\mathfrak b_1^{(1)}| = 1$ on $\R$ (Lemma~\ref{l:module}), $\mathfrak b_1^{(1)} = 1$ at each point where its argument lies in $2\pi\Z$, and such a point is an eigenvalue.
Proposition~\ref{p:comptage-niveaux} also becomes an explicit quantization condition, which involves only the Dirichlet eigenvalues $e_k$ of Lemma~\ref{l:zeros-FG}.
Indeed, $\Delta_0 = 2$, and $\Lambda_a(\lambda) = e^{is_1(\pi - \varphi_1)}\lambda$ (see after~\eqref{eq:b-facteurs}), where $\pi - \varphi_1 = 4\theta_*$ by~\eqref{eq:vartheta}, so that $\Lambda_a(\lambda) = \omega^{2s_1}\lambda$ by~\eqref{eq:omega}.
By~\eqref{eq:b-facteurs}, $\mathfrak b_1^{(1)}$ is thus, up to a constant factor, the quotient of the values of $F$ at the two conjugate points $\overline{\Lambda_a(\lambda)}$ and $\Lambda_a(\lambda)$.
By Lemma~\ref{l:zeros-F}, $F(\mu) = F(0)\prod_k(1 + \mu/e_k)$.
For $\lambda > 0$, each factor $1 + \omega^2\lambda/e_k$ stays in the upper half-plane, since $0 < 4\theta_* < \pi$, and its argument increases strictly from $0$ to $4\theta_*$.
It is the angle between $\R_+$ and the segment from $-e_k$ to $\omega^2\lambda$.
The proof of Proposition~\ref{p:phase-niveaux} then gives
\begin{equation*}
  s_1\arg\mathfrak b_1^{(1)}(\lambda) = \pi - 2\theta_* - 2\sum_{k \ge 1}\arg\Bigl(1 + \frac{\omega^2\lambda}{e_k}\Bigr) ,
\end{equation*}
and, by Proposition~\ref{p:comptage-niveaux}~(i), $\lambda_j^{(1)}$ is the unique $\lambda > 0$ such that
\begin{equation*}
  \sum_{k \ge 1}\arg\Bigl(1 + \frac{\omega^2\lambda}{e_k}\Bigr) = \Bigl(j + \frac12\Bigr)\pi - \theta_* .
\end{equation*}
For $n = 1$, this is the condition stated in the introduction, with $\omega^2 = e^{4i\pi/5}$ and $\theta_* = \frac\pi5$.

At the eigenvalues of level $1$, Dorey, Dunning and Tateo write the relation $\prod_k (1 + \omega^2\lambda/e_k)/(1 + \omega^{-2}\lambda/e_k) = -\omega^{-1}$, and deduce reality from it \cite[(B.5), with $\alpha = l = 0$]{Dorey:2001}.
For real $\lambda$, its left-hand side is the exponential of $2i$ times the above sum.
Since $-\omega^{-1} = e^{i(\pi - 2\theta_*)}$, this relation is $\mathfrak b_1^{(1)}(\lambda) = 1$, and their argument is that of Corollary~\ref{c:birapport}, as said after Proposition~\ref{c:realite}.
It gives the sum modulo $\pi$.
Proposition~\ref{p:comptage-niveaux} fixes its value, that is, the position of each eigenvalue in increasing order.
\end{remarque}

For $\ell = n$, the $\lambda^0_j$ of Lemma~\ref{l:somme} are the solutions of the Bohr--Sommerfeld rule at leading order, $Z_n(\lambda) = (j + \frac12)\pi$. For $m = 3$, this rule is Fedoryuk's \cite{Fedoryuk:1965}.
By Corollary~\ref{c:rang}, the eigenvalues are close to the $\lambda^0_j$: $\lambda_j - \lambda^0_j = O(\lambda_j^{-2/m})$, since $Z_n$ is proportional to $\lambda^\rho$ and $1 - 2\rho = -\frac2m$.

Shin proves his Theorem~1.1 \cite{Shin:2011} for the problem $H_\ell$ with potential $(-1)^\ell(it)^m - P(it)$, where $P$ runs over the space $\mathcal P$ of polynomials of degree at most $m - 1$ with complex coefficients (Remark~\ref{r:shin-H}).
We denote by $D_P$ his Wronskian, whose zeros, with their order, are the eigenvalues of this problem.

\begin{lemme}\label{l:perturbe}
Let $1 \le \ell \le n$ and $P \in \mathcal P$.
Number the eigenvalues of the problem $H_\ell$ perturbed by $P$, from $0$ by increasing modulus, each repeated according to its order as a zero of $D_P$.
They then satisfy the expansion of Theorem~1.1 of Shin \cite{Shin:2011} with $N_0(m, \ell) = 0$.
\end{lemme}

\begin{proof}
By Theorem~1.1 of Shin, $N_0(m, \ell)$ does not depend on $P$.
For $P = 0$, his ordering is that of Proposition~\ref{p:comptage-niveaux}, by Theorem~\ref{th:simple}, and $N_0(m, \ell)$ is zero by Corollary~\ref{c:rang}.
\end{proof}

As in the self-adjoint case, the leading term of the Weyl law of Theorem~\ref{th:comptage} can be written as an integral over phase space, here of a function of the complex symbol $\xi^2 + i\,x^m$.

\begin{proposition}\label{p:volume}
Let $h$ be holomorphic in a neighbourhood of the closed half-plane $\Re z \ge 0$, and assume that there are $C > 0$ and $a > \rho$ such that, for $\Re z \ge 0$, $|h(z)| \le C\,(1 + |z|)^{-a}$.
Then
\begin{equation*}
  \frac{1}{2\pi}\iint_{\R^2}h(\xi^2 + i\,x^m)\,dx\,d\xi = \frac1\pi\,\B_m\cos\frac{\pi}{2m}\int_0^\infty h(\lambda)\,d(\lambda^\rho) ,
\end{equation*}
and, as $T \to +\infty$,
\begin{equation*}
  \sum_{j \ge 0} h\Bigl(\frac{\lambda_j}{T}\Bigr) = \frac{T^\rho}{2\pi}\iint_{\R^2}h(\xi^2 + i\,x^m)\,dx\,d\xi + O(1) .
\end{equation*}
\end{proposition}

\begin{proof}
For the first formula, we first integrate in $\xi$.
For $\Re w \ge 0$, $|\xi^2 + w| \ge \max(\xi^2, |w|)$.
The function $\psi(w) = \int_\R h(\xi^2 + w)\,d\xi$ is thus holomorphic on $\Re w > 0$, continuous on $\Re w \ge 0$, and $\psi(w) = O\bigl((1 + |w|)^{\frac12 - a}\bigr)$.
Since $m\,(a - \frac12) > 1$, the double integral converges absolutely.
We then rotate the contour of the integral of $\psi(i\,x^m)$ in $x$, setting $x = e^{-i\pi/(2m)}u$ for $x > 0$ and $x = -e^{i\pi/(2m)}u$ for $x < 0$, with $u > 0$.
On the arc $|x| = R$ swept during the rotation, $i\,x^m$ stays in the half-plane $\Re \ge 0$, with modulus $R^m$.
The contribution of the arc is thus $O(R^{1 + m/2 - ma}) = O(R^{m(\rho - a)})$, which tends to $0$ since $a > \rho$.
We obtain
\begin{equation*}
  \frac{1}{2\pi}\iint_{\R^2}h(\xi^2 + i\,x^m)\,dx\,d\xi = \cos\frac{\pi}{2m}\,\frac{1}{2\pi}\iint_{\R^2}h(\xi^2 + |x|^m)\,dx\,d\xi ,
\end{equation*}
and the first formula follows from the fact that the volume $\frac{1}{2\pi}\bigl|\{\xi^2 + |x|^m \le \lambda\}\bigr|$ equals $\frac1\pi\,\B_m\,\lambda^\rho$.
Finally, $\sum_j h(\lambda_j/T) = \int_0^\infty h(\lambda/T)\,d\CN(\lambda)$.
Since $Z_n$ is homogeneous of degree $\rho$, an integration by parts and point~(iii) of Theorem~\ref{th:comptage} give the second assertion, because $\int_0^\infty (1 + u^{-\rho})\,|h'(u)|\,du$ is finite.
Indeed, $h'$ is bounded near $0$, since $h$ is holomorphic in a neighbourhood of the closed half-plane, and $h'(u) = O\bigl(u^{-1}(1 + u)^{-a}\bigr)$ by the Cauchy inequalities.
\end{proof}

\section{The potential \texorpdfstring{$i\,(x^3 + \alpha x)$}{i(x\^{}3 + alpha x)}}\label{sec:nonhom}

In this section, $\alpha$ is real, and we study the operator $-\partial_x^2 + V_\alpha$, with $V_\alpha(x) = i\,(x^3 + \alpha\,x)$.
Its leading term is that of $\P_1$, with $m = 3$, so that $n = 1$, $\theta_* = \frac\pi5$ and $\rho = \frac56$.
We again use the solution $f(t, b, \mu)$ of $g'' = (t^3 + b\,t + \mu)\,g$ (Section~\ref{sec:solution-sibuya}).
For $j \in \Z/5\Z$, we set
\begin{equation*}
  u_j^\alpha(x, \lambda) = f\bigl(e^{-i\theta_j}x,\ \alpha_j,\ \Lambda_j(\lambda)\bigr) , \qquad \alpha_j = i\alpha\,e^{3i\theta_j} ,
\end{equation*}
with $\Lambda_j(\lambda) = -e^{2i\theta_j}\lambda$ as in~\eqref{eq:uj}.
For $\alpha = 0$, $u_j^0$ is the solution $u_j$ of~\eqref{eq:uj}, and the properties of these solutions established in Sections~\ref{sec:solution-sibuya} and~\ref{sec:config} and in Appendix~\ref{sec:annexe-spectre} carry over to the case $\alpha \ne 0$.

\begin{lemme}\label{l:faits-alpha}\leavevmode
\begin{enumerate}
\item[(i)]
The operator $-\partial_x^2 + V_\alpha$, with domain $\CD_1$, is closed and maximal accretive, with compact resolvent.
\item[(ii)]
The function $u_j^\alpha(\cdot, \lambda)$ is a solution of $u'' = (V_\alpha - \lambda)\,u$, entire in $(x, \lambda)$.
It decays exponentially, together with its derivative, along every half-line with direction inside $e^{i\theta_0}S_j$, and every solution that is not proportional to it grows exponentially there.
The Wronskians $W_{j,j+1}$ are nonzero constants.
\item[(iii)]
For every $x \in \C$, the function $\lambda \mapsto u_j^\alpha(x, \lambda)$ is entire of order at most $\rho$.
\item[(iv)]
The functions $\partial_\lambda u_j^\alpha$ and $\partial_\lambda (u_j^\alpha)'$ decay exponentially along these half-lines.
\item[(v)]
The number $\lambda$ is an eigenvalue if and only if the Wronskian $\mathcal W = W[u_0^\alpha, u_2^\alpha]$ vanishes at $\lambda$, and the eigenspace then has dimension $1$.
\item[(vi)]
We have $\sigma u_j^\alpha(\cdot, \lambda) = u_{\sigma(j)}^\alpha(\cdot, \bar\lambda)$, with $\sigma(j) = 2 - j$.
\end{enumerate}
\end{lemme}

\begin{proof}
(i) The proofs of Lemma~\ref{l:ferme}, Corollary~\ref{c:ferme} and Lemmas~\ref{l:resolvante} and~\ref{l:compacte} only use that the potential is purely imaginary on $\R$, that $|V'| \le C\,(|V| + 1)$, and that $|V(x)| \ge \frac12|x|^m$ for $|x|$ large, and $V_\alpha$ has these properties.

(ii) For $x = e^{i\theta_j}t$, the equation $u'' = (V_\alpha - \lambda)\,u$ becomes $g'' = \bigl(t^3 + \alpha_j\,t + \Lambda_j(\lambda)\bigr)\,g$, since $i\,e^{5i\theta_j} = 1$.
Points (ii), (iii) and (v) of Proposition~\ref{p:sibuya-globale} hold for $f(\cdot, b, \mu)$, and give (ii) as for $\alpha = 0$ (Section~\ref{sec:fibre} and proof of Lemma~\ref{l:regles}).

(iii) Point (iv) of Proposition~\ref{p:sibuya-globale} gives the order of $u_j^\alpha(0, \cdot)$ and $(u_j^\alpha)'(0, \cdot)$.
For other $x$, we write $u_j^\alpha(x, \lambda)$ in the basis of the solutions with Cauchy data $(1, 0)$ and $(0, 1)$ at $0$, which are entire in $\lambda$ of order at most $\frac12$ by Gronwall's lemma along $[0, x]$.

(iv) The proof of Lemma~\ref{l:derivee-wronskien} applies, since the asymptotics of Proposition~\ref{p:sibuya-globale}~(ii) hold for $f(\cdot, b, \mu)$, uniformly for $\lambda$ in a compact set.

(v) The proofs of Lemma~\ref{l:propre-annexe}~(ii) and Proposition~\ref{p:spectre}~(ii) apply, with (ii) instead of Proposition~\ref{p:sibuya-globale}~(iii).

(vi) Since $\theta_{\sigma(j)} = -\pi - \theta_j$ and $\alpha$ is real, $\alpha_{\sigma(j)} = \overline{\alpha_j}$.
Moreover $f(t, b, \mu) = \overline{f(\bar t, \bar b, \bar\mu)}$, since both sides solve the same equation, with the same asymptotics on $\R_+$.
The proof of the relation $\sigma u_j(\cdot, \lambda) = u_{\sigma(j)}(\cdot, \bar\lambda)$ in Lemma~\ref{l:regles} then applies.
\end{proof}

From now on, we write $u_j$ instead of $u_j^\alpha$, and we omit $\alpha$ from the notation of the objects built from these solutions as in Section~\ref{sec:config}: the points $p_j$, the Wronskians $W_{jk}$ and $\mathcal W = W_{02}$, whose zeros are the eigenvalues.
Since $m = 3$, the problem on $\R$ is that of the chord $\{0, 2\}$, of level $1$, and the vertex $1$ of its short arc is fixed by $\sigma$.
Notice that the rotation $\mathcal R$ is no longer a symmetry, but $\sigma$ still is.

At level $1$, the proof of Proposition~\ref{c:realite} uses only two consequences of homogeneity.
The first one is that the sides $W_{j,j+1}$ are nonzero constants, which remains true.
The second one is the position of the poles of the symmetrized cross-ratio.
By~\eqref{eq:birapdouble} and Proposition~\ref{p:config}~(iv), it is here, with $u_0(0, \cdot) = u_2(0, \cdot)^*$ by Lemma~\ref{l:faits-alpha}~(vi),
\begin{equation*}
  \CB_1^{(1)}(\lambda) = \Bigl(\frac{W_{21}}{W_{01}}\,\frac{u_0(0, \lambda)}{u_2(0, \lambda)}\Bigr)^2 .
\end{equation*}
Its poles are the $\lambda$ such that $u_2(0, \lambda) = 0$, that is, those at which $p_2$ meets the point $p_\infty$ (Proposition~\ref{p:config}~(v)).
We call them the charges (see~\eqref{eq:CBy-produit} below).
Along the half-line $x = r\,e^{i\theta_2}$, $\theta_2 = -\frac{\pi}{10}$, a charge has the form $e^{i\pi/5}\delta$, where $\delta$ is an eigenvalue of the Dirichlet problem for $-v'' + (r^3 + \alpha\,e^{i\pi/5}\,r)\,v = \delta\,v$ on $[0, +\infty)$.
If $v$ is a corresponding eigenfunction,
\begin{equation*}
  \delta\int_0^\infty |v|^2\,dr = \int_0^\infty |v'|^2\,dr + \int_0^\infty r^3|v|^2\,dr + \alpha\,e^{i\pi/5}\int_0^\infty r\,|v|^2\,dr .
\end{equation*}
For $\alpha \ge 0$, we thus have $\Re\delta > 0$ and $\Im\delta \ge 0$, and the charges lie in $\C_+$.
The proof of Proposition~\ref{c:realite} then applies without change, and gives back Shin's result \cite{Shin:2002} by his own scheme: the zeros of the Cauchy data at $0$ are placed by an energy identity on a half-line from $0$.

Now for $\alpha < 0$, we have $\Im\delta < 0$, and the energy identity no longer places the charges in $\C_+$.
We then integrate along a half-line that does not start from $0$.
Let $y$ be real, $\vartheta \in (-\frac\pi6, 0)$, and $\lambda$ such that $u_2(iy, \lambda) = 0$.
The direction $\vartheta$ is within $\frac\pi5$ of $\theta_2$, hence inside $e^{i\theta_0}S_2$, and by Lemma~\ref{l:faits-alpha}~(ii), the function $v(r) = u_2(iy + r\,e^{i\vartheta}, \lambda)$ and its derivative decay exponentially.
We have $v(0) = 0$, and $-v'' + e^{2i\vartheta}\bigl(V_\alpha(x) - \lambda\bigr)\,v = 0$ along the half-line $x = iy + r\,e^{i\vartheta}$.
We multiply by $\bar v$, integrate, and multiply by $e^{-2i\vartheta}$.
Since $\Im V_\alpha(x) = \Re(x^3 + \alpha x)$, the imaginary part gives
\begin{equation}\label{eq:rayon}
  \Im\lambda \int_0^\infty |v|^2\,dr = \gamma\int_0^\infty |v'|^2\,dr + \int_0^\infty Q\,|v|^2\,dr ,
\end{equation}
with $\gamma = -\sin 2\vartheta$ and
\begin{equation*}
  Q(r) = \Re(x^3 + \alpha x) = \cos(3\vartheta)\,r^3 + 3y\gamma\,r^2 + (\alpha - 3y^2)\cos(\vartheta)\,r .
\end{equation*}
For $y > 0$, the term $3y\gamma\,r^2$ is positive and helps to compensate the negative term in $\alpha$.

We therefore take the Cauchy data at $iy$ rather than at $0$.
The points $p_j$ and their cross-ratios do not change, only the coordinates do.
The Cauchy data at $iy$ induce on $\mathbb P(E)$ the coordinate $\chi_y([u]) = u'(iy)/u(iy)$.
They depend linearly on the Cauchy data at $0$, so $\chi_y$ differs from the coordinate $\chi$ of Section~\ref{sec:fibre} by a homography on each fibre.
What changes is the Dirichlet point, the line $[u]$ where $u$ is a nonzero solution with $u(iy) = 0$.
It is the point $\chi_y([u]) = \infty$.
For $y = 0$, we have $\chi_0 = \chi$, and $[u]$ is the point $p_\infty$.
The involution $\sigma$ maps $[u]$ to $[\sigma u]$, and $\sigma u(iy) = \overline{u(iy)} = 0$, so it fixes the Dirichlet point at $iy$.
The charges defined above are the $\lambda$ at which $p_2$ meets the Dirichlet point at $0$.
We also call charges at the point $iy$ the $\lambda$ at which $p_2$ meets the Dirichlet point at $iy$, that is, the zeros of the entire function $\mathfrak h(\lambda) = u_2(iy, \lambda)$.
By Lemma~\ref{l:faits-alpha}~(vi), $u_0(iy, \cdot) = \mathfrak h^*$.

We denote by $\mathfrak b_y$ the cross-ratio of the points $p_2$, $p_0$, $p_1$ and the Dirichlet point at $iy$.
In the coordinate $\chi_y$, where we still denote by $p_j$ the coordinate $\chi_y(p_j)$ of $p_j$, the Cauchy data of $u_j$ at $iy$ are $u_j(iy)\,(1, p_j)$, and the computation of Proposition~\ref{p:config}~(iv) gives $W_{jk} = u_j(iy)\,u_k(iy)\,(p_k - p_j)$.
Since $W_{20} = -\mathcal W$, we get
\begin{equation}\label{eq:by}
  \mathfrak b_y = \frac{p_1 - p_2}{p_1 - p_0} = \frac{W_{21}}{W_{01}}\,\frac{\mathfrak h^*}{\mathfrak h} , \qquad
  \mathfrak b_y - 1 = \frac{p_0 - p_2}{p_1 - p_0} = -\frac{\mathcal W\,u_1(iy, \cdot)}{W_{01}\,\mathfrak h} .
\end{equation}
Rule~(iii) of Lemma~\ref{l:regles} holds for $V_\alpha$ by Lemma~\ref{l:faits-alpha}~(vi).
It gives $W_{01} = -W_{21}^*$, and these two sides are constants.
Hence $|W_{01}| = |W_{21}|$, and $\mathfrak b_y^* = 1/\mathfrak b_y$.
The symmetrized cross-ratio is $\CB_y = \mathfrak b_y/\mathfrak b_y^* = \mathfrak b_y^2$.
For $y = 0$, it is the symmetrized cross-ratio $\CB_1^{(1)}$ of Section~\ref{sec:birapport}.

\begin{proposition}\label{p:point-base}
Let $y$ be real.
If all the charges at the point $iy$ lie in $\C_+$, the spectrum of $-\partial_x^2 + V_\alpha$ is real, and its eigenvalues are simple zeros of $\mathcal W$.
\end{proposition}

\begin{proof}
By Lemma~\ref{l:faits-alpha}~(iii), $\mathfrak h$ is entire of order at most $\rho < 1$.
If $\mathfrak h$ has no zero, there is no eigenvalue, and the statement holds.
Indeed, $\mathfrak h$ is then constant, and so is $\mathfrak b_y$, by~\eqref{eq:by}.
An eigenvalue $\lambda_*$ would give $\mathfrak b_y(\lambda_*) = 1$, hence $\mathfrak b_y = 1$ everywhere, and $\mathcal W\,u_1(iy, \cdot) = 0$ by~\eqref{eq:by}.
But $\mathcal W$ does not vanish identically, since the resolvent is compact (Lemma~\ref{l:faits-alpha}~(i) and~(v)).
Neither does $u_1(iy, \cdot)$.
Indeed, the half-line $x = iy - ir$, $r \ge 0$, has the direction of the bisector $\theta_1 = -\frac\pi2$ of $e^{i\theta_0}S_1$, and the function $v(r) = u_1(iy - ir, \lambda)$ satisfies on it
\begin{equation*}
  -v'' + \bigl((r - y)^3 - \alpha\,(r - y)\bigr)\,v = -\lambda\,v .
\end{equation*}
If $u_1(iy, \lambda) = 0$, then $-\lambda$ is an eigenvalue of a self-adjoint Dirichlet problem on $[0, +\infty)$, and $\lambda$ is real.

Otherwise, the zeros of $\mathfrak h$ are the charges $d_j$, finitely or infinitely many, and $\mathfrak h(0) \ne 0$, since the charges lie in $\C_+$.
Hadamard's theorem gives $\mathfrak h(\lambda) = \mathfrak h(0)\prod_j(1 - \lambda/d_j)$, hence
\begin{equation}\label{eq:CBy-produit}
  \CB_y(\lambda) = \kappa\prod_j\Bigl(\frac{1 - \lambda/\bar d_j}{1 - \lambda/d_j}\Bigr)^2 , \qquad |\kappa| = 1 .
\end{equation}
Thus $\log|\CB_y|$ is the logarithmic potential of equal charges placed at the points $d_j$, and of opposite charges placed at their conjugates, hence their name.
Formula~\eqref{eq:CBy-produit} is that of Proposition~\ref{p:identite}~(i), where the points of $\mathcal Q$ are the charges at the point $iy$, counted twice.
They lie in $\C_+$, so $\CB_y$ has modulus greater than $1$ on $\C_+$ and less than $1$ on $\C_-$.
Let $\lambda_*$ be an eigenvalue.
The solutions $u_0$ and $u_2$ are proportional at $\lambda_*$, so $\mathfrak h(\lambda_*) = 0$ if and only if $\mathfrak h^*(\lambda_*) = 0$.
Since the charges lie in $\C_+$, $\lambda_*$ and $\bar\lambda_*$ are not both charges, and $\mathfrak h(\lambda_*) \ne 0$.
By~\eqref{eq:by}, $\mathfrak b_y(\lambda_*) = 1$, so $\CB_y(\lambda_*) = 1$, and $\lambda_*$ is real.

As in the proof of Lemma~\ref{l:phase}, \eqref{eq:CBy-produit} shows that $\mathfrak b_y$ is holomorphic and nonzero in a neighbourhood of $\R$. It also shows that, on $\R$,
\begin{equation*}
  \bigl(\arg\mathfrak b_y\bigr)'(\lambda) = -\sum_j \frac{2\Im d_j}{|\lambda - d_j|^2} < 0 .
\end{equation*}
Let $\lambda_*$ be an eigenvalue, which is real.
Since $\mathfrak b_y(\lambda_*) = 1$ and $|\mathfrak b_y| = 1$ on $\R$, $\mathfrak b_y'(\lambda_*) = i\,(\arg\mathfrak b_y)'(\lambda_*) \ne 0$, and $\lambda_*$ is a simple zero of $\mathfrak b_y - 1$.
As $\mathfrak h(\lambda_*) \ne 0$, it is by~\eqref{eq:by} a simple zero of $\mathcal W\,u_1(iy, \cdot)$, hence of $\mathcal W$.
\end{proof}

For $y = 0$, this is the argument of Proposition~\ref{c:realite} at level $1$.
Written in terms of the function $\mathfrak h$, the criterion is the Hermite--Biehler theorem for entire functions, as presented by Levin \cite[Chapter~VII, §2, Theorem~3]{Levin:1964}.

\begin{proof}[Proof of Theorem~\ref{th:nonhom}]
Let $y > 0$ and $\vartheta \in (-\frac\pi6, 0)$, so that $\gamma > 0$ and $\cos 3\vartheta > 0$, and let $k = (\cos 3\vartheta/\gamma)^{1/2}$.
Let $d$ be a charge at the point $iy$ and $v(r) = u_2(iy + r\,e^{i\vartheta}, d)$.
Let $w$ be a real function on $(0, +\infty)$ such that the boundary term $w\,|v|^2$ vanishes at $0$ and at infinity.
Since $|v' + w\,v|^2 = |v'|^2 + w\,(|v|^2)' + w^2|v|^2$, an integration by parts turns~\eqref{eq:rayon}, with $\lambda = d$, into
\begin{equation*}
  \Im d\int_0^\infty |v|^2\,dr = \gamma\int_0^\infty |v' + w\,v|^2\,dr + \int_0^\infty \bigl(Q + \gamma\,(w' - w^2)\bigr)\,|v|^2\,dr .
\end{equation*}
We take $w(r) = -\frac1r + k\,r^{3/2}$, for which the boundary term vanishes at $0$, where $v(r) = O(r)$, and at infinity, where $v$ decays exponentially.
This is $w = -\psi_0'/\psi_0$ for $\psi_0(r) = r\,e^{-2k r^{5/2}/5}$, which vanishes at $0$ like $v$, and decays at infinity like the solutions of $-\gamma\,\psi'' + \cos(3\vartheta)\,r^3\psi = 0$.
The best choice would be $w = -\psi'/\psi$, where $\psi$ is the ground state of $-\gamma\,\partial_r^2 + Q$ on $[0, +\infty)$ with Dirichlet condition, since $Q + \gamma\,(w' - w^2)$ is then constant, but $\psi$ is not explicit.
As $w' - w^2 = \frac{7k}{2}\,r^{1/2} - k^2 r^3$ and $\gamma k^2 = \cos 3\vartheta$, the term in $r^3$ disappears from $Q + \gamma\,(w' - w^2)$.
Since $\gamma > 0$, we get
\begin{equation*}
  \Im d\int_0^\infty |v|^2\,dr \ge \int_0^\infty r\,\Bigl(\frac{7\gamma k}{2}\,r^{-1/2} + 3y\gamma\,r + (\alpha - 3y^2)\cos\vartheta\Bigr)\,|v|^2\,dr .
\end{equation*}
On $(0, +\infty)$, the minimum of $A\,r^{-1/2} + B\,r$ is $3\,(A/2)^{2/3}B^{1/3}$.
With $A = \frac72\,\gamma k$ and $B = 3y\gamma$, we thus have $\Im d > 0$ as soon as
\begin{equation*}
  \alpha > 3y^2 - 3\,\Bigl(\frac{147}{16}\Bigr)^{1/3}\Bigl(\frac{\gamma^2\cos 3\vartheta}{\cos^3\vartheta}\Bigr)^{1/3} y^{1/3} .
\end{equation*}
Now $\gamma^2\cos 3\vartheta/\cos^3\vartheta = 4\sin^2\vartheta\,(1 - 4\sin^2\vartheta)$ is at most $\frac14$, with equality for $\sin\vartheta = -\frac{1}{2\sqrt2}$.
We take this angle, which lies in $(-\frac\pi6, 0)$.
The right-hand side becomes $3y^2 - \frac34\,147^{1/3}\,y^{1/3}$.
It is minimal for $y^5 = \frac{49}{4608}$, where it equals $-15\,y^2 = -5\times 3^{1/5}\times 7^{4/5}\times 2^{-18/5}$.
For $\alpha > -5\times 3^{1/5}\times 7^{4/5}\times 2^{-18/5}$, all the charges at the point $iy$ thus lie in $\C_+$. Proposition~\ref{p:point-base} gives the reality of the spectrum and the simplicity of the zeros of $\mathcal W$.
The eigenvalues are positive, because the real part of the energy identity on $\R$ gives $\lambda\,\|u\|^2 = \|u'\|^2$, and $u' \ne 0$ since $u \in L^2(\R)$.
Finally, Lemmas~\ref{l:jordan} and~\ref{l:derivee-wronskien} hold for $V_\alpha$, with the same proofs.
The first one uses only that the potential is purely imaginary on $\R$, together with points (i) and (v) of Lemma~\ref{l:faits-alpha}, which also hold for $-V_\alpha(x) = V_\alpha(-x)$.
The second one uses point (iv).
As in the proof of Theorem~\ref{th:simple}, an eigenvalue that is a simple zero of $\mathcal W$ is algebraically simple.
\end{proof}

In the terms of Eremenko and Gabrielov, the curves $\Gamma_k$ of their Theorem~4.1 \cite{Eremenko:2011} thus have no critical point of the projection $(\alpha, \lambda) \mapsto \alpha$ for $\alpha > -2.4364$, since the eigenvalues are simple zeros of $\mathcal W$ there (proof of Theorem~\ref{th:nonhom}).
They observed numerically that each $\Gamma_k$ has exactly one.

Delabaere and Pham go from $i\,x^3 + \beta\,x^2$ to $i\,x^3 + i\alpha\,x$ by an imaginary translation of the variable \cite{Delabaere:1998}, and Shin observes that such a translation preserves the reality of the eigenvalues \cite{Shin:2002}.
For $\alpha$ and $\beta$ real, $x = t + i\beta/3$ brings the potential $i\,x^3 + \beta\,x^2 + i\alpha\,x$ to $V_{\alpha + \beta^2/3} + c$, where $c = -\frac{2\beta^3}{27} - \frac{\alpha\beta}{3}$ is real.
Its eigenvalues are thus real as soon as $\alpha + \beta^2/3$ satisfies the hypothesis of Theorem~\ref{th:nonhom}.

For $y = 0$, that is with the Cauchy data at $0$, the term $3y\gamma\,r^2$ disappears, and part of the term in $r^3$ must be kept.
With the optimal choices $\gamma k^2 = \frac23\cos 3\vartheta$ and $\sin\vartheta = -\frac14$, the same method only gives $\alpha > -5\times 7^{4/5}\times 2^{-18/5} \simeq -1.956$.
Taking the Cauchy data at $iy$ thus improves the bound by a factor $3^{1/5}$, but it is still not optimal. At the point $(\vartheta, y)$ of the proof, the exact threshold of the quadratic form on the right-hand side of~\eqref{eq:rayon}, that is, the value of $\alpha$ at which the lowest Dirichlet eigenvalue of $-\gamma\,\partial_r^2 + Q$ on $[0, +\infty)$ vanishes, is close to $-2.54$. Optimized over $(\vartheta, y)$, this threshold is close to $-2.60$, reached near $\vartheta \simeq -0.455$ and $y \simeq 0.60$, and the form cannot give more.

\begin{figure}[!htb]
\centering
\includegraphics[width=\textwidth]{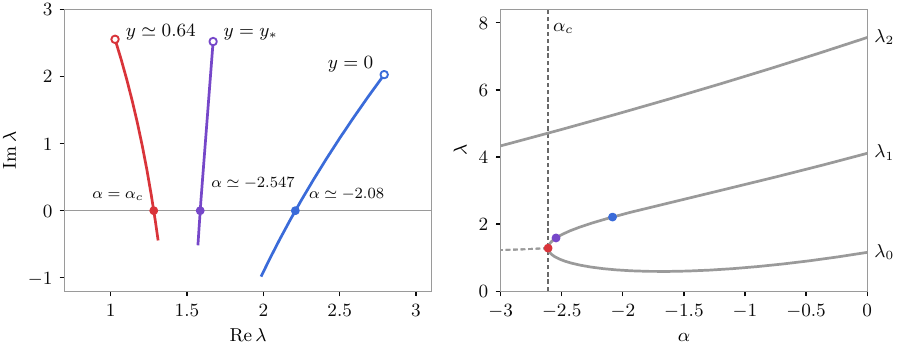}
\caption{Charges and eigenvalues of $-\partial_x^2 + i\,(x^3 + \alpha\,x)$.}
\label{fig:charges}
\end{figure}

Figure~\ref{fig:charges} shows where the criterion of Proposition~\ref{p:point-base} itself fails, that is, where a charge becomes real.
The bounds of Theorem~\ref{th:nonhom} and of its variant at $y = 0$ only guarantee that this does not happen above them.
At $y = 0$, the charges turn clockwise as $\alpha$ decreases, and the first one crosses the real axis near $\alpha \simeq -2.08$, well before the first meeting of the eigenvalues (left panel, at $y = 0$).
At the point $iy_*$ of the proof, where $y_*^5 = 49/4608$, we observe numerically that the first charge crosses the real axis only near $\alpha \simeq -2.547$ (left panel, at $y = y_*$).
A real charge $d$ at the point $iy$ is an eigenvalue (right panel).
Indeed, $u_2(iy, d) = \mathfrak h(d) = 0$ and $u_0(iy, d) = \mathfrak h^*(d) = 0$, and two solutions that vanish at the same point are proportional. For $y$ close to $0.64$, the first charge crosses the real axis only at $\alpha \simeq -2.6118$ (left panel), the first meeting $\alpha_c$ of $\lambda_0$ and $\lambda_1$ (right panel). Numerically, the criterion of Proposition~\ref{p:point-base} thus reaches $\alpha_c$, and the loss comes from the form. Figure~\ref{fig:charges} and the numerical values above are computed by Chebyshev collocation, in double precision, with $300$ to $520$ points; they are stable to within $10^{-10}$ when the number of points is increased.

\FloatBarrier
\appendix

\section{General facts on the spectrum}\label{sec:annexe-spectre}

For the reader's convenience, we gather here the general properties of the operator $\P_n = -\partial_x^2 + V(x)$, $V(x)=i\,x^m$, $m = 2n+1$, $n \ge 1$, with domain $\CD_n = \{u \in H^2(\R),\ x^m u \in L^2(\R)\}$, and of its spectrum.
The statements and their proofs can be found, in similar forms, in Caliceti, Graffi and Maioli \cite{Caliceti:1980}, Giordanelli and Graf \cite{Giordanelli:2015} for $m = 3$, Helffer \cite{Helffer:2013a}, Shin \cite{Shin:2001, Shin:2005} and Sibuya \cite{Sibuya:1975}.

\subsection{Closedness and compact resolvent}

\begin{lemme}\label{l:ferme}
There is $C > 0$ such that, for every $u \in \CD_n$,
\begin{equation}\label{eq:estimgraphe}
  \|u''\|^2 + \|x^m u\|^2 \le 2\,\|\P_n u\|^2 + C\,\|u\|^2 .
\end{equation}
\end{lemme}

\begin{proof}
Let $u \in \CD_n$.
Since $\bar V = -V$,
\begin{equation*}
  \|\P_n u\|^2 = \|u''\|^2 + \|V u\|^2 + 2\Re\int_\R V\,u''\,\bar u\,dx .
\end{equation*}
As $|V'| \le m\,(|V| + 1)$, the functions $V'u'\bar u$ and $Vu'\bar u$ are integrable.
There is therefore a sequence $R_k \to +\infty$ such that $Vu'\bar u(\pm R_k) \to 0$.
An integration by parts on $[-R_k, R_k]$, where the term $\int V|u'|^2$ is purely imaginary, gives $\Re\int_\R V u''\bar u\,dx = -\Re\int_\R V'u'\bar u\,dx$.
By Plancherel and Cauchy--Schwarz, $\|u'\|^2 \le \|u''\|\,\|u\|$.
Applying the inequality $2ab \le t\,a^2 + b^2/t$ several times then gives
\begin{equation*}
  \begin{aligned}
  2\Bigl|\int_\R V'u'\bar u\,dx\Bigr| &\le 2m\,\bigl(\|Vu\| + \|u\|\bigr)\|u''\|^{1/2}\|u\|^{1/2} \\
  &\le \tfrac12\|Vu\|^2 + \tfrac12\|u''\|^2 + (4m^4 + m^2 + 1)\,\|u\|^2 .
  \end{aligned}
\end{equation*}
This is~\eqref{eq:estimgraphe}, with $C = 2\,(4m^4 + m^2 + 1)$.
\end{proof}

\begin{corollaire}\label{c:ferme}
The operator $(\CD_n, \P_n)$ is closed.
\end{corollaire}

\begin{proof}
Let $v_k \in \CD_n$ be such that $v_k \to u$ and $\P_n v_k \to g$ in $L^2(\R)$.
By~\eqref{eq:estimgraphe} applied to $v_k - v_l$, and by $\|u'\|^2 \le \|u''\|\,\|u\|$, $(v_k)$ is a Cauchy sequence in $H^2(\R)$. So is $(x^m v_k)$ in $L^2(\R)$.
Their limits are $u$ and $x^m u$, so $u \in \CD_n$ and $g = \P_n u$.
\end{proof}

\begin{lemme}\label{l:resolvante}
The operator $\P_n$ is maximal accretive.
\end{lemme}

\begin{proof}
Let $u \in \CD_n$.
By Plancherel, $(-u'' \,|\, u) = \|u'\|^2$, and $(V u \,|\, u)$ is purely imaginary.
Hence
\begin{equation}\label{eq:accretif}
  \Re\,(\P_n u \,|\, u) = \|u'\|^2 \ge 0 .
\end{equation}
It remains to show that $\P_n + \lambda$ is a bijection from $\CD_n$ onto $L^2(\R)$ for every $\lambda > 0$ \cite[§V.3.10]{Kato:1995wla}.
By~\eqref{eq:accretif}, $\|(\P_n + \lambda)u\| \ge \lambda\,\|u\|$.
Since $\P_n$ is closed, $\P_n + \lambda$ is injective with closed range, and its inverse has norm at most $1/\lambda$.
Let $v$ be orthogonal to this range, and $w = \bar v$.
Testing against $\CC_0^\infty(\R)$, we get $-w'' + V w + \lambda\,w = 0$ in the sense of distributions, so $w \in H^2_{\rm loc}(\R)$.
Let $\psi \in \CC_0^\infty(\R)$ be real, equal to $1$ on $[-1, 1]$, and $\psi_R(x) = \psi(x/R)$.
We multiply the equation by $\psi_R^2\,\bar w$, integrate by parts, and take the real part, in which the term with $V$ disappears.
Since $2\,\bigl|\int_\R \psi_R\,\psi_R'\,w'\,\bar w\,dx\bigr| \le \frac12\int_\R \psi_R^2\,|w'|^2\,dx + 2\int_\R \psi_R'^2\,|w|^2\,dx$, we get
\begin{equation*}
  \frac12\int_\R \psi_R^2\,|w'|^2\,dx + \lambda\int_\R \psi_R^2\,|w|^2\,dx \le \frac{2\,\|\psi'\|_\infty^2}{R^2}\,\|w\|^2 ,
\end{equation*}
and letting $R \to +\infty$ gives $w = 0$.
\end{proof}

\begin{lemme}\label{l:compacte}
The resolvent of $\P_n$ is compact.
The spectrum of $\P_n$ consists of isolated eigenvalues of finite algebraic multiplicity.
\end{lemme}

\begin{proof}
Let $\|g\| \le 1$ and $u = (\P_n + 1)^{-1}g$.
Then $\|u\| \le 1$ and $\|\P_n u\| \le 2$, and~\eqref{eq:estimgraphe} bounds $\|u''\|$ and $\|x^m u\|$ by a constant independent of $g$.
These functions $u$ are thus bounded in $H^2(\R)$, and $\int_{|x| > N} |u|^2\,dx \le N^{-2m}\|x^m u\|^2$ tends to $0$ uniformly in $g$.
By Rellich's theorem and a diagonal argument, they form a relatively compact subset of $L^2(\R)$.
The operator $(\P_n + 1)^{-1}$ is therefore compact, and so is $(\P_n - \lambda)^{-1} = \bigl(I + (\lambda + 1)(\P_n - \lambda)^{-1}\bigr)(\P_n + 1)^{-1}$.
Finally, the spectrum of a closed operator with compact resolvent consists of isolated eigenvalues of finite algebraic multiplicity \cite[Theorem~III.6.29]{Kato:1995wla}.
\end{proof}

\subsection{The eigenfunctions}

We again use the solutions $u_- = u_0$ and $u_+ = u_{n+1}$ of~\eqref{eq:uj}, with $\theta_0 = -\pi + \frac{\theta_*}2$ and $\theta_{n+1} = -\frac{\theta_*}2$, and their Wronskian $\mathcal W = W[u_-, u_+]$ (Section~\ref{sec:fibre}).

\begin{lemme}\label{l:propre-annexe}\leavevmode
\begin{enumerate}
\item[(i)]
For every $\lambda \in \C$, there are $C, c > 0$ such that, for every $x \ge 0$, $|u_+(x, \lambda)| \le C\,e^{-c\,x^{(m+2)/2}}$, and, for every $x \le 0$, $|u_-(x, \lambda)| \le C\,e^{-c\,|x|^{(m+2)/2}}$.
\item[(ii)]
Let $\lambda \in \C$ and $u \in \CD_n$ be such that $\P_n u = \lambda u$.
Then $u$ extends to an entire function, proportional to $u_+(\cdot, \lambda)$ and to $u_-(\cdot, \lambda)$.
\end{enumerate}
\end{lemme}

\begin{proof}
(i) For $x > 0$, the point $t = e^{-i\theta_{n+1}}x$ has argument $\frac{\theta_*}2$, and $u_+(x) = f(t, \Lambda_{n+1}(\lambda))$.
By Proposition~\ref{p:sibuya-globale}~(ii), $|f(t, \Lambda_{n+1}(\lambda))| \le 2\,|t|^{-m/4}e^{-\Re\Phi(t)}$ for $x$ large enough, with $\Re\Phi(t) = \frac{2}{m+2}\,x^{(m+2)/2}\cos\frac\pi4$.
We conclude by continuity on compact sets.
For $u_-$, we take $t = e^{-i\theta_0}x$, whose argument is $-\frac{\theta_*}2$ for $x < 0$.

(ii) Since $u \in H^2(\R) \subset \CC^1(\R)$, the distribution $u'' = (i\,x^m - \lambda)\,u$ is continuous.
Hence $u$ is of class $\CC^2$, a classical solution of~\eqref{eq:eqdiff}, and the restriction to $\R$ of an entire solution.
It tends to $0$ at $\pm\infty$, since $u \in H^1(\R)$.
In the variable $t = e^{-i\theta_{n+1}}x$, $\R_+$ becomes the half-line $\arg t = \frac{\theta_*}2$, inside the sector $|\arg t| < \theta_*$.
By Proposition~\ref{p:sibuya-globale}~(iii), a solution that is not proportional to $u_+$ grows exponentially there, so $u$ is proportional to $u_+$.
Similarly, with $t = e^{-i\theta_0}x$ on $\R_-$, $u$ is proportional to $u_-$.
\end{proof}

\Needspace{8\baselineskip}
\subsection{Eigenvalues and Wronskian}

\begin{proposition}\label{p:spectre}\enbloc\leavevmode
\begin{enumerate}
\item[(i)]
The function $\mathcal W$ is entire, and, for every $\lambda \in \C$, $\mathcal W(\bar\lambda) = \overline{\mathcal W(\lambda)}$.
\item[(ii)]
The number $\lambda$ is an eigenvalue of $\P_n$ if and only if $\mathcal W(\lambda) = 0$, and the eigenspace then has dimension $1$.
In particular, the spectrum of $\P_n$ is symmetric with respect to the real axis.
\end{enumerate}
\end{proposition}

\begin{proof}
(i) Taking $x = 0$ shows that $\mathcal W$ is entire, since $u_\pm$ is entire in $(x, \lambda)$.
Since $\overline{\bar t^{\,m}} = t^m$, for every $\mu \in \C$, the function $t \mapsto \overline{f(\bar t, \bar\mu)}$ is a solution of~\eqref{eq:sibuya} with the same asymptotics as $f(\cdot, \mu)$ on $\R_+$, where $\Phi$ is real.
By the uniqueness in Proposition~\ref{p:sibuya-globale}~(i), $\overline{f(\bar t, \bar\mu)} = f(t, \mu)$.
Since $\theta_0 = -\pi - \theta_{n+1}$, this gives $u_-(x, \lambda) = \overline{u_+(-\bar x, \bar\lambda)}$, hence
\begin{equation*}
  \mathcal W(\lambda) = \overline{u_+(0, \bar\lambda)}\,\partial_x u_+(0, \lambda) + u_+(0, \lambda)\,\overline{\partial_x u_+(0, \bar\lambda)} .
\end{equation*}
Replacing $\lambda$ by $\bar\lambda$ changes this expression into its conjugate.

(ii) If $u \ne 0$ is an eigenvector, $u_+$ and $u_-$ are proportional to $u$ by Lemma~\ref{l:propre-annexe}~(ii), and $\mathcal W(\lambda) = 0$.
Conversely, if $\mathcal W(\lambda) = 0$, $u_+$ and $u_-$ are collinear, and $u = u_+$ is $O(e^{-c|x|^{(m+2)/2}})$ on $\R$ by Lemma~\ref{l:propre-annexe}~(i).
Thus $u$, $x^m u$ and $u'' = (i\,x^m - \lambda)\,u$ are in $L^2(\R)$, so $u \in \CD_n$ and $\P_n u = \lambda u$.
The eigenspace has dimension $1$, since otherwise every solution of~\eqref{eq:eqdiff} would decay along $\R_+$, which Sibuya's theorem excludes.
The symmetry of the spectrum follows from~(i).
\end{proof}

\section*{Statement on the use of AI}

The author used AI tools for bibliographic searches and reference checking, drafting parts of the text in LaTeX and translating it from French, critical reading to help split the material into several articles, numerical checks and generating code for the illustrative figures.
He takes full responsibility for the content.


\begin{thebibliography}{99}

\bibitem{Bender:1998}
C.~M. Bender and S. Boettcher.
\newblock Real spectra in non-{H}ermitian {H}amiltonians having {PT} symmetry.
\newblock {\em Phys. Rev. Lett.}, 80:5243--5246, 1998.

\bibitem{Bender:1999}
C.~M. Bender, S. Boettcher, and P.~N. Meisinger.
\newblock {PT}-symmetric quantum mechanics.
\newblock {\em J. Math. Phys.}, 40(5):2201--2229, 1999.

\bibitem{Bender:2002}
C.~M. Bender, D.~C. Brody, and H.~F. Jones.
\newblock Complex extension of quantum mechanics.
\newblock {\em Phys. Rev. Lett.}, 89(27):270401, 2002.

\bibitem{Caliceti:1980}
E. Caliceti, S. Graffi, and M. Maioli.
\newblock Perturbation theory of odd anharmonic oscillators.
\newblock {\em Comm. Math. Phys.}, 75(1):51--66, 1980.

\bibitem{Delabaere:1998}
E. Delabaere and F. Pham.
\newblock Eigenvalues of complex {H}amiltonians with {PT}-symmetry. {I}.
\newblock {\em Phys. Lett. A}, 250(1--3):25--28, 1998.

\bibitem{Delabaere:2000}
E. Delabaere and D.~T. Trinh.
\newblock Spectral analysis of the complex cubic oscillator.
\newblock {\em J. Phys. A: Math. Gen.}, 33(48):8771--8796, 2000.

\bibitem{Dorey:2001}
P. Dorey, C. Dunning, and R. Tateo.
\newblock Spectral equivalences, {B}ethe ansatz equations, and reality properties in {PT}-symmetric quantum mechanics.
\newblock {\em J. Phys. A}, 34:5679--5704, 2001.

\bibitem{Dorey:2007}
P. Dorey, C. Dunning, and R. Tateo.
\newblock The {ODE/IM} correspondence.
\newblock {\em J. Phys. A: Math. Theor.}, 40(32):R205--R283, 2007.

\bibitem{Dorey:1999a}
P. Dorey and R. Tateo.
\newblock On the relation between {S}tokes multipliers and the {T}-{Q} systems of conformal field theory.
\newblock {\em Nuclear Phys. B}, 563(3):573--602, 1999. Erratum: 603:581, 2001.

\bibitem{Eremenko:2020}
A. Eremenko.
\newblock Entire functions, {PT}-symmetry and {V}oros's quantization scheme.
\newblock {\em Mat. Stud.}, 54(2):203--210, 2020.

\bibitem{Eremenko:2008}
A. Eremenko, A. Gabrielov, and B. Shapiro.
\newblock High energy eigenfunctions of one-dimensional {S}chrödinger operators with polynomial potentials.
\newblock {\em Comput. Methods Funct. Theory}, 8(2):513--529, 2008.

\bibitem{Eremenko:2011}
A. Eremenko and A. Gabrielov.
\newblock Singular perturbation of polynomial potentials with applications to {PT}-symmetric families.
\newblock {\em Moscow Math. J.}, 11(3):473--503, 2011.

\bibitem{Eremenko:2018}
A. Eremenko and A. Gabrielov.
\newblock {PT}-symmetric eigenvalues for homogeneous potentials.
\newblock {\em J. Math. Phys.}, 59(5):053503, 2018.

\bibitem{Fedoryuk:1965}
M.~V. Fedoryuk.
\newblock Asymptotic behaviour of the discrete spectrum of the operator $w''(x) - \lambda^2 p(x) w(x)$.
\newblock {\em Mat. Sb. (N.S.)}, 68(110)(1):81--110, 1965. In Russian.

\bibitem{Giachetti:2016}
R. Giachetti and V. Grecchi.
\newblock Level crossings in a $\PT$-symmetric double well.
\newblock {\em J. Phys. A: Math. Theor.}, 49(10):105202, 2016.

\bibitem{Giachetti:2016a}
R. Giachetti and V. Grecchi.
\newblock Bender--Wu singularities.
\newblock {\em J. Math. Phys.}, 57(12):122109, 2016.

\bibitem{Giordanelli:2015}
I. Giordanelli and G.~M. Graf.
\newblock The real spectrum of the imaginary cubic oscillator: an expository proof.
\newblock {\em Ann. Henri Poincaré}, 16(1):99--112, 2015.

\bibitem{Grecchi:2013}
V. Grecchi and A. Martinez.
\newblock The spectrum of the cubic oscillator.
\newblock {\em Comm. Math. Phys.}, 319(2):479--500, 2013.

\bibitem{Handy:2001a}
C.~R. Handy, D. Khan, X.-Q. Wang, and C.~J. Tymczak.
\newblock Multiscale reference function analysis of the $\PT$ symmetry breaking solutions for the $P^2 + iX^3 + i\alpha X$ Hamiltonian.
\newblock {\em J. Phys. A: Math. Gen.}, 34(27):5593--5602, 2001.

\bibitem{Helffer:2013a}
B. Helffer.
\newblock {\em Spectral theory and its applications}.
\newblock Cambridge Studies in Advanced Mathematics 139. Cambridge University Press, Cambridge, 2013.

\bibitem{Henry:2014b}
R. Henry.
\newblock Spectral projections of the complex cubic oscillator.
\newblock {\em Ann. Henri Poincaré}, 15(10):2025--2043, 2014.

\bibitem{Hille:1969}
E. Hille.
\newblock {\em Lectures on ordinary differential equations}.
\newblock Addison-Wesley, Reading, Mass., 1969.

\bibitem{Kato:1995wla}
T. Kato.
\newblock {\em Perturbation theory for linear operators}.
\newblock Classics in Mathematics. Springer-Verlag, Berlin, 1995. Reprint of the 1980 edition.

\bibitem{Langer:2004}
H. Langer and C. Tretter.
\newblock A {K}rein space approach to $\PT$-symmetry.
\newblock {\em Czech. J. Phys.}, 54(10):1113--1120, 2004.

\bibitem{Langer:2006}
H. Langer and C. Tretter.
\newblock Corrigendum to ``{A} {K}rein space approach to $\PT$ symmetry''.
\newblock {\em Czech. J. Phys.}, 56(9):1063--1064, 2006.

\bibitem{Levin:1964}
B.~Ja. Levin.
\newblock {\em Distribution of zeros of entire functions}.
\newblock Transl. Math. Monogr. 5. American Mathematical Society, Providence, 1964. Revised edition, 1980.

\bibitem{Nevanlinna:1932}
R. Nevanlinna.
\newblock Über {R}iemannsche {F}lächen mit endlich vielen {W}indungspunkten.
\newblock {\em Acta Math.}, 58:295--373, 1932.

\bibitem{Ramond:2026b}
T. Ramond.
\newblock Odd $\PT$-symmetric oscillators: exact quantization, spectral projectors and the spectral zeta function.
\newblock In preparation.

\bibitem{Shin:2001}
K.~C. Shin.
\newblock On the eigenproblems of {PT}-symmetric oscillators.
\newblock {\em J. Math. Phys.}, 42(6):2513--2530, 2001.

\bibitem{Shin:2002}
K.~C. Shin.
\newblock On the reality of the eigenvalues for a class of {PT}-symmetric oscillators.
\newblock {\em Comm. Math. Phys.}, 229(3):543--564, 2002.

\bibitem{Shin:2005}
K.~C. Shin.
\newblock The potential $(iz)^m$ generates real eigenvalues only, under symmetric rapid decay boundary conditions.
\newblock {\em J. Math. Phys.}, 46(8):082110, 2005. Preprint arXiv:hep-ph/0207251, 2002.

\bibitem{Shin:2005a}
K.~C. Shin.
\newblock Eigenvalues of {PT}-symmetric oscillators with polynomial potentials.
\newblock {\em J. Phys. A}, 38(27):6147--6166, 2005.

\bibitem{Shin:2010}
K.~C. Shin.
\newblock Asymptotics of eigenvalues of non-self-adjoint {S}chr\"odinger operators on a half-line.
\newblock {\em Comput. Methods Funct. Theory}, 10(1):111--133, 2010.

\bibitem{Shin:2011}
K.~C. Shin.
\newblock Anharmonic oscillators in the complex plane, {PT}-symmetry, and real eigenvalues.
\newblock {\em Potential Anal.}, 35(2):145--174, 2011.

\bibitem{Sibuya:1975}
Y. Sibuya.
\newblock {\em Global theory of a second order linear ordinary differential equation with a polynomial coefficient}.
\newblock North-Holland Mathematics Studies 18. North-Holland, Amsterdam, 1975.

\bibitem{Siegl:2012cu}
P. Siegl and D. Krej{\v c}i{\v r}{\'\i}k.
\newblock On the metric operator for the imaginary cubic oscillator.
\newblock {\em Phys. Rev. D}, 86(12):121702, 2012.

\bibitem{Titchmarsh:1962}
E.~C. Titchmarsh.
\newblock {\em Eigenfunction expansions associated with second-order differential equations. Part I}.
\newblock Second edition. Oxford University Press, Oxford, 1962.

\bibitem{Trinh:2005}
D.~T. Trinh.
\newblock Remarks on the {PT}-pseudo-norm in {PT}-symmetric quantum mechanics.
\newblock {\em J. Phys. A}, 38(16):3665--3677, 2005.

\bibitem{Trinh:2006}
D.~T. Trinh.
\newblock On the simpleness of zeros of {S}tokes multipliers.
\newblock {\em J. Differential Equations}, 223(2):351--366, 2006.

\bibitem{Voros:1983vr}
A. Voros.
\newblock The return of the quartic oscillator. {T}he complex {WKB} method.
\newblock {\em Ann. Inst. H. Poincaré Sect. A}, 39(3):211--338, 1983.

\bibitem{Voros:1999}
A. Voros.
\newblock Airy function -- exact {WKB} results for potentials of odd degree.
\newblock {\em J. Phys. A}, 32(7):1301--1311, 1999.

\end{thebibliography}
\end{document}